\documentclass[12pt]{amsart}
\usepackage[T1]{fontenc}
\usepackage{lmodern,amsmath,amssymb,mathtools,mathrsfs,microtype}
\DeclareMicrotypeSet[expansion]{bodytext}{encoding={T1},family={lmr,lmss}}
\UseMicrotypeSet[expansion]{bodytext}
\usepackage[letterpaper,margin=1in]{geometry}
\usepackage{enumitem}
\usepackage{needspace}
\usepackage[colorlinks=true,linkcolor=blue,citecolor=blue,urlcolor=blue]{hyperref}
\hypersetup{pdftitle={Extensions with an AF ideal and a real-rank-zero AT quotient. II. Dynamical realization and orbit equivalence},pdfauthor={George A. Elliott, Chun Guang Li, Zhuang Niu}}
\allowdisplaybreaks[2]
\newcommand{\C}{\mathbb C}
\newcommand{\T}{\mathbb T}
\DeclareRobustCommand{\AT}{\texorpdfstring{\ensuremath{\mathrm{A}\mathbb{T}}}{AT}}
\newcommand{\M}{\mathrm M}
\newcommand{\Ellgr}{\operatorname{Ell}_{\mathrm{gr}}}
\newcommand{\V}{\mathrm V}

\newcommand{\Cstar}{\mathrm{C}^*}
\newcommand{\id}{\mathrm{id}}

\newcommand{\Inv}{\operatorname{Inv}}

\newcommand{\diag}{\operatorname{diag}}

\newtheorem{theorem}{Theorem}[section]
\newtheorem{lemma}[theorem]{Lemma}
\newtheorem{proposition}[theorem]{Proposition}
\newtheorem{corollary}[theorem]{Corollary}
\newtheorem{introtheorem}{Theorem}

\theoremstyle{definition}
\newtheorem{definition}[theorem]{Definition}
\newtheorem{remark}[theorem]{Remark}
\newtheorem{example}[theorem]{Example}
\newcommand{\Z}{\mathbb Z}
\newcommand{\Q}{\mathbb Q}
\newcommand{\R}{\mathbb R}
\newcommand{\N}{\mathbb N}
\newcommand{\Inf}{\operatorname{Inf}}
\newcommand{\sat}{\operatorname{sat}}
\newcommand{\Hom}{\operatorname{Hom}}
\newcommand{\Clop}{\operatorname{Clop}}

\newcommand{\supp}{\operatorname{supp}}
\newcommand{\im}{\operatorname{im}}
\newcommand{\cN}{\mathcal N}
\newcommand{\Kzero}{\mathrm{K}_0}
\newcommand{\Kone}{\mathrm{K}_1}

\newcommand{\one}{\mathbf 1}

\numberwithin{equation}{section}
\title[Extensions with an AF ideal and an \AT{} quotient. II]{Extensions with an AF ideal\\and a real-rank-zero \AT{} quotient.\\II. Dynamical realization and orbit equivalence}
\author[G. A. Elliott]{George A. Elliott}
\address{Department of Mathematics, University of Toronto, 40 St. George Street, Toronto, Ontario M5S 2E4, Canada}
\email{elliott@math.toronto.edu}
\author[C. G. Li]{Chun Guang Li}
\address{School of Mathematics and Statistics, Northeast Normal University, Changchun 130024, P. R. China}
\email{licg864@nenu.edu.cn}
\author[Z. Niu]{Zhuang Niu}
\address{Department of Mathematics and Statistics, University of Wyoming, Laramie, WY 82071, USA}
\email{zniu@uwyo.edu}
\begin{document}

\begin{abstract}
Consider an aperiodic homeomorphism of the Cantor set with finitely
many minimal components. Its crossed product $\Cstar$-algebra has a
canonical AF ideal with a real-rank-zero \AT{} quotient. We characterize
the range of the pointed projection monoid, which is shown to be a
complete invariant for these crossed products. Moreover, under suitable
hypotheses, topological orbit equivalence is shown to be classified by
a canonical quotient of this pointed projection monoid, even when
there are infinitely many minimal components.
\end{abstract}
\maketitle
\tableofcontents

\section{Introduction}

For a minimal homeomorphism of a Cantor set, the ordered dimension
group with its order unit classifies both the crossed product
up to isomorphism and the system up to strong orbit equivalence. Passing to
the quotient by the infinitesimals gives the invariant for orbit
equivalence \cite{GPSMinimal}. What becomes of these two invariants
when a single orbit can accumulate on several minimal components?
The class of a clopen set must now record which orbits meet it.
Moreover, to construct a homeomorphism by matching clopen sets,
one must be able to refine a matching whenever one of the sets
is subdivided.

We use the projection monoid to study both classification
problems. For a $\Cstar$-algebra $D$, write $\V(D)$ for the
monoid of Murray--von Neumann classes of projections in matrix
algebras over $D$, with addition by block sum. For a homeomorphism $T$ of a Cantor set $X$, put
\[
 A_T=C(X)\rtimes_T\Z,\qquad Y=\bigcup\{F:F\text{ is a minimal
 closed invariant subset of }X\}.
\]
When $Y$ is closed, put $U=X\setminus Y$ and
$I_T=C_0(U)\rtimes_T\Z$. We call $Y$ the boundary and $I_T$ the
residual ideal. Throughout the introduction the systems are
aperiodic. An orbit equivalence is a homeomorphism taking each
orbit onto an orbit.

With finitely many minimal components, the pointed monoid
$(\V(A_T),[1_{A_T}])$ classifies the crossed product. For orbit
equivalence we pass to a canonical quotient of this same monoid.
Under the hypotheses of Theorem~\ref{intro:finite-oe} we can
allow infinitely many minimal components with closed union.
We also determine which homeomorphisms can be approximated by
orbit equivalences inducing a prescribed isomorphism of the
reduced monoids.

\medskip
\noindent\textbf{Ordered diagrams and crossed products.}
The ordered Bratteli diagrams of Herman, Putnam and Skau
\cite{HPS} give models for essentially minimal systems. The
connection between AF equivalence relations and the orbits of
minimal homeomorphisms was developed further by Giordano, Putnam
and Skau \cite{GPS}. Medynets \cite{Medynets} constructed models
for arbitrary aperiodic Cantor systems. Aperiodic substitutions
provide a rich family of nonsimple diagrams \cite{BKM}.
The work on perfect orderings in \cite{BKY} illustrates the
constraints imposed by continuity of the successor map at the
extremal paths.

For fiberwise essentially minimal zero-dimensional systems,
Herstedt \cite[Theorems~5.2 and~5.3]{Herstedt} classified strong
orbit equivalence by ordered $\Kzero$ with unit and $\Kone$,
and obtained the corresponding classification of crossed products
in the aperiodic case. His setting includes a continuous invariant
retraction on the whole space with essentially minimal fibres.
Here the residual dynamics can connect different minimal
components. The selection of one point per component used below
takes place on $Y$ alone.

Suppose first that $Y$ consists of $k<\infty$ minimal components
$Y_1,\ldots,Y_k$. Bezuglyi, Niu and Sun \cite{BNS} studied the
extension
\[
 0\longrightarrow I_T\longrightarrow A_T\longrightarrow
       \bigoplus_{i=1}^k \bigl(C(Y_i)\rtimes_T\Z\bigr)\longrightarrow0
\]
and constructed adapted ordered diagrams. The residual ideal is AF,
and the quotient summands are simple unital real-rank-zero
(RR0) \AT{} algebras. For non-elementary ordered diagrams the transition
graphs in \cite[Theorem~7.5 and Corollary~7.9]{BNS} give
coordinates in $\{-1,0,1\}$ for each index generator. In the
strongly $k$-simple case the image is infinitesimal.

An \emph{elementary} algebra is the algebra of compact operators
on a nonzero Hilbert space. The residual ideal has no nonzero
elementary ideal, but it can have elementary subquotients.
Absence of the latter is called \emph{nowhere scatteredness}
\cite{TV}. The distinction matters even for stable finiteness.
A path can have several continuations without any two of them
reaching the same vertex. Remark~\ref{rem:bns-correction} explains
the resulting correction to \cite[Corollary~7.11]{BNS}.
Example~\ref{ex:bns-two-ends} gives an indecomposable system
with an infinite projection. Proposition~\ref{prop:positive-cut-test}
characterizes stable finiteness by the absence of nonzero positive
indices of sums of distinct component generators.

\medskip
\noindent\textbf{Classification and range.}
Consider a separable unital extension
$0\to I\to E\to Q\to0$ with $I$ AF and $Q$ an RR0 \AT{}
algebra. The full invariant $\Inv(E,I)$ of Part~I consists of
the diagram
\[
       \V(I)\longrightarrow \V(E)\longrightarrow\V(Q)
\]
with its native scales, the middle unit, the graded dimension
range of $Q$ and the index $\Kone(Q)\to\Kzero(I)$
\cite[Definition~2.2 and Theorems~7.7 and~13.1]{ENI}. The native scales consist of
classes represented by projections in the algebras themselves.
The middle monoid can distinguish extensions having the same
pointed ordered six-term sequence \cite[Remark~7.10]{ENI}.

For the crossed products above, every pointed isomorphism of
the middle monoids is induced by a unital isomorphism of the
algebras. There are exactly $2^r$ approximate unitary equivalence
classes of algebra isomorphisms inducing a fixed pointed
isomorphism, where $r$ counts the components whose implementing
unitaries have index zero (Corollary~\ref{cor:cantor-classification}).
The unpointed monoid classifies up to stable isomorphism
(Remark~\ref{rem:cantor-scope}).

The monoid itself has a dynamical description. Two continuous
nonnegative integer-valued functions give the same projection
class precisely when their supports have the same invariant
saturation and their difference is a coboundary of a compactly
supported integer-valued continuous function on that open set
(Theorem~\ref{thm:dynamic-local-function-monoid}).

Part~I gives an untwisted principal groupoid model for every
such extension \cite[Theorem~C]{ENI}. Which extensions arise
from a single homeomorphism with prescribed component
generators? The distinction already appears for a simple
quotient. The stably finite extension in \cite[Example~14.8]{ENI} has an
odometer quotient and nonzero index. For a Cantor system with
one minimal component the index must vanish.

Fix a separable AF algebra $I$, put $G=\Kzero(I)$ and take
$Q=\bigoplus_{i=1}^k Q_i$, $1\le k<\infty$, with $Q_i$ simple
unital RR0 \AT{} algebras, $\Kzero(Q_i)$ noncyclic
and $\Kone(Q_i)=\Z e_i$. Let $M$ be a commutative monoid
containing $G^+$ as a specified order ideal. We call $(M,u,q,\delta)$
\emph{admissible} if it is realized by an abstract unital
extension with these endpoints, the given inclusion $G^+\hookrightarrow M$, unit class
$u$, quotient map $q:M\to\V(Q)$, the prescribed native scales
and index $\delta:\Z^k\to G$. Theorem~\ref{pi:range-input}
gives an algebraic test for admissibility. When $M$ has full
refinement the local index identity need only be checked on
one lift of each summand unit. We use the algebraic preorder, so that $a\le b$ means
$a+d=b$ for some $d$. For a set of colours
$C\subseteq\{1,\ldots,k\}$ put
\[
    u_C=\sum_{i\in C}[1_{Q_i}],\qquad
    x_C=\delta(\one_C),\qquad H=\im\delta .
\]

\begin{introtheorem}[Dynamical range]\label{intro:finite-lattice-range}
Admissible data are realized by an aperiodic Cantor system with
precisely $k$ minimal components and residual ideal isomorphic
to $I$ if and only if the following conditions hold.
\begin{enumerate}[leftmargin=2.4em]
\item[\textup{(E)}] $I$ has no nonzero elementary ideal.
\item[\textup{(U)}] $I$ has no nonzero unital quotient.
\item[\textup{(Q)}] For every $C$ and every expression
$x_C=g-h$ with $g,h\in G^+$ there are $a,b\in M$ with
\[
       a+b=u,\qquad q(a)=u_C,\qquad q(b)=u_{C^c}
\]
such that each $c\in G^+$ with $c\le a$ and $c\le b$ satisfies
$c\le n(g+h)$ for some $n\in\N$.
\item[\textup{(F)}] For every finitely generated subgroup
$E\subseteq G$ containing $H$ and finite
$\mathcal P\subseteq E\cap G^+$ there are homomorphisms
\[
 E\xrightarrow{\alpha}\Z^m\xrightarrow{\beta}G,\qquad
 \beta\alpha=\mathrm{incl}_E,\quad
 \alpha(\mathcal P)\subseteq\Z^m_+,\quad \beta\ge0,
\]
such that each row of $\alpha\delta$ is zero or a difference
$n\mapsto n_i-n_j$ with $i\ne j$.
\end{enumerate}
The realization preserves the native scales and identifies
the component implementing-unitary classes with the marked $e_i$.
\end{introtheorem}

Theorem~\ref{thm:dyn-general-range} and
Lemma~\ref{lem:Boolean-intrinsic-attachments} give this formulation
entirely in the marked data. Condition \textup{(Q)} separates
the colours of a cut in every residual quotient in which its
index vanishes. The rows in \textup{(F)} record the end colours
of finite orbit segments. Two successive factorizations arrange
these segments in ordered towers. On an elementary quotient $I/P$ the
index in rank coordinates is $n_{i_-}-n_{i_+}$, with $i_-$ and
$i_+$ the negative and positive end colours. Such a rank can
detect a nonzero index even in a stably finite example with finite
ideal lattice (Example~\ref{ex:finite-rank-index}).

Theorem~\ref{thm:order-factorization} replaces \textup{(F)}
by order tests for arbitrary $I$. In each primitive quotient the
kernel of the induced index map must consist of all vectors
constant on the blocks of a partition of the colours. The
other two requirements are torsion freeness of $G/(J+H)$ for all
order ideals $J$ and the bound $-b\le x_C\le b$ whenever
$b\in G^+$ generates an order ideal containing $x_C$.
For nowhere scattered $I$ the bound is equivalent to requiring
$x_C$ to be infinitesimal in every order ideal containing it. See Corollary~\ref{cor:local-range} for the order
criterion, Theorem~\ref{thm:primitive-test} for type~I ideals
and Corollary~\ref{thm:dyn-finite-lattice-range} for finite
ideal lattices. Corollary~\ref{cor:dyn-recognition}
also determines all realizable choices of signs for the
generators of a given extension.

\medskip
\noindent\textbf{The orbit invariant.}
We now turn from the range of the marked invariant to orbit
equivalence. We no longer assume that the set of minimal
components is finite. For a commutative monoid $M$ let
$M^{\rm red}$ be
the quotient by the largest congruence that preserves all
extended traces and lifts finite partitions
(Proposition~\ref{prop:exact-quotient}). An extended trace is an
additive map to $[0,\infty]$ taking zero to zero. Partition lifting
means that every expression $\bar a=\sum_i b_i$ in the quotient
lifts to $a=\sum_i a_i$ with $\bar a_i=b_i$ for the given $a$.
Set
\begin{equation}\label{eq:orbit-invariant-intro}
 \mathfrak O(X,T)=
 \bigl(\V(A_T)^{\rm red},\overline{[1_{A_T}]}\bigr),
 \qquad r_T(C)=\overline{[1_C]}\quad(C\in\Clop(X)).
\end{equation}
For two systems $(X_j,T_j)$, $j=1,2$, write $Y_j$ for the
union of the minimal components of the $j$th system.
A homeomorphism $h:X_1\to X_2$ \emph{realizes} a pointed
isomorphism $\varphi:\mathfrak O(X_1,T_1)\to\mathfrak O(X_2,T_2)$
if
\[
           r_{T_2}(h(C))=\varphi(r_{T_1}(C))
                    \qquad(C\in\Clop(X_1)).
\]
Every pointed isomorphism is realized by a homeomorphism.
The homeomorphisms arising this way are precisely those carrying
the invariant open sets bijectively onto one another and, on
each such open, carrying the invariant Radon measures bijectively
onto those on its image (Theorem~\ref{thm:af-invariance}).
We call these opens and measures the \emph{local data}.
Invariant probabilities on $X$ alone can miss whole clopen
sets. In Example~\ref{ex:bns-two-ends} every such probability
vanishes on the wandering slice $K\times\{0\}$, whereas a
residual orbit carries an invariant counting measure on
$K\times\Z$ giving that slice mass one.

When $Y$ is closed, choose a compact $P\subseteq Y$ meeting each
minimal component once. Such a choice is possible even for
uncountably many components. See Shimomura
\cite[Theorem~2.15]{Shimomura} applied on $Y$ and
Lemma~\ref{lem:marked-minimal} below. The relation $R_P$ generated
by the steps $x\mapsto Tx$ with $x\notin P$ is AF. Put
\[
 B_P=\Cstar(C(X),u_TC_0(X\setminus P)),\qquad L=\Kzero(B_P),
\]
where $u_T$ implements $T$. By Lemma~\ref{lem:marked-minimal},
the map $L^+\to\V(A_T)^{\rm red}$ sending $[1_C]$ to $r_T(C)$
is onto. We call it the \emph{marking} of the cut. Two elements
of $L^+$ have the same label if and only if they generate the
same order ideal $J$ and their difference lies in $\cN(J)$.
Here $\cN$ is the largest family of subgroups
$\cN(J)\subseteq\Inf(J)$ on principal order ideals satisfying
\[
              \cN(J_1+J_2)=\cN(J_1)+\cN(J_2).
\]
Infinitesimals in $J$ are tested by all positive homomorphisms
$J\to\R$. Theorems~\ref{thm:radical} and~\ref{thm:partitions} identify
this family by the partition lifting property. For a minimal
system this gives the usual quotient by infinitesimals.
Even with just two minimal components, the obstruction group
$\Inf(J_1+J_2)/\bigl(\Inf(J_1)+\Inf(J_2)\bigr)$
can be any countable abelian group
(Theorem~\ref{thm:partition-range}).

On $U$ the cut omits no steps. The ideal $I_T$ is AF and
inherits the marking by restriction. On a quotient we divide
the marked monoid by the monoid ideal corresponding to the
kernel. In particular, the boundary marking is obtained by
dividing out the residual labels. We use this \emph{induced}
marking without assuming that its family of infinitesimals
is maximal (Lemma~\ref{oe:quotient-marking}). A marking is
cancellative if its monoid is cancellative.

For a nonempty compact-open $C\subseteq U$ put $u=r_T(C)$.
Let $M(u)$ be the monoid ideal generated by $u$ and $M_2(u)$
the ideal generated by the $z$ with $2z\le u$. The
\emph{two-return condition} requires that for every such $C$
the induced map on Grothendieck groups
\[
        G(M_2(u))\longrightarrow G(M(u))
\]
be injective. In the reduction to $C$, the ideal $M(u)$
corresponds to the whole corner and $M_2(u)$ to the open set
of points whose orbits meet $C$ at least twice.

\Needspace{14\baselineskip}
\begin{introtheorem}[Marked orbit equivalence]\label{intro:finite-oe}
Let $(X_j,T_j)$, $j=1,2$, be aperiodic Cantor systems. Suppose
that for one of them the union of its minimal components is
closed and its residual ideal satisfies one of the following
conditions.
\begin{enumerate}[label=\textup{(\roman*)}]
\item Every nonzero quotient contains a nonzero ideal $J$ which
is nowhere scattered or has cancellative induced marking.
\item The residual marking satisfies the two-return condition.
\end{enumerate}
The systems are orbit equivalent if and only if their pointed
monoids $\mathfrak O(X_j,T_j)$ are isomorphic. In that case both
unions $Y_j$ are closed. Every prescribed pointed isomorphism
is realized by an orbit equivalence, whose restriction to $Y_1$
may be any prescribed orbit equivalence $Y_1\to Y_2$ realizing
the induced boundary marking.
\end{introtheorem}

\noindent\textbf{Remark on the type~I case.}
Every type~I residual ideal satisfies \textup{(i)}. More generally,
in any given nonzero quotient it suffices to find a nonzero
type~I ideal. Cancellation on that entire ideal is unnecessary
(Remark~\ref{oe:hausdorff-cancellation}).

Theorem~\ref{oe:unified-cantor} proves Theorem~\ref{intro:finite-oe}.
Condition \textup{(i)} also covers nowhere scattered ideals and
ideals with finite ideal lattice. For finite-alphabet substitutions
see Corollary~\ref{cor:substitution-oe}. Examples
\ref{ex:stationary-two-return} and~\ref{ex:lex-two-return}
illustrate \textup{(ii)} for noncancellative markings.
The product of the identity on a Cantor set with an odometer
has a Cantor set of minimal components and zero residual ideal.

\medskip
\noindent\textbf{Approximation with the marking fixed.}
Theorem~\ref{intro:finite-oe} gives an orbit equivalence
realizing a prescribed isomorphism. A given homeomorphism
realizing that isomorphism need not itself carry orbits onto
orbits, as multiplication by three on the dyadic odometer
illustrates (Section~\ref{sec:af}). Can we approximate this
homeomorphism by orbit equivalences while keeping its action
on every clopen label?

Write $[R]$ for the homeomorphisms with graph in an equivalence
relation $R$, and $[T]$ for the full group of the orbit relation
of $T$. Closures are taken among homeomorphisms, for uniform
convergence of maps and inverses. For minimal systems the role
of invariant probabilities in the full group closure goes back
to Glasner and Weiss \cite{GWFull} and Giordano, Putnam and
Skau \cite{GPSFull}. In this case even an abstract isomorphism
of the full group closures implies orbit equivalence
\cite[Proposition~5.1]{IMFull}. We consider a given homeomorphism
between the spaces and its action on the local data.

\Needspace{14\baselineskip}
\begin{introtheorem}[Approximation]\label{intro:approximation}
Let $(X_j,T_j)$ be aperiodic Cantor systems with closed unions
of minimal components. Suppose a homeomorphism $h:X_1\to X_2$
and an orbit equivalence $g_0:X_1\to X_2$ realize the same
pointed isomorphism $\varphi$. Fix a compact cut $P_2\subseteq
Y_2$ meeting each minimal component once. For every finite
clopen partition $\mathcal P$ of $X_1$ there is an orbit equivalence $g$
realizing $\varphi$ such that
\[
       g(C)=h(C)\quad(C\in\mathcal P),\qquad
       g\in[R_{P_2}]g_0 .
\]
Thus $h$ is a limit of
orbit equivalences with the marking $\varphi$ and the orbit
correspondence of $g_0$.

Alternatively, if $Z\subseteq X_1$ is closed invariant and
$h|_Z$ is an orbit equivalence onto $h(Z)$, one may prescribe
$g|_Z=h|_Z$, retaining the partition images and the marking,
and retaining the orbit correspondence of $g_0$ off $Z$.
\end{introtheorem}

Once $g_0$ is given, Theorem~\ref{intro:approximation}
requires no residual hypothesis. For a fixed partition
$\mathcal P$ one may even prescribe a different orbit equivalence
$b:Y_1\to Y_2$ realizing the induced boundary marking. The
necessary and sufficient condition for retaining the partition
images is
\[
           b(C\cap Y_1)=h(C)\cap Y_2\qquad(C\in\mathcal P).
\]
The orbit correspondence of $g_0$ is retained off $Y_1$
(Theorem~\ref{oe:approximation}).

Under the hypotheses of Theorem~\ref{intro:finite-oe}, the
closure of all orbit equivalences is exactly the set of
homeomorphisms transporting the local data bijectively, or
equivalently those satisfying
\[
                   h\overline{[T_1]}h^{-1}=\overline{[T_2]}.
\]
In particular, for a single system satisfying the hypotheses,
the normalizer of $[T]$ is dense in the normalizer of
$\overline{[T]}$ in $\operatorname{Homeo}(X)$.
See Theorem~\ref{oe:approximation} and the discussion following
Proposition~\ref{oe:three-closures}.

For a single system with $Y$ closed we can compare the full
groups without any residual hypothesis. The topological full
groups $[[R_P]]$ and $[[T]]$ are given by compact-open bisections
of $R_P$ and by powers of $T$ on finite clopen partitions,
respectively. The three groups in
\[
 \overline{[[R_P]]}\ \subseteq\ \overline{[[T]]}\
       \subseteq\ \overline{[R_P]}=\overline{[T]}
\]
are the stabilizers of all clopen classes in the respective monoids
\[
             L^+\longrightarrow\V(A_T)
                    \longrightarrow\V(A_T)^{\rm red}.
\]
The last group fixes every invariant open set and each of its
invariant Radon measures individually. Each inclusion is equality
precisely when the corresponding map is injective. For finitely
many components the first inclusion is equality precisely when
the index map vanishes. Both inclusions can be strict in the
same system (Example~\ref{oe:strict-closures}).

Sections~\ref{sec:abstract-inputs}--\ref{sec:dyn-general-range}
develop the crossed-product invariant and construct the ordered
diagrams for Theorem~\ref{intro:finite-lattice-range}. After
the reduction in Sections~\ref{sec:radical}--\ref{sec:af},
Section~\ref{sec:unified-oe} proves
Theorems~\ref{intro:finite-oe} and~\ref{intro:approximation}
by orbital matching, absorption and gluing. Throughout, AF
relations are AF \'etale equivalence relations.

\Needspace{6\baselineskip}

\medskip
\noindent\textbf{Acknowledgements.}
The work was carried out using ChatGPT.
The first author is supported by an NSERC Discovery Grant,
the second author is supported by an NNSF Grant of China
(No.~12671150), and the third author is supported by a
Simons Foundation Grant (MP-TSM-00002606).

\section{The extension invariant and the abstract input}
\label{sec:abstract-inputs}

We recall the invariant of Part~I \cite{ENI} and isolate two
uses of the local index relations. First, these relations tell
us which projection classes in an ordered AF cover become
equal in the middle monoid. Second, when the quotient comes
from finitely many minimal Cantor systems, the relations
determine the component indices up to sign. This explains why
the pointed middle monoid suffices for classification, while
the dynamical range problem retains the chosen generators.
All algebras in this section are separable.

\medskip
\noindent\textbf{Projection monoids and native scales.}
Write $\M_\infty(D)=\bigcup_{n\geq1}\M_n(D)$, with embeddings
$x\mapsto\diag(x,0)$. The monoid $\V(D)$ consists of the
Murray--von Neumann classes of projections in $\M_\infty(D)$,
with $[p]+[q]=[p\oplus q]$. Thus $[p]=[q]$ if, after adjoining
zero corners, $p=v^*v$ and $q=vv^*$ for some partial isometry
$v$. We use the algebraic preorder $x\leq y$ if $x+z=y$ for
some $z$. An order ideal is a hereditary submonoid.

The \emph{native scale} $\Sigma(D)$ consists of the classes
represented by projections in $D$ itself. It is hereditary,
since a subequivalence to a projection in $D$ gives a representative
under that projection. For unital $D$ we have
$\Sigma(D)=[0,[1_D]]$. Write $G(M)$ for the group completion of
a commutative monoid $M$. For AF algebras we identify
$\V(D)=\Kzero(D)^+$ and $G(\V(D))=\Kzero(D)$. We retain the
monoid of the middle algebra, where cancellation can fail.

Consider a unital extension
\begin{equation}\label{eq:pi-input-extension}
 0\longrightarrow I\longrightarrow E\overset{q}{\longrightarrow}Q
 \longrightarrow0
\end{equation}
with $I$ AF and $Q$ a unital RR0 \AT{} algebra. We also write
$q$ for the induced map of projection monoids. For
$y=[p]\in\V(Q)$, $p\in\M_n(Q)$, put
\[
 H_Q(y)=\im\bigl(\Kone(p\M_n(Q)p)\longrightarrow\Kone(Q)\bigr).
\]
This is the image of the $\Kone$ group of the ideal generated
by the entries of $p$, by full-corner Morita invariance. Thus it
depends only on $y$, and $y\leq nz$ implies
$H_Q(y)\subseteq H_Q(z)$.

The marked invariant is
\begin{equation}\label{eq:pi-input-invariant}
 \Inv(E,I)=
 \bigl(\V(I)\longrightarrow\V(E)\longrightarrow\V(Q),
        \Sigma(I),\Sigma(E),\Sigma(Q),[1_E],
        \Ellgr(Q),\partial_E\bigr).
\end{equation}
Here $\partial_E:\Kone(Q)\to\Kzero(I)$ is the index map.
In Elliott's graded dimension range $\Ellgr(Q)$, the odd
fibre of the graded positive cone over $y$ is $H_Q(y)$.
Restricting $y$ to $\Sigma(Q)$ gives the graded scale
\cite[Lemma~2.3]{ENI}.

For another such extension $(B,J)$ put $R=B/J$. A unital
morphism of the marked invariants is given by a unit-preserving
monoid map $\Theta:\V(E)\to\V(B)$ carrying $\V(I)$ into
$\V(J)$ and a group homomorphism $\eta:\Kone(Q)\to\Kone(R)$
such that
\[
 G(\theta_I)\partial_E=\partial_B\eta,\qquad
 \eta(H_Q(y))\subseteq H_R(\theta_Q(y))\quad(y\in\V(Q)).
\]
Indeed, restriction and passage to the algebraic ideal quotient
give the unique endpoint maps $\theta_I,\theta_Q$ completing
the diagram. The unit determines the middle and quotient scales,
and intersecting the middle scale with the ideal gives its
native scale. Thus all scale conditions are automatic
\cite[Definition~2.2, Lemma~2.3 and Remark~7.3]{ENI}.
An isomorphism has an inverse of the same kind, so its support
inclusions are equalities.

If $Q=\bigoplus_{i=1}^k Q_i$ with simple summands, then
\[
 H_Q(y)=\bigoplus_{i:y_i\ne0}\Kone(Q_i).
\]
For an isomorphism the minimal nonzero order ideals of the
quotient monoids determine the permutation of summands.
The odd map must respect this permutation. A summand with zero
$\Kone$ contributes nothing to the support subgroup.

\begin{theorem}[Abstract classification input]
\label{pi:classification-input}
For two extensions as in \eqref{eq:pi-input-extension}, unital
homomorphisms $E\to B$ carrying $I$ into $J$, up to approximate
unitary equivalence by unitaries in $B$, correspond bijectively
to unital morphisms of the marked invariants. Every invariant
isomorphism is induced by a unital isomorphism carrying $I$ onto $J$.
\end{theorem}
\begin{proof}
This is \cite[Theorem~7.15]{ENI}. The prescribed maps are on
the invariant. No particular algebra maps on the two endpoints
are fixed in advance.
\end{proof}

\medskip
\noindent\textbf{The local index test.}
Put $G=\Kzero(I)$ and $P=G^+$. Part~I, Section~11,
writes $J$ for $G^+$ and $P$ for $\V(Q)$.
For a commutative monoid $M$
containing $P$ as an order ideal, write
\[
 \operatorname{Stab}_M(m)=
 \{a-b\in G:a,b\in P,\ m+a=m+b\}.
\]
We use the algebraic ideal quotient $M/P$. Two elements $m,v$
have the same image precisely when $m+a=v+b$ for some $a,b\in P$.
A refinement of $x_1+x_2=z_1+z_2$ is a matrix over $M$ with
row sums $x_i$ and column sums $z_j$. Full refinement means
that every such equality admits a refinement.

\begin{theorem}[Abstract range input]
\label{pi:range-input}
Fix an AF algebra $I$, a nonzero unital RR0 \AT{} algebra $Q$
and a homomorphism $\delta:\Kone(Q)\to G$. Let $M$ be a
commutative monoid containing $P$ as an order ideal. Suppose
every equality $x+y=z+a$ with $a\in P$ admits a refinement.
Let $u\in M$ and let $q:M\to\V(Q)$ induce an isomorphism
$M/P\cong\V(Q)$ with
\[
 q(u)=[1_Q],\qquad P\cap[0,u]=\Sigma(I).
\]
There is an extension \eqref{eq:pi-input-extension} realizing
the given monoid diagram, unit $u$, scales and index $\delta$
if and only if
\begin{equation}\label{eq:pi-local-identity}
 \operatorname{Stab}_M(m)=\delta(H_Q(qm))\qquad(m\in M).
\end{equation}
In this case $E$ has real rank zero and $M$ is a countable conical
refinement monoid with order unit $u$.

If $M$ has full refinement and $Q=\bigoplus_{i=1}^k Q_i$ with
simple summands, it suffices to test one lift $m_i$ of each
$[1_{Q_i}]$. For infinite cyclic $\Kone(Q_i)=\Z e_i$ these tests are
\[
           \operatorname{Stab}_M(m_i)=\Z\delta(e_i)
                \qquad(1\leq i\leq k).
\]
\end{theorem}
\begin{proof}
The equivalence and the assertions about the realization follow
from \cite[Theorem~13.1 and Proposition~11.1]{ENI}.
For the shorter test assume full refinement. The preliminary
argument of \cite[Theorem~13.1]{ENI} gives countability,
conicality and the order unit before the local test. By
\cite[Lemma~11.2]{ENI} the stabilizer $S_y$ of a lift of $y$
is independent of the lift and $S_{y+z}=S_y+S_z$. Thus
$y\leq nz$ implies $S_y\subseteq S_z$. A nonzero class in a
simple summand and the unit of that summand each dominate
the other up to a finite multiple, by fullness. Consequently
\[
 S_y=\sum_{i:y_i\ne0} S_{[1_{Q_i}]},
 \qquad \delta(H_Q(y))=\sum_{i:y_i\ne0}\delta(\Kone(Q_i)).
\]
This proves the assertion, including the zero fibre where
both subgroups vanish.
\end{proof}

We call the data in Theorem~\ref{pi:range-input} satisfying
\eqref{eq:pi-local-identity} \emph{admissible}. With only the stated refinement hypothesis,
one must test all of $M$ before invoking full refinement.

\begin{proposition}[Local stabilizers in an actual extension]
\label{pi:local-stabilizer-input}
In \eqref{eq:pi-input-extension}, $M=\V(E)$ is a countable
conical refinement monoid with order unit $[1_E]$. Inclusion
identifies $P$ with an order ideal. We have $M/P\cong\V(Q)$ and
$P\cap[0,[1_E]]=\Sigma(I)$. For $m\in M$ and $a,b\in P$,
\[
       m+a=m+b\quad\Longleftrightarrow\quad
       a-b\in\partial_E(H_Q(qm)).
\]
\end{proposition}
\begin{proof}
Apply \cite[Proposition~11.1 and Lemma~11.2]{ENI}.
Cancellation of ideal summands makes the equality depend only
on $a-b$, as detailed below. If $Q=0$ the assertion reduces
to AF cancellation.
\end{proof}

\begin{lemma}[Ideal cancellation and fibre coordinates]
\label{pi:fiber-input}
Let $P=G^+$ be an order ideal of a commutative monoid $M$
and $q$ its algebraic ideal quotient map. Suppose every
$x+y=z+a$ with $a\in P$ admits a refinement. Then ideal
summands cancel throughout $M$. For $qv=qm$ one can write
\[
 v=(m-a)+b,\qquad a,b\in P,\quad a\leq m,
\]
where $m-a$ denotes the unique complement of $a$ in $m$.
The stabilizer is a subgroup $S_{qm}$ depending only on $qm$. Two such
expressions agree exactly when their offsets $b-a$ differ by
an element of this subgroup.
\end{lemma}
\begin{proof}
Refine $v+a=w+a$ with rows $(p,c),(d,h)$. The two sums
$d+h=c+h$ lie in $P$, so $c=d$ by cancellation in $P$.
This proves $v=w$. If $a-b=c-d$ in $G$, then $a+d=c+b$.
Adding $d$ and cancelling $b$ shows that $m+a=m+b$ is
equivalent to $m+c=m+d$. Addition and interchange of the
two terms give the subgroup property.

For $qv=qm$ write $v+i=m+j$ with $i,j\in P$. Adding
and cancelling ideal terms shows that the stabilizers agree.
Refinement gives $v=p+b$, $m=p+a$ with $a,b\in P$.
To compare two expressions add $a+a'$ to both. The comparison
becomes $m+b+a'=m+b'+a$, as required. This is the part of
\cite[Lemma~11.2]{ENI} that only uses refinements with an
ideal summand.
\end{proof}

\medskip
\noindent\textbf{The ordered AF cover.}
For the dynamical construction we need the order before passing
to the local index relations. We record the interval properties
of the cover here since they control the ideals used in
Section~\ref{sec:dyn-general-range}.

\begin{theorem}[An ordered AF cover from a compatible presentation]
\label{pi:cover-input}
For admissible data there is a countable dimension group
$(L,L^+,\widetilde u)$ with order unit, an ordered exact sequence
\begin{equation}\label{eq:pi-cover-sequence}
 0\longrightarrow G\longrightarrow L
   \xrightarrow{\ \pi\ }\Kzero(Q)\longrightarrow0
\end{equation}
and a surjective monoid map $\rho:L^+\to M$ fixing $P$ with
$\rho(\widetilde u)=u$ and $q\rho=\pi|_{L^+}$. Here $G$ is an
order ideal with its given order and $\pi(L^+)=\V(Q)$.
For $t\in L^+$ and $y=\pi(t)$,
\begin{equation}\label{eq:pi-cover-congruence}
             \rho^{-1}(\rho(t))=t+\delta(H_Q(y))\subseteq L^+.
\end{equation}
For every $t\in L^+$ we have
\[
 \rho([0,t])=[0,\rho(t)],\qquad
 P\cap[0,t]=P\cap[0,\rho(t)].
\]
In particular $\rho$ maps the native scale onto $[0,u]$.
Moreover,
\[
         \rho(s)\leq\rho(t)\quad\Longrightarrow\quad s\leq 2t
                      \qquad(s,t\in L^+).
\]
Direct and inverse image under $\rho$ identify the order ideals
of $L^+$ and $M$, preserving the residual ideals and the quotient
labels.
\end{theorem}
\begin{proof}
Retain the AF cones before taking the supported quotients in
\cite[Theorem~11.4 and Remark~11.5]{ENI}. The triangular maps
fix $G$ and induce the rank maps on the quotients. Their limit
gives \eqref{eq:pi-cover-sequence} and $\rho$, with $\pi$ denoted
by $\lambda$ in that remark. The entire translate $t+S_y$ is positive and
equals the fibre of $\rho$ through $t$.
Now $S_y=\delta(H_Q(y))$ by \eqref{eq:pi-local-identity}.

For $\rho(t)=v+w$ lift $v,w$ to $a,b\in L^+$.
Then $t-a-b\in S_{qv+qw}=S_{qv}+S_{qw}$. Add the two
parts to $a,b$ respectively. The corrected lifts are positive,
have the same images and sum to $t$. An ideal term stays fixed
since $S_0=0$. This proves both interval assertions, as in
\cite[Lemma~12.1]{ENI}.

If $\rho(s)\leq\rho(t)$, take $r\leq t$ with $\rho(r)=\rho(s)$.
Then $r-s\in S_{\pi(r)}$, so $2r-s=r+(r-s)\in L^+$.
Hence $s\leq 2r\leq 2t$. Interval lifting makes the image of
every order ideal hereditary. The bound shows that each such
ideal is the full inverse image of its image. Surjectivity
gives the other inverse identity.
\end{proof}

\medskip
\noindent\textbf{Quotients with cyclic odd groups.}
For a minimal Cantor system the implementing unitary gives a
generator of the infinite cyclic odd group. We retain these
generators in the dynamical range problem. Allowing changes of
sign simplifies the classification of the algebras.

\Needspace{9\baselineskip}
\begin{theorem}[Lifting maps of projection monoids]
\label{pi:cyclic-lifting}
Let $(E,I)$ and $(B,J)$ be as in
Theorem~\ref{pi:classification-input}. Suppose
$Q=\bigoplus_{i=1}^k Q_i$ with $Q_i$ simple and
$\Kone(Q_i)=\Z e_i$ infinite cyclic. Put $x_i=\partial_E(e_i)$ and
$u_i=[1_{Q_i}]\in\V(Q)$.

\begin{enumerate}[label=\textup{(\roman*)}]
\item Every unit-preserving monoid map $\Theta:\V(E)\to\V(B)$
carrying $\V(I)$ into $\V(J)$ is induced by a unital
homomorphism carrying $I$ into $J$. The approximate unitary
equivalence classes of such lifts are parametrized by
\[
 \prod_{i=1}^k
 \{g\in H_R(\theta_Q(u_i)):\partial_B(g)=G(\theta_I)x_i\}.
\]
\item Suppose also that $R$ is a finite direct sum of simple
algebras with infinite cyclic $\Kone$ in each summand.
Every unit-preserving monoid isomorphism $\Theta$ carrying
$\V(I)$ onto $\V(J)$ is induced by an isomorphism carrying
$I$ onto $J$. For fixed $\Theta$ there are exactly $2^r$
approximate unitary equivalence classes of such isomorphisms,
where $r=\#\{i:x_i=0\}$.
\item If, in \textup{(ii)}, neither $I$ nor $J$ has a nonzero
unital quotient, the condition on the ideal monoids is automatic.
Thus $(\V(E),[1_E])$ is a complete invariant in this class.
\end{enumerate}
\end{theorem}
\begin{proof}
Choose $m_i$ over $u_i$. Proposition~\ref{pi:local-stabilizer-input}
gives
\[
 G(\theta_I)(\Z x_i)
 =G(\theta_I)(\operatorname{Stab}_{\V(E)}(m_i))
 \subseteq\operatorname{Stab}_{\V(B)}(\Theta m_i)
 =\partial_B(H_R(\theta_Q(u_i))).
\]
Thus each factor in \textup{(i)} is nonempty. Choose $g_i$ in
that factor and set $\eta(e_i)=g_i$. If $y$ has nonzero
$i$th coordinate, $u_i\leq ny$ for some $n$, so
$g_i\in H_R(\theta_Q(y))$. This gives all support conditions.
Conversely these conditions at $u_i$ and the index equation
force precisely the displayed choices. Apply
Theorem~\ref{pi:classification-input}.

In \textup{(ii)} apply $\Theta^{-1}$ for equality. For the
induced permutation $\sigma$ and target generators $e'_j$ put
$x'_j=\partial_B(e'_j)$. Then $G(\theta_I)(\Z x_i)=\Z x'_{\sigma(i)}$.
Since $\Kzero(J)$ is torsion free, we have
$G(\theta_I)x_i=\varepsilon_i x'_{\sigma(i)}$ for a sign
$\varepsilon_i$, uniquely determined unless both sides vanish.
An odd isomorphism respecting supports must take
$e_i$ to $\varepsilon_i e'_{\sigma(i)}$, and all the indicated
choices give invariant isomorphisms. Theorem~\ref{pi:classification-input}
realizes each by an isomorphism and distinguishes their
approximate unitary equivalence classes.

For \textup{(iii)}, $\V(I)$ is the intersection of the
maximal proper order ideals of $\V(E)$.
Indeed a projection whose quotient is nonzero in every summand
is full. The ideal $D$ generated by its entries maps onto $Q$, so
$E=D+I$ and $E/D\cong I/(D\cap I)$ must vanish by hypothesis.
The class of a full projection is an order unit,
since $1_E$ is subequivalent to a finite sum of copies of it.
Thus a proper order ideal must miss some summand entirely,
for otherwise adding one class reaching each summand would give
an order unit. The kernels of the component maps
$\V(E)\to\V(Q_i)$ are proper and pairwise incomparable by
surjectivity onto $\V(Q)$. They are therefore exactly the
maximal proper order ideals, proving the claim. The same
argument applies to $\V(J)$ in $\V(B)$.
\end{proof}

\section{The crossed-product structure and index maps}
\label{sec:cantor-application}

Let $X$ be a Cantor set and let $h:X\to X$ be a homeomorphism with
precisely $k<\infty$ minimal nonempty closed invariant subsets
$Y_1,\ldots,Y_k$. Distinct minimal subsets are disjoint. Set
\[
 Y=\bigcup_{i=1}^kY_i,\qquad U=X\setminus Y,\qquad
 A_h=C(X)\rtimes_h\mathbb Z,\qquad
 I_h=C_0(U)\rtimes_h\mathbb Z.
\]
For aperiodic systems we shall verify the hypotheses of
Theorem~\ref{pi:cyclic-lifting}. We allow periodic minimal
components in the structural results that do not require
aperiodicity.

Our convention for the canonical implementing unitary is
$ufu^*=f\circ h^{-1}$. Since $\mathbb Z$ is amenable, there is a short
exact sequence
\begin{equation}\label{eq:cantor-extension}
 0\longrightarrow I_h\longrightarrow A_h
 \overset{q_h}{\longrightarrow}
 Q_h:=\bigoplus_{i=1}^k\bigl(C(Y_i)\rtimes_{h|_{Y_i}}\Z\bigr)
 \longrightarrow0.
\end{equation}
The map on the quotient is induced by restriction of coefficient
functions. Neither a stability assumption on $I_h$ nor a restriction on
the number of invariant measures is imposed.

\begin{proposition}\label{prop:cantor-af-ideal}
The ideal $I_h$ is AF and has no nonzero unital quotient.
If $h$ is aperiodic, each summand of $Q_h$ is a simple unital
\AT{} algebra of real rank zero, and $A_h$ has real rank zero.
\end{proposition}
\begin{proof}
There is no nonempty compact invariant subset of $U$, since
each such set would contain a minimal component.
For a compact-open set $D\subseteq U$, consecutive visits to $D$
have bounded length. Otherwise a limit of midpoints of arbitrarily
long orbit segments in $D$ would have its whole orbit in $D$.

Partition $D$ into maximal consecutive orbit segments. The bases
\[
 B_l=\{x\in D:h^{-1}x,h^lx\notin D,\quad
                 h^jx\in D\ (0\leq j<l)\}
\]
are clopen, and the levels $h^jB_l$, $0\le j<l$, partition $D$.
Consequently
\[
 \Cstar(C(D),\one_Du\one_D)
        \cong\bigoplus_{l:B_l\ne\varnothing}\M_l(C(B_l)).
\]
Indeed the matrix entries are $u^ifu^{-j}$ with $f\in C(B_l)$
and $0\le i,j<l$. The compressed shift joins successive levels
and vanishes at the tops. These AF algebras increase with $D$
and exhaust $I_h$ in the limit. For a monomial $fu^n$ with
$f\in C_c(U)$ take $D$ containing all translates of $\supp f$
from exponent $0$ to $-n$.

The projections $\one_D$ form an approximate identity. In a
nonzero unital quotient, one of them must therefore map to the
unit. Since the quotient is AF and finite, the partial isometries
$u^n\one_D\in I_h$ show that every $\one_{h^nD}$ maps to the
unit. Thus the sets $h^nD$ have the finite intersection property.
Their intersection would be a nonempty compact invariant subset
of $U$.

A minimal component with an isolated point is a finite orbit.
Indeed the open orbit of that point is the whole component by
minimality, and compactness makes it finite. Thus under
aperiodicity the components are Cantor sets. The minimal Cantor
crossed products are simple unital RR0 \AT{} algebras
\cite{PutnamCantor,Putnam,BNS}. Since the exponential boundary
map has target $\Kone(I_h)=0$, the middle algebra has real
rank zero by \cite[Proposition~2.12]{ENI}.
\end{proof}

\begin{remark}\label{rem:residual-simple-nonelementary}
The ideal $I_h$ has no nonzero elementary ideal. Every periodic
orbit is a minimal component, so the action on $U$ is free.
By exactness of $\Z$ and \cite[Theorem~1.20]{Sierakowski},
each nonzero ideal of $I_h$ contains $\one_C$ for a nonempty
compact-open set $C\subset U$. Its corner contains $C(C)$,
which is infinite dimensional since $X$ has no isolated points.
Every nonzero projection corner of an elementary algebra is
finite dimensional.
\end{remark}

\begin{proposition}\label{prop:cantor-canonical-ideal}
The ideal $I_h$ is the largest AF ideal of $A_h$.
In particular every isomorphism $A_h\to A_{h'}$ between crossed
products of this form carries $I_h$ onto $I_{h'}$.
\end{proposition}
\begin{proof}
Each summand $Q_{h,i}=C(Y_i)\rtimes\Z$ has $\Kone$ infinite
cyclic, generated by its implementing unitary \cite{PV,Putnam}.
If $Y_i$ is infinite, $Q_{h,i}$ is simple and hence has no
nonzero AF ideal. For a periodic orbit of length $p$, the
summand is $\M_p(C(\T))$, where every nonzero projection is
full by constancy of rank. Again there is no nonzero AF ideal.
An AF ideal of $A_h$ has AF image in every summand, so it lies
in $I_h$. Apply Proposition~\ref{prop:cantor-af-ideal}.
\end{proof}

For aperiodic $h$ the full marked invariant includes the index
of each implementing unitary. For the abstract isomorphism
problem we can recover the corresponding cyclic subgroups from
the projection monoid itself.

\begin{corollary}[Classification by the pointed projection monoid]
\label{cor:cantor-classification}
Let $(X,h)$ and $(X',h')$ be aperiodic Cantor systems, each with
finitely many minimal components. Their crossed products are
isomorphic if and only if
\[
            (\V(A_h),[1_{A_h}])\cong
            (\V(A_{h'}),[1_{A_{h'}}]).
\]
Every such monoid isomorphism is induced by a unital isomorphism
carrying $I_h$ onto $I_{h'}$. For a fixed monoid isomorphism
there are exactly $2^r$ approximate unitary equivalence classes
of isomorphisms inducing it, where $r$ counts the component
implementing unitaries with zero index. Every prescribed
isomorphism of the full marked invariants is also realized.
\end{corollary}
\begin{proof}
By Proposition~\ref{prop:cantor-af-ideal} and the proof of
Proposition~\ref{prop:cantor-canonical-ideal}, including
$\Kone(Q_{h,i})\cong\Z$, Theorem~\ref{pi:cyclic-lifting}\,\textup{(ii)--(iii)}
applies.
In particular the intersection of the maximal proper order ideals
of $\V(A_h)$ is $\V(I_h)$, and similarly for $h'$. The theorem
now gives the lifting and the count. The converse is functoriality.
For a prescribed isomorphism of full invariants apply
Theorem~\ref{pi:classification-input}.
\end{proof}

The count concerns isomorphisms. If one allows all unital
homomorphisms inducing the given monoid isomorphism, the odd
map on each zero-index summand may be multiplication by any
integer in the corresponding generators. On the other summands
it is forced. This follows from
Theorem~\ref{pi:cyclic-lifting}\,\textup{(i)}.

\begin{remark}[Stable classification]\label{rem:cantor-scope}
In the same class the monoid without its distinguished unit
classifies up to stable isomorphism, again with realization of
every monoid isomorphism. Indeed, let $\Theta:\V(A_h)\to\V(A_{h'})$
be an isomorphism. It still matches the ideal monoids by the
intersection description. Represent $\Theta([1_{A_h}])$ by
$p\in\M_n(A_{h'})$. Its class is an order unit, so $p$ is full.
Inclusion of $B=p\M_n(A_{h'})p$ identifies $\V(B)$ with
$\V(A_{h'})$ and $\V(p\M_n(I_{h'})p)$ with $\V(I_{h'})$.
For surjectivity use domination by a multiple of $[p]$, and for
injectivity compress the implementing partial isometry to the
supporting corners.

The new quotient summands are full corners of matrix algebras
over the old ones. They retain simplicity, real rank zero and
$\Kone\cong\Z$. They are \AT{} since one may represent the
cutting projection at a circle stage up to unitary equivalence
and compress the later stages, using triviality of vector bundles
over the circle. Theorem~\ref{pi:cyclic-lifting}\,\textup{(ii)}
gives an isomorphism $A_h\to B$ with the required monoid map.
Brown's full-corner theorem \cite[Corollary~2.6]{BrownCorner}
gives the stable isomorphism. Its multiplier partial isometry
carries each projection to one equivalent to its inclusion,
so the induced map is indeed $\Theta$. The converse follows
from stability of $\V$. These conclusions concern the abstract algebras.
They do not prescribe an isomorphism of the canonical diagonals
or assert orbit equivalence.
\end{remark}

\Needspace{9\baselineskip}
We now compute the kernel of the index, allowing invariant
clopen decompositions and periodic minimal components.

\begin{lemma}\label{lem:cantor-clopen-atoms}
The Boolean algebra of $h$-invariant clopen subsets of $X$ is finite.
Let its nonempty atoms be $X_1,\ldots,X_c$. Then
$1\le c\le k$, each $Y_i$ is contained in exactly one $X_\ell$, and
\[
 C(X,\mathbb Z)^h
 =\bigoplus_{\ell=1}^c\mathbb Z\chi_{X_\ell}.
\]
\end{lemma}
\begin{proof}
Every nonempty invariant clopen set contains a minimal subset. If two
invariant clopen sets contain exactly the same $Y_i$, their symmetric
difference, if nonempty, would contain a minimal component belonging
to exactly one of the two lists. Hence
the two clopen sets are equal. The Boolean algebra thus injects into
the set of subsets of $\{1,\ldots,k\}$ and is finite. Its atoms form an
invariant clopen partition of $X$, and each atom contains at least one
$Y_i$, proving $c\le k$.

An invariant continuous integer-valued function has finite range and
invariant clopen level sets. Each level set is a union of atoms, so the
function is constant on every $X_\ell$. The characteristic functions of
the atoms are invariant and have disjoint supports, which proves the
displayed formula.
\end{proof}

\begin{proposition}\label{prop:cantor-index-rank}
With the notation of Lemma~\ref{lem:cantor-clopen-atoms}, there are natural
identifications
\[
 \Kone(A_h)\cong\mathbb Z^c,
 \qquad \Kone(Q_h)\cong\mathbb Z^k.
\]
If
$S_\ell=\{i:Y_i\subset X_\ell\}$, the quotient homomorphism on $\Kone$
is
\begin{equation}\label{eq:cantor-k1-restriction}
 \mathbb Z^c\longrightarrow\mathbb Z^k,
 \qquad
 (n_1,\ldots,n_c)\longmapsto
 (n_{\ell(i)})_{i=1}^k,
\end{equation}
where $\ell(i)$ is determined by $i\in S_{\ell(i)}$. Consequently,
\begin{equation}\label{eq:cantor-index-image}
 \operatorname{im}\partial_h
 \cong
 \mathbb Z^k\Big/
 \sum_{\ell=1}^c
 \mathbb Z\left(\sum_{i\in S_\ell}e_i\right)
 \cong\mathbb Z^{k-c}.
\end{equation}
\end{proposition}
\begin{proof}
The Pimsner--Voiculescu sequence, together with
$\Kone(C(X))=0$ and $\Kzero(C(X))\cong C(X,\mathbb Z)$, identifies
\[
 \Kone(A_h)\cong
 \ker(\id-h_*:C(X,\mathbb Z)\to C(X,\mathbb Z))
 =C(X,\mathbb Z)^h;
\]
see \cite{PV}. Lemma~\ref{lem:cantor-clopen-atoms} gives
$\Kone(A_h)\cong\mathbb Z^c$. The same computation on each minimal
$Y_i$ gives $\Kone(C(Y_i)\rtimes\mathbb Z)\cong\mathbb Z$, because an
invariant continuous integer-valued function on a minimal system is
constant. These identifications are natural for restriction.

More explicitly, the basis element for $X_\ell$ is represented by
\[
 u_\ell=\chi_{X_\ell}u+(1-\chi_{X_\ell})\in A_h.
\]
In the quotient summand corresponding to $Y_i$, this becomes the
implementing unitary when $i\in S_\ell$ and becomes the identity
otherwise. This proves \eqref{eq:cantor-k1-restriction}.

Since $I_h$ is AF, exactness gives
\[
 0\longrightarrow \Kone(A_h)\longrightarrow \Kone(Q_h)
 \overset{\partial_h}{\longrightarrow}\Kzero(I_h).
\]
The first isomorphism in \eqref{eq:cantor-index-image} follows. The
sets $S_\ell$ partition $\{1,\ldots,k\}$. In each set choose an index
$i_\ell$. The relation $\sum_{i\in S_\ell}e_i=0$ eliminates
$e_{i_\ell}$ with coefficient one and imposes no further relation on
the other basis vectors. The quotient is therefore free of rank
$\sum_\ell(|S_\ell|-1)=k-c$.
\end{proof}

\begin{remark}\label{rem:cantor-index-indec}
When there is no proper nonempty invariant clopen subset, $c=1$ and
\eqref{eq:cantor-index-image} becomes
\[
 \operatorname{im}\partial_h\cong
 \mathbb Z^k/\mathbb Z(1,\ldots,1)\cong\mathbb Z^{k-1},
\]
recovering \cite[Theorem~3.7]{BNS}. For a general system with finitely
many minimal components the rank is $k-c$.
The same Pimsner--Voiculescu computation gives the group formula
\[
 \Kzero(A_h)\cong
 C(X,\mathbb Z)/\{f-f\circ h^{-1}:f\in C(X,\mathbb Z)\}.
\]
The kernel description also explains the signs in
Corollary~\ref{cor:cantor-classification}. In the aperiodic case
$\partial_h(e_i)=0$ precisely when $S_{\ell(i)}=\{i\}$.
A compatible signed permutation on the quotient $\Kone$ groups
takes one index kernel onto the other. The minimal nonempty
supports of kernel vectors are the blocks $S_\ell$, so it matches
these blocks. Applying it to their indicators shows that the
signs are constant on each block.

There is a useful consequence for residual quotients. For any
invariant open $W\subseteq U$ put $F=X\setminus W$,
$G=\Kzero(I_h)$ and $J=\Kzero(C_0(W)\rtimes_h\Z)\subseteq G$.
The restriction to $F$ has the same minimal components. The
argument above uses only compactness and zero-dimensionality,
so $\partial_h^{-1}(J)$ is again the subgroup of vectors constant
on the blocks given by the invariant clopen atoms of $F$.
Moreover
\[
                  G/(J+\im\partial_h)\ \text{is torsion free}.
\]
Indeed naturality and exactness embed this group in
$\Kzero(C(F)\rtimes_h\Z)$. If $nf=g-g\circ h^{-1}$ on $F$
for integer-valued continuous functions and $n\geq1$, the residue
of $g$ in $\{0,\ldots,n-1\}$ is invariant. Subtract it from $g$
and divide by $n$ to see that $f$ is a coboundary.
\end{remark}

\begin{remark}
For an aperiodic Cantor system each minimal component is itself
a Cantor set. A periodic orbit of length $p$ would contribute
$\M_p(C(\mathbb T))$ to the quotient, outside the simple RR0 \AT{}
quotient class used in the realization theorem.
\end{remark}

\subsection{Integer-valued functions and local coboundaries}
\label{subsec:dynamic-function-invariant}

The description of the projection monoid itself works for
\emph{every} homeomorphism of a compact metrizable zero-dimensional
space. We allow periodic points and infinitely many minimal
components through Theorem~\ref{thm:dynamic-local-function-monoid}.
The extension data will then bring us back to the finite family
of minimal components.

For an invariant open set $W\subseteq X$ put
\[
 A_W=C_0(W)\rtimes_h\Z,\qquad
 B_h(W)=\{b-b\circ h^{-1}:b\in C_c(W,\Z)\}.
\]
We extend functions by zero. On a closed invariant set we use
the same notation for the restricted system. The local
Pimsner--Voiculescu sequence \cite{PV} gives
\begin{equation}\label{eq:dynamic-local-coinvariants}
              \Kzero(A_W)\cong C_c(W,\Z)/B_h(W).
\end{equation}
Here $\Kone(C_0(W))=0$, and inclusion of invariant open sets
induces extension by zero on the displayed groups.

For $f\in C(X,\Z_{\geq0})$ let
\[
 p_f=\diag\bigl(\one_{\{f\geq1\}},\ldots,
                   \one_{\{f\geq\max f\}}\bigr),\qquad
 W_f=\bigcup_{j\in\Z}h^j(\supp f),
\]
with $p_0=0$. Write $X_f=\{(x,i):1\le i\le f(x)\}$. A
\emph{clopen matching} of $f$ with $g$ is a bijection
$X_f\to X_g$ given on a finite clopen partition by maps
$(x,i)\mapsto(h^j x,i')$ with fixed $i,j,i'$ on each piece.
This is equidecomposition in the clopen type semigroup
\cite{MellerayType}. A matching gives a partial isometry from
$p_f$ to $p_g$ by summing $u^j\one_C$ in entries $(i',i)$ over
the source pieces $C\times\{i\}$. The initial projections are
pairwise orthogonal, as are the final projections.

\medskip
\noindent\textbf{Matching along an orbit.}
Suppose $W_f=W_g=W$ and
$f-g=b-b\circ h^{-1}$ for some $b\in C_c(W,\Z)$. We show
that there is a clopen matching. Write $B=\|b\|_\infty$.
For $B=0$ use the identity. Otherwise compactness gives $R\ge0$
such that from any point of $\supp b$ one reaches each of
$\supp f,\supp g$ at some time in $[-R,R]$,
with the two times possibly different. We may take
$R$ integral. Put $N=B(2R+1)$.

For $x\in X$ write $f_j=f(h^jx)$ and similarly for $g,b$.
Choose integer sequences
\[
 F_0=0,\qquad F_j-F_{j-1}=f_j,\qquad G_j=F_j-b_j.
\]
Then $G_j-G_{j-1}=g_j$. In increasing order label the copies
at time $j$ on the two sides by the integers in $(F_{j-1},F_j]$
and $(G_{j-1},G_j]$, respectively. Match equal labels.

For a source label $F_{-1}<l\le0$ we claim
$G_{-N-1}<l\le G_N$. If $G_N<l$, then $b_j>0$ for
$1\le j\le N$. Each of the $B$ consecutive blocks of length
$2R+1$ in this interval contains a positive $g_j$, by applying
the choice of $R$ at its centre. Hence $G_N\ge G_0+B\ge0$,
a contradiction. If $G_{-N-1}\ge l$, then $b_j<0$ for
$-N\le j\le-1$. The same block count gives
$G_{-N-1}\le G_{-1}-B\le F_{-1}$, again impossible.

Thus the target time is unique and lies in $[-N,N]$. Changing
the origin to time $m$ subtracts $F_m$ from both sequences after
reindexing. Interchanging $f,g$ and replacing $b$ by $-b$
also changes the two labellings only by a common translation
after interchange. The reverse rule is therefore inverse to the
forward rule, including on periodic orbits. The rule uses only
finitely many values of continuous integer-valued functions.
This gives a finite clopen partition, with every displacement
bounded by $N$.

\medskip
\noindent\textbf{Diagonal representatives.}
We use the position operator in the regular representations.
The idea of using a compressed position operator to obtain
localized vectors in one dimension goes back to Kivelson
\cite{Kivelson}. See also \cite{CNN} for the spectral analysis
of the band position operator. Here a clopen partition allows
us to choose spectral cuts continuously and compatibly with
translation.

\begin{lemma}[Diagonal representatives and native scales]
\label{lem:dynamic-diagonal-representatives}
Every projection in $\M_n(A_h)$ is unitarily conjugate in
$\M_n(A_h)$ to $p_f$ with $f\le n$, padded by zeros.
For a projection over $A_W$ this conjugacy in the ambient
matrix algebra gives $\supp f\subseteq W$, and the resulting
partial isometry belongs to the matrix ideal over $W$. In particular every native scale class
of $A_W$ is represented by the characteristic function of a
compact-open subset of $W$.

For an aperiodic system with finitely many minimal components,
let $\mathcal P$ consist of one point from each component. Then
$B_{\mathcal P}=\Cstar(C(X),uC_0(X\setminus\mathcal P))$
is AF, contains $I_h$, and its image $F$ in $Q_h$ is the direct
sum of the minimal point-cut algebras. Inclusion induces a
scaled isomorphism $\V(F)\cong\V(Q_h)$.
\end{lemma}
\begin{proof}
\emph{A field of operators.}
First we allow stabilization. Given a projection, approximate it
within $1/4$ by a self-adjoint Fourier polynomial and take the
spectral cut at $1/2$. The new projection $p$ is within distance
one of the original and hence unitarily conjugate to it. It is
smooth for the gauge action, by the contour formula for the cut.

Use the regular representations on $\ell^2(\Z)\otimes\C^n$,
where a matrix function acts at $j$ by its value at $h^jx$
and $u$ acts by the bilateral shift $S$ with $S\delta_j=\delta_{j+1}$.
Let $p_x$ represent $p$ and let $D\delta_j=j\delta_j$,
suppressing the matrix factor. Define on $\operatorname{Dom}D$
\[
 T_x=p_xDp_x+(1-p_x)D(1-p_x)=D+B_x,\qquad
 B_x=(2p_x-1)[D,p_x].
\]
The gauge action is implemented by $e^{itD}$. Differentiating
once and twice gives uniform bounds for $[D,p_x]$ and
$[D,[D,p_x]]$. Indeed norm differentiability of conjugation
implies preservation of $\operatorname{Dom}D$ by differentiating
on domain vectors, and the derivative there is $i$ times the
commutator. Thus $B_x$ is bounded self-adjoint, preserves
$\operatorname{Dom}D$, and $[D,B_x]$ is uniformly bounded.
The regular fields of $p$ and its derivatives are strongly
continuous by Fourier polynomial approximation. In particular
$x\mapsto B_x$ is strongly continuous.

Each $T_x$ is self-adjoint with compact resolvent and is reduced
by $p_x$. Its resolvent at $i$ is norm continuous in $x$.
Indeed $(B_x-B_{x_0})(T_{x_0}-i)^{-1}$ tends to zero in norm by
compactness and uniform boundedness, so the resolvent identity
applies. Covariance gives
\[
 T_{h^jx}=S^{-j}T_x S^j-j,\qquad
 p_{h^jx}=S^{-j}p_x S^j.
\]

\emph{Spectral cuts.}
Choose a locally constant $a:X\to(0,1/2)$ with
$a(x)\notin\operatorname{spec}(T_x)$. Each point admits such
a cut by compact resolvent, a fixed cut works in a neighbourhood
by norm resolvent continuity, and a finite clopen refinement
gives $a$. The projections
\[
 E_x=p_x\one_{(a(x),\,1+a(hx))}(T_x)
\]
have finite rank and vary in norm. Both endpoints avoid the
spectrum by covariance. Locally the spectral projection is a
continuous compactly supported function of $T_x$ using gaps at
the endpoints. Multiplication by the strongly continuous $p_x$
preserves norm continuity here by finite rank. The successive
cuts $j+a(h^jx)$ increase from $-\infty$ to $+\infty$, whence
\[
              p_x=\sum_{j\in\Z} S^j E_{h^jx} S^{-j}
\]
as a strong orthogonal sum.

Put $f(x)=\operatorname{rank}E_x$. On a finite clopen partition
choose continuous orthonormal frames by projecting fixed local
bases and applying Gram--Schmidt. Pad them by zeros to a common
length $k=\max f$, writing $e_s(x)=0$ for $s>f(x)$.
If $k=0$ the projection is zero. Otherwise define
\[
 V_x(\delta_j\otimes\varepsilon_s)=S^j e_s(h^jx)
                  \qquad(1\le s\le k)
\]
on the standard basis. Then $V_x^*V_x=(p_f)_x$ and
$V_xV_x^*=p_x$.

\emph{Membership in the crossed product.}
On the range of $E_x$ the norm of $T_x$ is at most $3/2$.
Since $B_x$ preserves $\operatorname{Dom}D$, the domains of
$D^2$ and $T_x^2$ agree, and there
\[
     D^2=T_x^2-2B_xT_x-[D,B_x]+B_x^2.
\]
Thus $\|D^2e_s(x)\|$ is bounded uniformly in $s,x$.
The matrix function $A_l(x)$ with columns $e_s(x)(l)$ is
continuous and satisfies $\|A_l\|\le C/(1+l^2)$ for a fixed
$C$. Hence $\sum_l u^l A_l$ converges in norm in
$\M_{n,k}(A_h)$ and has fibres $V_x$. The regular family is
faithful, proving the claimed equivalence after stabilization.

\emph{The original matrix size.}
Apply this also to $1_n-p$, obtaining $p_g$. Then
$p_{f+g}\sim1_n$, by sorting diagonal entries on clopen pieces.
The quotient onto the crossed product of any closed invariant
complement shows $W_{f+g}=X$. By
\eqref{eq:dynamic-local-coinvariants}, $f+g-n\in B_h(X)$.
The matching proved above carries the $f$ and $g$ copies to
complementary diagonal projections in $\M_n(C(X))$.
These are equivalent to $p$ and $1_n-p$, respectively.
An equivalence between projections in $\M_n$ is implemented
there by compressing to the two supports. Adding the two partial
isometries gives a unitary. A final clopen permutation sorts
the diagonal to give $p_{f'}$, where $f'(x)\le n$ counts the
slots at $x$ assigned to source copies of $f$. If the original
projection belongs to the ideal over $W$, so does its conjugate.
Multiplying the conjugating unitary by the original projection
gives the required partial isometry in that ideal.

\emph{The point cut.}
Under the additional hypotheses, every open neighbourhood of $\mathcal P$ has translates covering $X$,
since its invariant closed complement after saturation contains
no minimal component. Hence $B_{\mathcal P}$ is AF
\cite[Section~3.2]{BNS}. It contains $I_h$ since it contains
$C_0(U)$ and $uC_0(U)$, which generate $I_h$ by invariance of $U$. Restriction to $Y$ gives the asserted
direct sum, since continuous functions on $Y$ vanishing on
$\mathcal P$ extend to $X$ with the same vanishing.
Apply \cite[Theorem~4.1]{PutnamCantor} at each singleton cut
and use cancellation in $F$ and $Q_h$.
\end{proof}

Define
\begin{equation}\label{eq:dynamic-local-function-relation}
 f\sim_h g\quad\Longleftrightarrow\quad
 W_f=W_g=:W\quad\text{and}\quad f-g\in B_h(W).
\end{equation}
This is an additive congruence, since supports of sums saturate
to unions and compactly supported coboundaries extend by zero.
Put $M_h=C(X,\Z_{\geq0})/\!\sim_h$.

\begin{theorem}[The projection monoid from local coboundaries]
\label{thm:dynamic-local-function-monoid}
For every homeomorphism of a compact metrizable zero-dimensional
space, the following are equivalent for $f,g\in C(X,\Z_{\ge0})$.
\begin{enumerate}[label=\textup{(\roman*)}]
\item $p_f$ and $p_g$ are Murray--von Neumann equivalent over $A_h$.
\item $f\sim_h g$.
\item There is a clopen matching of $f$ with $g$.
\end{enumerate}
Consequently the clopen type semigroup is $M_h$, and
$f\mapsto[p_f]$ gives an isomorphism
\begin{equation}\label{eq:dynamic-function-monoid}
          (M_h,[\one_X])\cong(\V(A_h),[1_{A_h}]).
\end{equation}
The ideal generated by $[f]$ corresponds to $A_{W_f}$. For each
invariant open $W$, the scale $\Sigma(A_W)$ consists precisely
of the classes of $\one_C$ for compact-open $C\subseteq W$.
\end{theorem}
\begin{proof}
The entries of $p_f$ generate the ideal $A_{W_f}$ in $A_h$.
Indeed their translates generate $C_0(W_f)$ as an ideal of
$C(X)$, and finite Fourier sums are dense in $A_{W_f}$.
Since $A_W\cap C(X)=C_0(W)$ by the conditional expectation,
equivalence forces equality of the two invariant supports.
The implementing partial isometry belongs to the common matrix
ideal by its initial support. Equality in $\Kzero(A_W)$ now
gives \textup{(ii)} by \eqref{eq:dynamic-local-coinvariants}.
The matching argument proves \textup{(ii)} implies \textup{(iii)},
and the partial isometry associated to a matching proves
\textup{(i)}. Addition is block sum after clopen permutation.
Lemma~\ref{lem:dynamic-diagonal-representatives} gives surjectivity
and all the scale assertions. Finally, projections in the ideal
generated by a projection are subequivalent to finite sums of
copies of it, giving the principal order ideal assertion.
\end{proof}

We return to a Cantor system with finitely many minimal components.
In the aperiodic case Corollary~\ref{cor:cantor-classification}
now makes $(M_h,[\one_X])$ a complete invariant of the algebra.
For the dynamical range problem we also need the signs of the
component indices.

\Needspace{18\baselineskip}
\begin{proposition}[The full marked invariant in function form]
\label{prop:dynamic-function-full-invariant}
For a Cantor system with finitely many minimal components put
\[
 G_U=C_c(U,\Z)/B_h(U),\qquad
 D_i=C(Y_i,\Z)/B_h(Y_i),
\]
with positive cones represented by nonnegative functions.
Under \eqref{eq:dynamic-function-monoid}, the projection-monoid
diagram of \eqref{eq:cantor-extension} is
\begin{equation}\label{eq:dynamic-function-diagram}
 G_U^+\longrightarrow M_h
       \longrightarrow\bigoplus_{i=1}^kD_i^+,
\end{equation}
where the maps are extension by zero and restriction. Its unit
and scales are represented by characteristic functions as above.
The quotient units are $[\one_{Y_i}]$.

Identify $\Kone(Q_h)$ with $\Z^k$ using the classes $e_i$ of
the component implementing unitaries. The corner-support
subgroup of $y=(y_i)\in\bigoplus_iD_i^+$ is
\[
 H_{Q_h}(y)=\bigoplus_{i:y_i\ne0}\Z e_i.
\]
Given $n=(n_i)\in\Z^k$, choose $F_n\in C(X,\Z)$ with
$F_n|_{Y_i}=n_i$. With the conventions
$ufu^*=f\circ h^{-1}$ and
$\partial[v]=[1-\widetilde v^*\widetilde v]
             -[1-\widetilde v\widetilde v^*]$, the index map is
\begin{equation}\label{eq:dynamic-function-index}
 \partial_h(n)=
 [F_n\circ h^{-1}-F_n]\quad\text{in }G_U.
\end{equation}
For aperiodic $h$ these data give exactly the marked invariant
\eqref{eq:pi-input-invariant}, including the native ideal scale.
\end{proposition}
\begin{proof}
The local PV formula, AF cancellation for $I_h$, and cancellation
in the quotient summands identify their projection monoids with
$G_U^+$ and $\bigoplus_iD_i^+$. Diagonal representatives show
that the indicated positive cones are the actual positive cones.
Naturality gives the two maps in
\eqref{eq:dynamic-function-diagram}. Theorem
\ref{thm:dynamic-local-function-monoid} gives the scales, and the
corner-support formula follows from fullness of each nonzero
projection in a simple summand or a matrix circle.

Since $F_n$ is locally constant and each $Y_i$ is compact,
$F_n\circ h^{-1}-F_n$ vanishes on a neighbourhood of $Y$.
It therefore belongs to $C_c(U,\Z)$. If $F_n'$ is another
extension, then $F_n-F_n'\in C_c(U,\Z)$, so the two formulas
differ by an element of $B_h(U)$.

The sign convention is that of \cite[equation~(2.10)]{ENI}.
For the boundary calculation, first take
$F_n=p=\one_V$, with $p$ constant on every $Y_i$, and write
$\alpha(f)=f\circ h^{-1}$. A partial-isometry lift of the
corresponding quotient unitary is
\[
 v=pup+(1-p).
\]
Its initial and final defects are respectively
$p-p\alpha^{-1}(p)$ and $p-p\alpha(p)$. Hence
\[
 \partial_h(n)
   =[p\alpha(p)-p\alpha^{-1}(p)].
\]
Set $a=p\alpha^{-1}(p)$. The displayed function is
$\alpha(a)-a$, and $a-p\in C_c(U,\Z)$. Its class in $G_U$
is consequently $[\alpha(p)-p]$, as claimed.
Choose disjoint clopen neighbourhoods of the $Y_i$ and apply
this calculation to their characteristic functions.
Additivity proves \eqref{eq:dynamic-function-index} for every
$n$, and independence of the extension proves it for the
specified $F_n$. With these conventions the classes $d_i$ in
\cite[Theorem~3.10]{BNS} equal $-\partial_h(e_i)$.

For aperiodic $h$ all the quotient summands are simple RR0
\AT{} algebras. The graded dimension range is therefore as
described in Section~\ref{sec:abstract-inputs}.
\end{proof}

\begin{remark}[Local relations and the orbit-equivalence reduction]
\label{rem:dynamic-functions-full-versus-reduced}
The global quotient $C(X,\Z)/B_h(X)$ gives $\Kzero(A_h)$.
The full monoid \eqref{eq:dynamic-function-monoid} additionally
retains the invariant support $W_f$ and imposes coboundaries
inside that same open set. In particular a relation arising
from a function nonzero on $Y$ cannot automatically be used
inside the residual ideal. Formula
\eqref{eq:dynamic-function-index} records exactly such boundary
classes.

No infinitesimal subgroup is divided out in
\eqref{eq:dynamic-local-function-relation}. The orbit invariant
\eqref{eq:orbit-invariant-intro} is obtained by the further
reduction of Proposition~\ref{prop:exact-quotient}. For the
point-cut description with finitely many minimal components
see Proposition~\ref{prop:transfer}, and for a closed union
of minimal components see Lemma~\ref{lem:marked-minimal}.
Neither the projection monoid calculation nor the marked index
formula imposes a finiteness assumption on the ideal lattice.
\end{remark}

\Needspace{10\baselineskip}
\begin{remark}[A correction concerning stable finiteness]
\label{rem:bns-correction}
We take this opportunity to correct an error in
\cite[Remark~5.2(1)(d) and~(2)]{BNS}. An ordered $k$-simple
Bratteli diagram with Cantor path space need not be non-elementary
in the sense of
\cite[Definition~5.1]{BNS}. That condition requires that for each
level $n$ there be a level $m>n$ such that, for every pair of
residual vertices $v$ at level $n$ and $w$ at level $m$, the
number of paths from $v$ to $w$ is either zero or at least two.
The absence of isolated paths guarantees distinct continuations
of each finite path, but these may end at different vertices.
In using \cite[Theorems~6.5 and~6.7]{BNS} one must retain
the Cantor path space requirement and drop the assertion that
non-elementarity follows automatically.

For the residual AF ideal $I_h$, this additional hypothesis is
equivalent to nowhere scatteredness. A minimal projection
in a quotient of $I_h$ generates an elementary ideal and, by
finite-stage approximation, is equivalent to a rank-one projection
in a block of the quotient diagram. Its ranks in later blocks
count paths from that vertex. All paths to a surviving vertex
survive in the quotient, so the multiplicity condition would
force a later rank of at least two, contradicting minimality. Conversely,
if the condition fails, some fixed residual vertex $v$ has
descendants of multiplicity one at arbitrarily late levels.
Finite branching gives an infinite path from $v$ along which
every vertex is reached from $v$ by a unique path.
Pass to the quotient diagram retaining precisely the vertices
which reach this path. The only surviving descendants of $v$
are on the path itself. A rank-one projection at $v$ therefore
remains minimal in this quotient and generates an elementary ideal.

The distinction between quotients and subquotients in
\cite[Remark~5.2(2)]{BNS} matters here. For instance, take one
boundary vertex with two continuing edges and three residual
vertices at each level, with residual incidence matrix
\[
 \begin{pmatrix}2&0&0\\1&1&0\\0&1&2\end{pmatrix}
 \quad\text{(rows indexed by new vertices).}
\]
Use a single root edge to each first-level vertex. Add a first
and a last edge from the boundary to each new residual vertex.
All transitions are loops at the sole colour, so this is a
compatible presentation in the sense of
Definition~\ref{def:finite-transition-certificate}. Heights grow
and every path has arbitrarily late alternatives. In the residual
diagram a nonzero ideal contains the last strand, and any ideal
meeting the first strand is the whole residual ideal. The only
simple quotient thus has dyadic dimension group. Yet the middle
strand has multiplicity one along itself and gives an elementary
ideal after removal of the last strand.

The stable-finiteness assertion in \cite[Corollary~7.11]{BNS}
for indecomposable systems requires a correction. Its first
proof uses automatic non-elementarity. The alternative proof
needs a directed closed walk through a specified edge. The
connectivity in \cite[Corollary~7.6]{BNS} does not give this,
and \cite[Corollary~7.4]{BNS} uses non-elementarity.
The stable-rank and real-rank conclusions are unaffected.
Non-elementarity suffices for stable finiteness by
Proposition~\ref{prop:positive-cut-test} below, which also
gives a criterion without a multiplicity hypothesis.
\end{remark}

\begin{example}[An indecomposable system with an infinite projection]
\label{ex:bns-two-ends}
Let $S$ be the dyadic odometer on $K$ and let
$\overline{\Z}=\Z\cup\{-\infty,+\infty\}$ be the two-end
compactification of $\Z$. Set
\[
 X=K\times\overline{\Z},\qquad h(y,n)=(Sy,n+1),
\]
where translation fixes both ends. This is an aperiodic Cantor
system. Its two minimal components are $K\times\{-\infty\}$ and
$K\times\{+\infty\}$. Every orbit in the dense open set
$K\times\Z$ accumulates on both components. Thus every nonempty
invariant clopen set contains both, proving indecomposability.

The clopen half-space $D=K\times[0,+\infty]$ includes the positive
end. For $p=\one_D$ we have
\[
           upu^*=p-\one_{K\times\{0\}}<p .
\]
Hence $p$ is infinite.

On $K\times\Z$ the change of coordinates
$(y,n)\mapsto(S^{-n}y,n)$ conjugates $h$ to translation in the
second coordinate alone. Thus $I_h\cong C(K)\otimes\mathcal K$.
It has no nonzero elementary ideal, but evaluation at any point
of $K$ gives an elementary quotient. Labelling the negative end first, \eqref{eq:dynamic-function-index} gives
$\partial_h(1,0)=[\one_{K\times\{0\}}]>0$ by taking $F_{(1,0)}=1-p$.
\end{example}

We now test the index on subsets of the minimal components, allowing periodic orbits.

\begin{proposition}[Positive index classes and clopen compression]
\label{prop:positive-cut-test}
Write $x_C=\partial_h(\one_C)$ for
$C\subseteq\{1,\ldots,k\}$ and $G=\Kzero(I_h)$. Then
\[
 \im\partial_h\cap G^+
      =\sum_{C:\,x_C\in G^+}\Z_{\ge0}x_C .
\]
In this sum the sets $C$ needed for any one element can be
chosen nested. The nonzero positive $x_C$ are precisely the
classes of $\one_{D\setminus h(D)}$ for clopen $D$ with
$h(D)\subsetneq D$. The following are
equivalent.
\begin{enumerate}[label=\textup{(\roman*)}]
\item $A_h$ is stably finite.
\item $A_h$ is finite.
\item There is no clopen $D\subseteq X$ with $h(D)\subsetneq D$.
\item For every $C$, $x_C\ge0$ implies $x_C=0$.
\end{enumerate}
The equivalence of \textup{(i)--(iii)} holds for every homeomorphism
of a compact metrizable zero-dimensional space.

In the finite-component Cantor setting, $A_h$ is stably finite
if $I_h$ has no ideal
isomorphic to $C(K)\otimes\mathcal K$ for a Cantor set $K$.
This holds if $I_h$ is nowhere scattered or if its primitive
ideal space is countable.
\end{proposition}
\begin{proof}
For $\partial_h(n)\ge0$ choose a nonnegative representative
$g\in C_c(U,\Z)$ by Proposition~\ref{prop:dynamic-function-full-invariant}.
Formula~\eqref{eq:dynamic-function-index} lets us choose
$F\in C(X,\Z)$ with $F|_{Y_i}=n_i$ and
\[
                         g=F\circ h^{-1}-F.
\]
Indeed the difference from the formula for any lift is
$b-b\circ h^{-1}$ with $b\in C_c(U,\Z)$, so subtract $b$ from
that lift. Thus $F$ is nonincreasing along forward orbits.
For $\min F<t\le\max F$ integral put
\[
   D_t=\{F<t\},\qquad C_t=\{i:n_i\ge t\}.
\]
Then $h(D_t)\subseteq D_t$, and applying the index formula to
$\one_{\{F\ge t\}}$ gives
\[
             x_{C_t}=[\one_{D_t\setminus h(D_t)}]\ge0.
\]
Summing over $t$ gives $\partial_h(n)$, since the constant
part has zero index. This proves the monoid formula. For
$n=\one_C$ with nonzero positive index, $C$ is nonempty and
proper, and the threshold $t=1$ gives the required $D$.

Conversely, for a strict compression put $K=D\setminus h(D)$.
By minimality, $D\cap Y_i$ is empty or all of $Y_i$. Thus
$K\subseteq U$ and the lift $1-\one_D$ gives
$x_C=[\one_K]>0$ for $C=\{i:Y_i\cap D=\varnothing\}$,
using AF cancellation. This proves \textup{(iii)}$\Leftrightarrow$
\textup{(iv)}.

For the general equivalence, \textup{(i)} implies \textup{(ii)},
and $u\one_D$ makes $\one_D$ infinite for a strict compression,
so \textup{(ii)} implies \textup{(iii)}. If stable finiteness
fails, the nonzero defect projection of a proper matrix isometry
has zero $\Kzero$-class. Lemma~\ref{lem:dynamic-diagonal-representatives}
and \eqref{eq:dynamic-local-coinvariants} with $W=X$ give
\[
  0\ne f=F\circ h^{-1}-F\ge0,\qquad F\in C(X,\Z).
\]
A threshold at a strict decrease of $F$ gives a strict clopen
compression, proving the remaining implication.

Finally, the translates of $K$ are disjoint by nesting, so its
saturation is equivariantly $K\times\Z$ with translation in the
second variable. This gives an ideal $C(K)\otimes\mathcal K$ of $I_h$
with elementary quotients. Its primitive space $K$ is Cantor,
being nonempty and clopen in $X$, and is open in $\operatorname{Prim}(I_h)$.
\end{proof}

The formula for the positive indices thus gives a test on
colour sets for the stable finiteness criterion of
\cite[Corollary~8.3]{ENI}. For the relation to recurrence see Pimsner
\cite[Proposition~8 and Theorem~9]{PimsnerAF}.

\section{Dynamical range for arbitrary residual AF ideals}
\label{sec:dyn-general-range}

Section~\ref{sec:cantor-application} recovered the marked
extension data from a Cantor system. We now ask which admissible
data arise in this way. The main point is to order a diagram
for the AF cover so that the Vershik map is continuous and
the component indices have the prescribed signs.

Let $I$ be any separable AF algebra and put $G=\Kzero(I)$.
A nonzero $\Cstar$-algebra is \emph{elementary} if it is
isomorphic to $\mathcal K(\mathcal H)$ for a Hilbert space
$\mathcal H$. An AF algebra is \emph{nowhere scattered} if
it has no nonzero elementary ideal subquotient. We distinguish
this property from the absence of nonzero elementary ideals.

We identify ideals of $I$ with order ideals of $G$ and use the
same convention for AF quotients. For a positive element $a$
in a dimension group, $I_a$ denotes the order ideal it generates.
We call such an ideal \emph{compact}. Sums of order ideals are
algebraic sums. For an order ideal $J$, let $\Inf(J)$ denote
the intersection of the kernels of all positive homomorphisms
from $J$ to $\R$.

Let $Q=\bigoplus_{i=1}^k Q_i$ be a finite direct sum of simple unital
RR0 \AT{} algebras with noncyclic scaled groups $D_i=\Kzero(Q_i)$ and marked
$\Kone(Q_i)=\Z e_i$. Fix admissible marked data $(M,u,q,\delta)$ as in
Theorem~\ref{pi:range-input}, with the ordered AF cover supplied by
Theorem~\ref{pi:cover-input}
\[
 \rho:L^+\longrightarrow M,\qquad
 0\longrightarrow G\longrightarrow L\xrightarrow{\ \pi\ }
       \bigoplus_{i=1}^k D_i\longrightarrow0.
\]
Use $u$ also for the lifted unit. An order ideal of $L$ \emph{reaches}
colour $i$ if its image in $D_i$ is nonzero. The index map
$\delta:\Z^k\to G$ is written in the marked generators. Put
$H=\im\delta$, $K_J=\delta^{-1}(J)$ for a residual ideal $J$, and
$x_i=\delta(e_i)$, $x_C=\delta(\one_C)$ for a colour set $C$.

For a primitive ideal $P$ of $G$ define $S(P)$ to consist of the
colours $i$ such that every ideal $B$ of $L$ reaching $i$ satisfies
$B\cap G\not\subseteq P$. Equivalently it suffices to consider
principal ideals reaching only colour $i$. Indeed, intersect an ideal reaching $i$ with $\pi^{-1}(D_i)$
and choose a positive generator of a principal subideal still
reaching $i$. The intersection reaches $i$ because quotient
images preserve finite meets by distributivity. A primitive ideal
here is the ordered group of a primitive ideal of the AF algebra. Write
$C(S)$ for the subgroup of vectors constant on $S$.

\Needspace{18\baselineskip}
\begin{theorem}[Full dynamical range]\label{thm:dyn-general-range}
Let $I$ be an arbitrary separable AF algebra. For $Q$ and admissible
marked data $(M,u,q,\delta)$ as above, there is an aperiodic Cantor
realization with precisely $k$ minimal components and residual AF
ideal isomorphic to $I$ if and only if the following conditions hold.
\begin{enumerate}[leftmargin=2.4em]
\item[\textup{(E)}] $I$ has no nonzero elementary ideal.
\item[\textup{(U)}] $I$ has no nonzero unital quotient.
\item[\textup{(Q)}] If $x_C\in J$ for a residual order ideal $J$
and a colour set $C$, then $L/J$ is the ordered direct sum of
two ideals whose boundary images are exactly the summands
indexed by $C$ and $C^c$, respectively.
\item[\textup{(F)}] For each finitely generated subgroup
$E\subseteq G$ containing $H$ and finite $\mathcal P\subseteq E\cap G^+$,
there are homomorphisms
\[
 E\xrightarrow{\ \alpha\ }\Z^m\xrightarrow{\ \beta\ }G,\qquad
 \beta\alpha=\mathrm{incl}_E,\qquad
 \alpha(\mathcal P)\subseteq\Z^m_+,\qquad\beta\geq0,
\]
such that each coordinate of $\alpha\delta$ is either zero
or the functional $n\mapsto n_i-n_j$ for some $i\ne j$.
\end{enumerate}
The realization preserves the full marked invariant, including
the native scales, and sends the component implementing-unitary
classes to the prescribed generators $e_i$.

In the presence of \textup{(Q)} and \textup{(F)}, one can
equivalently replace \textup{(U)} by the following attachment condition.
\begin{equation*}\tag{A}
        S(P)\ne\varnothing,\qquad K_P=C(S(P))
      \quad\text{for every primitive residual ideal }P.
\end{equation*}
\end{theorem}

In \textup{(F)} we allow $m=0$. Positivity of $\alpha$ is required
only on the given list. The row condition is equivalent to requiring
$\alpha\delta(\one)=0$ and $\|\alpha(x_C)\|_\infty\le1$ for
all $C$. Indeed, apply the bound separately to the positive and
negative entries of each row. For $\delta=0$ the usual simplicial
presentation of $G$ gives \textup{(F)} by lifting a basis of $E$
and witnessing the tests at a common stage.
For $k=1$ the criterion therefore reduces to \textup{(E)},
\textup{(U)} and $\delta=0$. Indeed, \textup{(F)} forces $\delta=0$
in this case, and the two possible cuts in \textup{(Q)} are
trivial.

Condition \textup{(Q)} can be checked on compact $J$. If $x_C\in J$,
choose a compact subideal containing it and then pass to the further
quotient. Every ideal in an ordered direct sum splits over the two
summands, and a residual quotient preserves their boundary images.

We prove necessity using finite orbit segments. For sufficiency,
we first arrange the boundary ideals and the finite incidence
matrices, then construct the homeomorphism and identify its marked
invariant. Theorem~\ref{thm:order-factorization} and
Corollary~\ref{cor:local-range} give a second form of the
criterion, replacing \textup{(F)} in the presence of \textup{(A)}
by purity and bounds on the cut classes in the ordered group.

\subsection{The ordered AF cover and necessary conditions}\label{sec:necess}

\begin{lemma}[Ideal capacities in the chosen AF cover]
\label{lem:dyn-cover-capacities}
For every $a\in L^+$ we have
\begin{equation}\label{eq:dyn-cover-capacity-equality}
 \{b\in G^+:b\leq a\text{ in }L^+\}
 =\{b\in G^+:b\leq\rho(a)\text{ in }M\}.
\end{equation}
In particular $G^+\cap[0,u]=\Sigma(I)$ in the cover.
If $G^+$ meets every nonzero order ideal of $M$ nontrivially,
it has the same property in $L^+$.
\end{lemma}
\begin{proof}
Apply the interval and ideal assertions of
Theorem~\ref{pi:cover-input}, recalling that $\rho$ fixes $G^+$.
\end{proof}

\begin{lemma}[The ideal lattice and quotient separation]
\label{lem:Boolean-intrinsic-attachments}
The map $\rho$ identifies the ideal lattices of $L^+$ and $M$,
preserving the residual ideals and boundary labels.
In an aperiodic Cantor realization these lattices identify with
the invariant open sets of the system.

Write $u_C$ for the sum of the unit classes of the quotient
summands indexed by $C$. Condition \textup{(Q)} is equivalent
to the following test in $M$. For every decomposition
$x_C=g-h$ with $g,h\in G^+$, there are $a,b\in M$ such that
\[
 u=a+b,\qquad q(a)=u_C,\qquad q(b)=u_{C^c},\qquad
 \{c\in G^+:c\le a,\ c\le b\}\subseteq I_{g+h}.
\]
\end{lemma}
\begin{proof}
The first assertion is part of Theorem~\ref{pi:cover-input}.
For a realization apply Theorem~\ref{thm:dynamic-local-function-monoid}.
Indeed, every principal order ideal corresponds to a clopen
saturation, and every invariant open set is a union of these.
Containment of a clopen saturation in such a union is witnessed
by a finite subunion by compactness of the clopen set.

Given \textup{(Q)}, take $J=I_{g+h}$. The inverse images in $L$
of the two summands of $L/J$ have sum $L$ and intersection $J$.
Riesz decomposition splits the lifted unit into positive elements
of these two ideals. Their images under $\rho$ give the required
$a,b$ by the ideal correspondence.

Conversely, if $x_C\in J$, choose $g,h\in J^+$ with $x_C=g-h$.
The ideals generated by $a,b$ have sum $M$. Any class in their
intersection has zero quotient and is dominated by multiples
of both $a$ and $b$. Refine it first into pieces dominated by
$a$, then refine this decomposition against one with pieces
dominated by $b$. Every resulting piece lies in $I_{g+h}\subseteq J$.
Thus the corresponding ideals in $L$ have intersection contained
in $J$. By distributivity their images in $L/J$ have zero
intersection. They generate $L/J$ and give an ordered direct sum
by Riesz decomposition, with the required boundary images.
\end{proof}

\begin{lemma}[Residual quotients and the attachment condition]
\label{fl:quotient-purity}
For a realization, or whenever \textup{(F)} holds, each $K_J$
consists of the vectors constant on the blocks of a partition.
Under \textup{(Q)} and \textup{(F)}, condition \textup{(A)}
is equivalent to \textup{(U)}.
\end{lemma}
\begin{proof}
For a realization this description of $K_J$ is
Remark~\ref{rem:cantor-index-indec} applied to the closed
invariant complement of the open set corresponding to $J$.
The blocks come from the invariant clopen atoms there.

Assume \textup{(F)}. For $\delta(n)=j_+-j_-$ in $J$ choose
$j_\pm\in J^+$ and apply \textup{(F)} on the subgroup generated
by $H,j_+,j_-$, testing $j_+,j_-$. On each coordinate whose
basis image under $\beta$ lies outside $J$, both
$\alpha(j_\pm)$ vanish by heredity. The corresponding difference
row of $\alpha\delta$ thus vanishes on $n$ and hence on the
indicator of every level set of $n$. Applying $\beta$ shows
that these indicators belong to $K_J$. Choose one $n\in K_J$
separating all pairs of coordinates that any vector of $K_J$
separates. This is possible by taking an integral combination
of a basis outside finitely many proper rational hyperplanes.
Its level sets give the required blocks.

For a primitive residual ideal $P$, $S(P)$ is empty exactly
when $I/P$ is unital. Indeed, if $S(P)$ is empty, sum ideals
witnessing nonattachment at each colour. The sum maps onto
the boundary and meets $G$ inside $P$ by distributivity.
It therefore complements $G/P$ in $L/P$. Conversely, in the
unital AF algebra of the cover modulo $P$, a unital residual
ideal is a direct summand since its unit is central. Its
complement witnesses nonattachment at every colour.
Here the residual ideal is $I/P$ by the scale assertion of
Lemma~\ref{lem:dyn-cover-capacities} and scaled AF classification
\cite{ElliottAF}. Since every nonzero unital quotient has a
nonzero unital primitive quotient, \textup{(U)} is equivalent
to nonemptiness of all $S(P)$.

If $B$ reaches $i$, choose $t\in B^+$ reaching $i$.
Then $t\pm x_i\ge0$ by \eqref{eq:pi-cover-congruence}, so
$x_i\in B\cap G$. Thus $x_i\in P$ for $i\notin S(P)$.
Since $\delta(\one)=0$, this gives $C(S(P))\subseteq K_P$.
For the reverse inclusion let $\one_C\in K_P$. By \textup{(Q)}
the two summands of $L/P$ split $G/P$ into two ideals.
Primitivity forces one of these ideals to vanish. The lift of
the corresponding summand then witnesses nonattachment for
every colour on that side, so $\one_C$ is constant on $S(P)$.
The block description now gives $K_P=C(S(P))$.
\end{proof}

\begin{lemma}[Detection in primitive quotients]\label{gen:signed-detection}
In an AF dimension group, membership of a signed class $x$ in
an order ideal $J$ is detected by the primitive ideals containing
$J$. Every open cover of $\{P:x\notin P\}$ has a finite subcover.
\end{lemma}
\begin{proof}
If $x\notin J$, choose an order ideal $P\supseteq J$ maximal
subject to $x\notin P$, using unions of chains. Any two ideals
strictly containing $P$ both contain $x$, hence so does their
intersection. The intersection is an order ideal even for
signed classes. Indeed, for a common element $g$, interpolate
between $0,g,-g$ and positive upper bounds for both signs, one
from each ideal. The interpolant lies in both ideals and
dominates both signs. Thus the quotient by $P$ is prime.

For clarity, in a diagram of this AF quotient from increasing
finite-dimensional subalgebras, any two vertices have a common
descendant. Primality gives a nonzero positive class in the
intersection of their generated ideals. Witness domination by
multiples of the two basis elements at a common stage and take
a nonzero coordinate. Incorporating the vertices successively
along an enumeration gives an infinite path which every vertex
eventually reaches. Its tail orbit meets every cylinder, allowing
paths starting at newly added matrix coordinates in the nonunital
case. On $\ell^2$ of that orbit, prefix replacements act as matrix
units. The representation is faithful on every stage since every
vertex is met. Its commutant is diagonal since cylinders separate
paths, and scalar since prefix replacements act transitively.
Thus $P$ is primitive.

Write the covering opens as $\{P:K_\lambda\not\subseteq P\}$.
Every primitive ideal containing $\sum_\lambda K_\lambda$
contains $x$. Detection puts $x$ in this algebraic sum, hence
in a finite subsum, which gives the desired subcover.
\end{proof}

\begin{proof}[Necessity in Theorem~\ref{thm:dyn-general-range}]
Let $(X,T)$ be a realization, with residual open set
$U=X\setminus\bigcup_iY_i$. Remark~\ref{rem:residual-simple-nonelementary}
gives \textup{(E)}, and Proposition~\ref{prop:cantor-af-ideal}
gives \textup{(U)}. We record also the geometric meaning of the
attachment sets and the rank formula used in the introduction.
By Lemma~\ref{lem:Boolean-intrinsic-attachments}, the ideal lattice of
$L$ identifies with the invariant open sets of the system, with the
residual and boundary labels. Thus the definition of $S(P)$ can use
all invariant open neighbourhoods of $Y_i$.

Let $F_P$ be the closed invariant complement of the open set for
$P$, and let $V_P=F_P\cap U$ be its residual part. There is a dense
orbit in $V_P$. Indeed, the quotient residual AF algebra is
primitive, so any two nonempty invariant open subsets intersect.
The saturations of nonempty members of a countable base are then
open dense. The Baire theorem supplies an orbit meeting all of them.
Let $Z_P$ be the closure of $V_P$ in $F_P$. It contains a minimal
component. The minimal components disjoint from $Z_P$ are clopen in
$F_P$, since their complement is the union of $Z_P$ and the other
closed minimal components. A component $Y_i$ lies in $Z_P$ exactly
when every ambient invariant open neighbourhood of $Y_i$ meets
$V_P$. For the reverse implication use the complement of $Z_P$ in
the ambient space when $Y_i$ is disjoint from $Z_P$. Thus the
components in $Z_P$ have colours $S(P)$. An invariant integer-valued
function on $F_P$ is constant on $Z_P$, and may take independent
values on the clopen components outside it. The kernel formula
in Remark~\ref{rem:cantor-index-indec} gives \textup{(A)} directly.

If $I_T/P$ is elementary, every compact-open subset of $V_P$ is
finite, since its function algebra lies in a finite-dimensional
projection corner. Thus $V_P$ is discrete and the dense orbit is
all of $V_P$. Under the identification with the compact operators
on this orbit, a point projection has rank one. Fix a clopen
partition of $X$ extending the component partition. Each orbit
tail has an eventual colour, since each partition indicator and
its translate by $T$ differ only on a compact subset of $U$.
This subset meets the relatively closed discrete space $V_P$
in only finitely many points. Taking $F_n$ constant
with value $n_i$ on part $i$ and summing
\eqref{eq:dynamic-function-index} along this orbit gives the rank
$n_{i_-}-n_{i_+}$ by telescoping.

For any residual order ideal $J$ let $U_J\subseteq U$ be the
corresponding invariant open set and put $F_J=X\setminus U_J$.
If $x_C\in J$, Remark~\ref{rem:cantor-index-indec} supplies an invariant
integer-valued function on $F_J$ taking the values $\one_C$ on the
boundary. Every orbit closure meets a minimal component, so these
are its only possible values. Its complementary invariant clopen
sets correspond to complementary ideals of $L/J$ by
Lemma~\ref{lem:Boolean-intrinsic-attachments}, applied to the interval
of ideals above $J$. Indeed, an invariant relatively open subset of
$F_J$ becomes invariant open in $X$ upon adjoining $U_J$. The ideals
give an ordered direct sum by Riesz decomposition, proving (Q).

It remains to prove \textup{(F)}. Identify $G$ with $G_U$
by Proposition~\ref{prop:dynamic-function-full-invariant}.
For $E,\mathcal P$ as in \textup{(F)}, choose a finite generating list
of $E$, including the tests in $\mathcal P$ and also the
$x_i$, allowing repetitions. Use nonnegative representatives
for the tests. For the copies of $x_i$ choose
$f_i=F_i\circ T^{-1}-F_i$, where $F_i$ are the indicators
of a clopen partition extending the component partition.
For each member of a basis of the group of relations on the list,
the same linear combination of representatives is $h-h\circ T^{-1}$
for some $h\in C_c(U,\Z)$ by \eqref{eq:dynamic-local-coinvariants}.
Fix one such $h$ for each basis relation.

\par\smallskip
\noindent\textit{Residual towers and the index.}
Use the towers of maximal consecutive visits to a compact-open
$D\subset U$ from Proposition~\ref{prop:cantor-af-ideal}.
Their bases are compact open, and the lengths are uniformly
bounded for each $D$.

Choose $D$ containing the supports
of all representatives and, for each transfer function $h$,
the supports of $h$ and $h\circ T^{-1}$. Subdivide the tower bases until
all the representatives have constant values on each level.
Sum down each tower. Every chosen relation sums to zero,
by telescoping and the support choice. Specifically, both
the predecessor and the successor lie outside $D$, and
the transfer functions vanish at the last tower level since their
translates vanish at the successor. We therefore have a
homomorphism $\alpha:E\to\Z^m$, with one coordinate per tower, nonnegative on the tests.
In particular repeated occurrences of a generator give
the same row values even when their representatives differ.
For a run $x,\ldots,T^{l-1}x$ the sum of $f_i$ is
$F_i(T^{-1}x)-F_i(T^{l-1}x)$. Together these sums record the difference of the colour evaluations at the predecessor and the
last level, giving the required rows. Define $\beta$ by sending each basis vector to the class of the corresponding base.
The levels have equal classes, so $\beta\alpha$ is the
inclusion. The empty case uses the zero group.
\end{proof}

\begin{example}[Why \textup{(E)} is needed]
Take $I=\mathcal K$, $k=1$, an odometer quotient with scaled
group $\Z[1/2]$, and zero index. Use the algebraic data
\[
 M=(\Z[1/2]\oplus_{\rm lex}\Z)^+,\quad
 u=(1,0),\quad q(d,n)=d .
\]
The ordered group is a countable dimension group with the
lexicographic order. The monoid is cancellative with the full
native scale on the ideal and satisfies the local stabilizer
identity \eqref{eq:pi-local-identity}. The unique primitive residual ideal is
zero. The one colour is attached, and \textup{(A)}, \textup{(Q)} and \textup{(F)} hold.
For the attachment one may work directly in $M$ by the
ideal identification of Lemma~\ref{lem:Boolean-intrinsic-attachments}. Every lift of
a nonzero positive boundary class dominates the entire
residual cone. Both cuts are trivial and $H=0$.
Since $I$ itself is elementary, the data cannot have
a Cantor realization by Remark~\ref{rem:residual-simple-nonelementary}.
\end{example}

\begin{example}[The quotient-separation condition]\label{gr:separation-example}
Conditions \textup{(E)}, \textup{(A)} and \textup{(F)} do not imply \textup{(Q)}. Consider
an AF diagram with two dyadic boundary strands $y_1,y_2$, a dyadic
residual strand $z$, and residual strands $r_j$ born at level $j\ge2$.
Start with one root edge to each of $y_1,y_2,z$ at level one.
Use two edges on every continuing strand. The strand $y_1$
feeds $z$ at each level. The strand $y_2$ feeds every $r_j$ from
its birth onwards. In addition, $z$ feeds $r_j$ at its birth and
has no later direct edges into $r_j$. Use no other interstrand
edges. The two types of primitive residual quotients are determined
by paths eventually on $z$ and paths eventually on some $r_j$.
Indeed, a maximal tail in the residual diagram either contains
one of the $r_j$ tails, in which case it consists of the ancestors
of that tail, or contains only the $z$ strand. Each primitive
residual quotient is eventually presented by a single strand
with multiplicity two, so it is simple and non-elementary. Any
simple ideal subquotient is a nonzero ideal of some primitive
quotient, by extending a faithful irreducible representation of
that subquotient to the ambient quotient. Thus there are no
elementary subquotients.

On the $z$ quotient the attachment set is $\{1\}$. On the
$r_j$ quotient it is $\{2\}$, because a sufficiently
late $y_1$ vertex has no descendant on $r_j$. With $\delta=0$
\textup{(A)} holds and \textup{(F)} is automatic. The data can be taken to have middle
monoid $L^+$, with the inherited native scale and the two dyadic
boundary groups. Yet every ideal reaching $y_1$ contains the
$r_j$ strands for all sufficiently large $j$, and every ideal
reaching $y_2$ contains all $r_j$ strands. They cannot form
complementary ideals in $L$, as required by \textup{(Q)} for $J=0$.
\end{example}

\subsection{Compatible presentations and positive refinements}

We assume \textup{(E)}, \textup{(U)}, \textup{(Q)} and
\textup{(F)}. We may therefore use \textup{(A)} by
Lemma~\ref{fl:quotient-purity}. In particular $\delta(\one)=0$ by \textup{(F)}.
Our aim is to realize the ordered cover before passing to the
supported congruence \eqref{eq:pi-cover-congruence}. The only
multiplicities we require to grow uniformly are those within
the boundary diagrams. In particular, the small full classes
of Lemma~\ref{fl:small-full} will be used in the construction
only in the simple groups $D_i$.

\begin{definition}[Compatible transition presentation]
\label{def:finite-transition-certificate}
Let $(L,L^+,u)$ be a countable unital dimension group with order
ideal $G$ and quotient $\bigoplus_{i=1}^kD_i$, where the $D_i$ are
noncyclic simple unital dimension groups. Fix $x_i\in G$ with
$\sum_i x_i=0$. A compatible transition presentation consists of a
rooted simplicial presentation of $(L,L^+,u)$, with incidence
matrices $A_n$, having the following data and properties.
\begin{enumerate}
\item The vertices are divided into $k$ boundary sectors and a
residual sector. The boundary subdiagrams present the $D_i$ with
their specified units. Between nonroot levels every incidence
entry within each boundary sector is at least two. Apart
from root edges, every edge entering boundary sector $i$ has its
source in that same sector. In particular there are no edges
between distinct boundary sectors or from the residual sector to
a boundary sector. The hereditary residual sector presents
the marked ideal $G$.
\item Every residual vertex $v$ has two colours $s_n(v),t_n(v)$.
Writing
\[
 d_{n,i}(v)=1_{s_n(v)=i}-1_{t_n(v)=i},
\]
and extending these vectors by zero on boundary vertices, one has
$A_nd_{n,i}=d_{n+1,i}$, and their limit classes are $x_i$.
\item Between successive nonroot levels, for each residual target $w$, the directed multigraph
containing $A_n(w,v)$ copies of the old residual edge
$s_n(v)\to t_n(v)$ has an Euler word from $s_{n+1}(w)$ to
$t_{n+1}(w)$. The word visits every colour of a boundary-parent
edge entering $w$. Its endpoint colours have boundary-parent
edges available as first and last edges, distinct when both are
needed at the same colour. We refer to these reserved boundary edges as
\emph{ports}. A word with no residual edges is allowed at a
single colour, with two distinct ports. Insert the boundary
edges at visits to their colours. This is the word construction
of \cite[Theorem~8.1]{BNS}. We verify the successor map directly
below, allowing residual multiplicities equal to one.
\item The rooted path space has no isolated points, and the
minimum tower height at level $n$ tends to infinity. Every vertex is
reachable from the root and has a successor. The root height vector represents the
specified unit $u$.
\end{enumerate}
The incidence maps give the specified identifications of the
ordered group, the ideal and the boundary groups.
\end{definition}

\begin{lemma}[Small full positive classes]
\label{fl:small-full}
Let $D$ be a countable dimension group whose simple ideal
subquotients are all noncyclic. If
$b$ is a positive order unit of a nonzero ideal $J\subseteq D$, then for
each integer $N\geq1$ there is a positive order unit $c$ of $J$
with $Nc\leq b$.
\end{lemma}
\begin{proof}
Realize $(J,J^+,b)$ by a unital AF algebra. It has no nonzero
finite-dimensional quotient, since a simple summand of such a
quotient would have cyclic dimension group. Along an exhausting
unital finite-dimensional sequence, the minimum size of a matrix
summand tends to infinity. Otherwise, after passing to a
subsequence, there are representations of arbitrarily late stages
into a fixed matrix algebra of bounded size. On each fixed stage
the space of unital homomorphisms into that matrix algebra is
compact. A diagonal subsequence gives compatible representations
of all stages, hence a nonzero finite-dimensional representation
of the limit.

At a stage where every matrix summand has size at least $N$, choose
one minimal projection from each summand. Their sum is full and
its class $c$ satisfies $Nc\leq b$.
\end{proof}

\begin{lemma}[Finite factorizations of the cover]\label{lem:cover-factorization}
For a finitely generated subgroup $E_0\subseteq L$ containing
$u,H$, and a finite list of positive tests in $E_0$, there is
a factorization of its inclusion
\[
      E_0\xrightarrow{\ \gamma\ }\Z^W
        \xrightarrow{\ \eta\ }L
\]
positive on the tests in the first map and positive in the
second. The basis images $a_w$ are nonzero, with $\pi(a_w)$
either zero or supported in one colour. The vector $\gamma(u)$
has positive integer entries. The rows of $\gamma\delta$ are
zero or coordinate differences, and are zero at all
vertices with nonzero quotient image.
\end{lemma}
\begin{proof}
Add the tests $u$ and $Nu\pm e$ for each member $e$ of a
basis of $E_0$ and $N$ sufficiently large. Lift the basis
to a common stage of an ordinary AF presentation of $L$.
Pass far enough to witness the tests and to represent each
$x_i$ on residual vertices only. For the latter, express
$x_i$ as a difference of positives in $G$ and witness each
equality. Any coordinate used by a positive in $G$ has
basis class in $G$ by heredity.

Split each basis image into pieces with quotient supported
in individual colours by Riesz decomposition in the sum of
the ideals $\pi^{-1}(D_i)$. Duplicate the corresponding
row for each nonzero piece. The residual part now consists
of a finite list of positive classes of $G$ generating a
subgroup containing $H$. Apply (F) to this subgroup testing
all those classes. Compose the residual coordinates of the
first map with the integral matrix whose columns are the
images of that list under $\alpha$ and use $\beta$ for the
new basis images. This matrix is nonnegative and sends the
old index vectors to $\alpha\delta$. The boundary rows are
unchanged. Delete zero basis images, and then rows vanishing
on the unit. The latter vanish on the entire group being
tested by $Nu\pm e$. This gives all assertions.
\end{proof}

Thus when finitely many old classes $a_v$ are given we can
take an ordinary target with multiplicities
$b_w(v)=\gamma_w(a_v)\ge0$. They satisfy
$a_v=\sum_w b_w(v)a_w$. Every row annihilates each relation
$\sum_v r(v)a_v=0$ among the old classes. A finite list of positive elements to be
represented can be included in the tests, as can any finite
list of inequalities by testing differences. In particular
all choices below use finite factorizations.

\par\smallskip
\noindent\textit{Boundary classes and available multiplicities.}
Say an ideal reaches $i$ if it has nonzero
image at $i$. For any choice of ideals $N_i$ reaching only
$i$, their sum $B$ is $L$. Indeed $\pi(B)=\bigoplus_iD_i$ by
simplicity, so $L=B+G$. If $B\ne L$, some primitive residual
ideal $P$ contains the proper ideal $B\cap G$, contrary to
$S(P)\ne\varnothing$ in (A).
Call an ideal \emph{active} at a primitive residual ideal $P$
if its intersection with $G$ is not contained in $P$.
For a cut $C$ write
\[
 J_C(N)=\Big(\sum_{i\in C}N_i\Big)\cap
                   \Big(\sum_{j\notin C}N_j\Big).
\]
This intersection is residual. Each ideal reaching $i$ contains
$x_i$ by \eqref{eq:pi-cover-congruence}, as in
Lemma~\ref{fl:quotient-purity}. Summing first on $C$ and then on
$C^c$ gives $x_C=-x_{C^c}\in J_C(N)$.

\begin{lemma}[Boundary multiplicities]\label{lem:boundary-ports}
Given a finite nonempty list of positive boundary classes
of one colour $i$, there exists $c_i\ge0$ reaching only $i$
with $2c_i\le a$ for each class $a$ in that list.
\end{lemma}
\begin{proof}
In $D_i$
choose a common nonzero $d$ with $2d\le\pi(a)$ for
all the classes in question. Indeed in a simple dimension
group any two nonzero positive elements have a common
nonzero positive lower bound, by domination by a multiple
and Riesz decomposition. Iterate and apply
Lemma~\ref{fl:small-full} to $D_i$ with that lower bound as unit. Lift $d$ positively to $c$. For each
$a$ choose $g_a\in G^+$ with $2c\le a+g_a$, by positive
lifting in the quotient. At one simplicial stage witnessing
these inequalities set the coordinates of $c$ supported
by any $g_a$ to zero. What is removed is residual and
the remaining class works. This argument requires no
small full class in a residual corner.
\end{proof}

\par\smallskip
\noindent\textit{Old levels.}
At a given level the class map $q_0:\Z^V\to L$ sends the
coordinate vector at $v$ to $a_v$. The level consists of nonzero positive $a_v$ with heights
$h_v>0$ and $\sum_v h_v a_v=u$. A boundary vertex has
nonzero quotient in a single colour. A residual one has class in $G$.
Regard the residual vertices as directed edges $s(v)\to t(v)$,
allowing loops. The endpoint homomorphism $d$ has coordinates
$n_{s(v)}-n_{t(v)}$, zero at boundary vertices. Require
\[
                \sum_v d(n)(v)a_v=\delta(n).
\]
For a row $b$ of input multiplicities we call $bd$ its
\emph{charge}. A row is \emph{balanced} if its charge is zero.
We also specify principal ideals $B_i$ reaching only $i$.
A boundary class of colour $i$ lies in $B_i$, and each
residual class belongs to both its endpoint ideals. Require
for each cut $C$ that
\begin{equation}\label{cross}
     J_C(B)=\sum_{v\ {\rm crossing}\ C} I_{a_v}.
\end{equation}
We count crossings in either direction in one sum. Requiring
each direction separately to generate the intersection would
exclude Example~\ref{ex:bns-two-ends}.

\begin{lemma}[Separating disconnected rows]\label{lem:disconnected-rows}
Let such an old level be given. For an ordinary target row
$b$ draw the graph of the old inputs. Use $b(v)$ copies of
each old residual edge and mark the colour of every boundary
input. Include every colour seen by an input and no others.
After finitely many additional positive tests, the restriction
of each row to each connected component of its unoriented
graph still annihilates every old relation. The charge of each
restricted row is zero or a single coordinate difference.
\end{lemma}
\begin{proof}
For a cut $C$ let $p_C$ be the sum of the old classes of
edges crossing it. For each member $r$ of a basis of $\ker q_0$ let
$r_C$ be its restriction to inputs entirely on side $C$,
extended by zero. Then $q_0(r_C)$ belongs to the sum of the $B_i$ on
side $C$. It is the negative of the sum of the remaining
terms of the relation, all belonging to the other side,
including the crossing terms. Thus
$q_0(r_C)\in J_C(B)=I_{p_C}$. Test
\begin{equation}\label{restriction}
                 m p_C\pm q_0(r_C)\ge0
\end{equation}
for suitable $m$ and all these finitely many choices.
If the row sees no crossing, the tests force $b r_C=0$.
For a component with colour set $C$, this product equals
the product of the restricted row with $r$, since every
input seen wholly on $C$ belongs to that component.
It suffices to test the chosen basis since restriction
of a relation to $C$ is linear. Finally the total
charge $bd$ is zero or a coordinate difference by
Lemma~\ref{lem:cover-factorization}. Each component accounts for its
own colour coordinates, with sum zero there. Thus in
the nonzero case both endpoints belong to one component
and every other component is balanced.
\end{proof}

This lemma permits arbitrary finite multiplicities at
residual columns. In particular it avoids any assumption
that a sufficiently late ordinary target has connected
rows automatically.

\subsection{Selecting the boundary ideals}\label{sec:select}
The next lemma uses \textup{(Q)} to restore \eqref{cross} at
each step. The graph of possible crossings is prescribed
before the new boundary ideals are chosen. We may shrink the
ideal belonging to each edge.

\begin{lemma}[Prescribed crossings]\label{lem:prescribed-crossings}
Let $N_i$ reach only $i$, and suppose a finite graph on the
colours has edges $y$ labelled by positive residual classes
$a_y$ belonging to the two endpoint ideals $N_i,N_j$.
Suppose for each $C$ that $x_C$ belongs to the sum of the
ideals of edges crossing $C$. Then there are principal
$B'_i\subseteq N_i$ reaching $i$ and principal residual
$K_y\subseteq I_{a_y}$, allowed to be zero, with
\begin{equation}\label{trimeq}
 K_y\subseteq B'_i\cap B'_j\quad(y\text{ joins }i,j),
 \qquad J_C(B')=\sum_{y\ {\rm crossing}\ C}K_y .
\end{equation}
\end{lemma}
\begin{proof}
At a fixed primitive, a finite
intersection is active exactly when all factors are active,
by primality. A sum is active exactly when one summand
is active, by distributivity. At each primitive $P$ use the graph
of active edge ideals. All of $S(P)$ lies in one component
since a separating cut has $x_C\notin P$.

For each cut apply (Q) to the sum of its crossing ideals.
The lifts of the two sides have this intersection and sum
to $L$. Where no crossing is active, exactly one lift is
active, namely the side containing $S(P)$. Indeed an inactive
side witnesses nonattachment for every colour on it.
Where a crossing is active both lifts are active. Intersect
each edge ideal with the lift containing its endpoints for
every cut not crossed by that edge. By primality, at $P$
this retains precisely the active edges of the component
containing $S(P)$. Cuts with no active crossing retain
that component, and the cut around any other component
removes its edges.

In particular each $x_C$ still lies in the sum of the
trimmed crossing ideals. At a primitive where $x_C$ survives
the set $S(P)$ meets both sides, and the
retained component connects them. Apply signed detection.

Within the resulting ideals choose principal seed ideals,
one per edge, whose crossing sums still contain all $x_C$.
To do so, express each $x_C$ as a sum in the trimmed crossing
ideals. Within each trimmed ideal choose a positive element
dominating both signs of all its finitely many summands, and
let it generate the seed ideal. Apply (Q) to these seed sums.
Take a principal ideal $B_i^0$ reaching $i$ in $N_i$ and
in every lifted seed side containing $i$. This is possible
since quotient images of ideals preserve finite intersections.
Indeed $(J+G)\cap(J'+G)=(J\cap J')+G$ by distributivity.
Take one positive element of the intersection with nonzero
image at $i$ and use the ideal it generates.
At $P$ every colour $i$ with $B_i^0$ active belongs to the seed component
containing $S(P)$, by using the cut around that component.
At least one such ideal is active, and all colours in $S(P)$ are active.

A seed edge can be active outside the seed component containing
$S(P)$. We connect it to that component using the trimmed graph.
For a seed label $E_y$ with positive generator $e_y$, consider all
simple paths $\gamma$ from an endpoint of $y$ to a colour $i$,
including paths of length zero. Write $\widetilde K_z$ for the
trimmed label of edge $z$ and put
\[
 T_\gamma=E_y\cap B_i^0\cap\bigcap_{z\in\gamma}\widetilde K_z.
\]
At every primitive where $E_y$ is active, the trimmed component
connects $y$ to a colour of $S(P)$, hence to an active $B_i^0$.
Primality makes some $T_\gamma$ active there. Thus
$E_y=\sum_\gamma T_\gamma$ by separation of ideals. This is a
finite sum. By Riesz decomposition write
$e_y=\sum_\gamma t_\gamma$ with $t_\gamma\in T_\gamma^+$.
Add $I_{t_\gamma}$ to every label along $\gamma$, starting
with the seeds and doing this for every $y$. The resulting
labels $K_y$ are principal and remain inside the trimmed labels.

Wherever a seed is active, some summand of its generator is
active and supplies the whole connecting path. Wherever an added
summand is active, the same path connects it to an active
$B_i^0$. Since the active $B_i^0$ colours are already connected
by seed edges, all active edges now lie in that component.

Enlarge $B_i^0$ by adding every incident $K_y$ to get $B'_i$.
They still lie in the prescribed $N_i$. At each $P$ the
active colours form one connected graph using the active
$K_y$, counting a single colour as connected. Thus a cut has
both sides active exactly when a crossing $K_y$ is active.
Separation of ideals by primitive ideals gives \eqref{trimeq}.
\end{proof}

\subsection{Two successive refinements}\label{sec:cofinal}
The first factorization separates the connected components of
each row. We then choose new boundary ideals using the resulting
transitions. The second factorization lets us join copies of
these transitions while keeping the crossings required by the new
ideals. Only the resulting level is put into the diagram.

\begin{proposition}[Cofinal compatible transition presentation]
\label{gr:cofinal}
Under the hypotheses and conditions of
Theorem~\ref{thm:dyn-general-range}, there is a compatible transition
presentation of $(L,L^+,u)$ with marked residual ideal $G$ and index
classes $x_i=\delta(e_i)$. For every residual order ideal, the vertices
whose classes belong to the ideal give its hereditary sector.
\end{proposition}
\begin{proof}
We construct a new level satisfying \eqref{cross}, with a
compatible Euler word over the old level for each new residual
vertex. At the same time we represent any prescribed finite
list of positive elements of $L$ and send every old relation to zero.
We describe initialization after the induction step.

\par\smallskip
\noindent\textit{The first factorization.}
For each $i$ choose $c_i$ as in Lemma~\ref{lem:boundary-ports}, with
$2c_i\le a_v$ for every old boundary vertex of colour $i$.
Put $N_i=I_{c_i}\subseteq B_i$. We have
$c_i\pm x_i\ge0$ by \eqref{eq:pi-cover-congruence}.

Use Lemma~\ref{lem:cover-factorization} testing all old classes,
$c_i$, these inequalities, $2c_i\le a_v$ and the tests
of Lemma~\ref{lem:disconnected-rows}. Split each ordinary row along
its connected components as in that lemma. Give each
resulting row the same basis image as the original row,
and height its product with the old heights. This makes a
provisional level $Y$ with classes $a_y$ and old input
rows $b_y$. We have
\[
 a_v=\sum_{y\in Y}b_y(v)a_y,\qquad
 d_y=b_y d,\qquad \sum_y d_y(n)a_y=\delta(n).
\]
Every $b_y$ annihilates the relations among the old classes and has connected
old input graph. We only restrict the row on the free
group of old vertices. No extension of a restricted row to
the subgroup of auxiliary tests is asserted or needed.
The provisional heights are positive since each component
contains an input. Their sum over an unsplit coordinate is
its original height. A boundary row has inputs only of its own
colour. Indeed, if $b_y(v)>0$ then $\pi(a_v)\ge\pi(a_y)$. It is therefore unsplit.

For a nonzero $d_y(n)=n_i-n_j$, the unsplit coordinate of
$x_i$ is $1$ and that of $x_j$ is $-1$. Hence both $c_i,c_j$
have positive entries there. In particular $a_y\in N_i\cap N_j$,
and the original row has at least two copies of every old
boundary vertex of each endpoint colour. They all stay in
the component of the nonzero charge. Thus $b_y$ has both
endpoint ports. Uncharged provisional rows need not have
ports.

Use the nonzero $d_y$ as directed edges of a graph on the
colours. Since $x_C=\sum_y d_y(\one_C)a_y$, the assumptions
of Lemma~\ref{lem:prescribed-crossings} hold. Obtain $B'_i$ and $K_y$ from
that lemma. Choose positive generators $p_i$ and $k_y$,
respectively, taking $k_y=0$ for a zero label. A charged
provisional edge will be kept as a separate transition
wherever its label $k_y$ is visible.

\par\smallskip
\noindent\textit{The second factorization.}
Apply Lemma~\ref{lem:cover-factorization} again. Include all provisional and
old classes, $c_i,p_i,k_y$ and the prescribed finite list
in the positive tests. Also include the following
finite comparisons with
sufficiently large integer multipliers $m$, which can be
chosen separately.
\begin{enumerate}
\item $k_y\le m a_y$, $k_y\le m p_i,m p_j$ for an edge
$y$ joining $i,j$.
\item $p_i\pm x_i\ge0$, $p_i\le m c_i$ and
$2c_i\le a_v$ for every old boundary vertex of colour $i$.
\item For every cut $C$ and every old vertex $v$ entirely
on side $C$, with $p_C^{\rm old}$ denoting the sum of old
crossing classes, include
\begin{equation}\label{anchor}
             a_v\le m\Big(p_C^{\rm old}+\sum_{i\in C}p_i\Big).
\end{equation}
\end{enumerate}
For the last comparisons write $B_C=\sum_{i\in C}B_i$
and similarly for $B'_C$. Since $\sum_i B'_i=L$ and
$B'_i\subseteq B_i$, distributivity gives
\[
 B_C=B_C\cap(B'_C+B'_{C^c})
      =B'_C+(B_C\cap B'_{C^c})
      \subseteq B'_C+J_C(B).
\]
The right side is generated by $\sum_{i\in C}p_i+p_C^{\rm old}$
by \eqref{cross}, proving \eqref{anchor}. Include $C$ equal to the full colour set as
well. In this notation $p_C^{\rm old}$ is the $p_C$ used
in Lemma~\ref{lem:disconnected-rows}.

Write $w$ for a coordinate of this second target, with basis
class $a_w$, and $a(w)$ for the coordinate of a tested
element $a$. At $w$ take $a_y(w)$ copies of each provisional
row $b_y$. The following equalities hold at each coordinate because
they hold in the tested subgroup and we evaluate them by the
first homomorphism in this second factorization.
\[
 a_v(w)=\sum_y b_y(v)a_y(w),\qquad
 x_i(w)=\sum_y d_y(e_i)a_y(w),\qquad
 u(w)=\sum_v h_v a_v(w).
\]
Define the permitted colours at $w$ by
\[
                        D(w)=\{i:p_i(w)>0\}.
\]
For $i\in D(w)$ the expansion of $p_i$ gives
$a_w\in B'_i$. The tests $p_i\le m c_i$ and $2c_i\le a_v$
give $c_i(w)\ge1$ and $a_v(w)\ge2$ for every old boundary
vertex $v$ of colour $i$. Every connected component of
that old input graph contains a permitted colour. In fact
for its colour set $C$ there is no old crossing at $w$,
so \eqref{anchor} applied to any of its inputs proves the
assertion. Each provisional copy belongs to just one such
component by its connectedness.

If $\pi(a_w)\ne0$, every input is from its own colour by
positivity in the quotient. Keep one boundary vertex at $w$. Its colour is permitted
and it has the required boundary multiplicities. We now deal
with residual $w$.

\par\smallskip
\noindent\textit{Joining paths without losing the required crossings.}
Fix one component of the total old input graph at $w$.
Keep the copies of provisional rows as distinguishable
objects. The charged copies are directed edges on their
endpoint colours. Their divergence at $i$ is $x_i(w)$
for colours in this component, and hence zero at every
nonpermitted colour by the second list of comparisons.

Pair the incoming and outgoing edges bijectively at each
nonpermitted colour. Do no pairing at permitted colours.
The finite list of edges breaks into directed paths with
permitted ends and directed cycles, allowing paths whose
ends agree. Each path from $i$ to $j$ with $i\ne j$ gives
a group of copies of total charge $n_i-n_j$. Keep each
such group separately. Its old input graph is connected,
since consecutive provisional rows share their joining
colour. Its endpoint ports are available from the first
and last copies. In particular, a provisional edge whose
two distinct ends are permitted remains a one-edge path.
This is the reason for pairing only at the other colours.

The remaining groups are balanced. These are the cycles,
the paths with equal ends and the single uncharged copies.
Each has connected old input graph. If there is at least
one group with nonzero charge, attach the balanced groups
one at a time to groups of nonzero charge sharing an old
colour, until all have been attached. This is possible
because the intersection graph of the groups' old colour
sets is connected. Indeed their connected graphs have
connected union, the component under consideration. At
each step there is an edge from the union of the groups
already rooted at a nonzero charge to a remaining group.
Attaching does not change the charge or destroy a port.
In particular two groups of nonzero charge are never joined.

If there is no nonzero group, take the entire component
as one balanced group. Base its loop at a permitted colour
in it. All old boundary copies of that colour are in this
component, so there are at least two available ports.

For each final group use the sum of its old rows. It has
connected old input graph and the required divergence.
The directed Euler criterion supplies a word from its
specified source to its target. Every old boundary input
colour is visited. A component with no residual edge has
only one colour and uses the empty word. Insert the
boundary edges at visits to their colours with a boundary
edge first and last. These can be chosen distinct, also
for a loop. Indeed, for an open trail insert an auxiliary
edge from the target to the source. A finite balanced
directed graph connected on its incident vertices has a
closed Euler tour by successive insertion of cycles. Cut
the tour at the auxiliary edge, or start at the chosen
base colour in the balanced case. A marked colour not
incident to an edge could only be a singleton component,
which is exactly the empty-word case. All the resulting rows annihilate the old
relations because each provisional row does.

\par\smallskip
\noindent\textit{Checking the new level.}
Assign class $a_w$ to every final group at $w$. Its endpoints
are permitted, and a loop is based at a permitted colour.
Thus all classes belong to the required $B'_i$. For a
provisional edge $y$ with $k_y(w)>0$, the first list of
comparisons gives a copy of $y$ and makes both its endpoints
permitted. It therefore yields a final edge of those same
endpoints, possibly with balanced groups attached. As
$k_y=\sum_w k_y(w)a_w$, the ideal generated by these final
edges contains $K_y$. This proves the required inclusion
from $J_C(B')$ into the new crossing ideal by
\eqref{trimeq}. The reverse inclusion follows from the
endpoint supports. Thus \eqref{cross} is restored.

Each final height is the product of its old row with the
old heights. The heights over $w$ sum to $u(w)$, and the
old-to-new incidence matrix $A$ satisfies
\[
       a_v=\sum_{w,\ell} A((w,\ell),v)a_w,\qquad
       A\ker q_0=0,\qquad d_{\rm new}=A d .
\]
Here $\ell$ enumerates final groups over $w$. These identities
follow since the steps first duplicate a basis image when
splitting its row, and subsequently partition copies of
the provisional rows without loss. More explicitly, the
unsplit old row at $w$ is $\sum_y a_y(w)b_y$. The groups
partition exactly these summands. Every $w$ has at least
one group since $u(w)>0$. Each requested positive class
has a nonnegative representative on the final level.
For each $w$ place its coordinate on one of the groups at $w$
and put zero on the remaining groups.
This choice represents the requested class, with all
relations among the resulting classes killed at the next
step. No relation involving an auxiliary test is being
assumed to hold at the split level.
The provisional level is used only to factor the class
maps. It imposes no further order or embedding requirement.

\par\smallskip
\noindent\textit{Initialization.}
Take a provisional level directly by Lemma~\ref{lem:cover-factorization}
on the subgroup generated by $u,H$, testing $u$ and using
heights $\gamma(u)$. The $x_i$ are signed elements of this
subgroup. Their coordinates define the provisional charges.
Use $N_i=\pi^{-1}(D_i)$. Each charged vertex is residual
and belongs to all these ideals. Apply Lemma~\ref{lem:prescribed-crossings}
to the provisional charges. In the second factorization use
a subgroup containing $u,H$, every provisional class $a_y$
and the $p_i,k_y$. Test positivity of $u,a_y,p_i,k_y$,
all comparisons in item (1), $p_i\pm x_i\ge0$ and
$u\le m\sum_i p_i$. With $h_y$ the provisional heights
we have $u(w)=\sum_y h_y a_y(w)>0$ and
$x_i(w)=\sum_y d_y(e_i)a_y(w)$. Thus every coordinate
has a copy, every coordinate has a permitted colour and
each nonpermitted colour has zero divergence. The unit comparison is available since the $B'_i$ generate $L$. In this first step there is
no old graph. At each residual $w$ perform the same pairing
at nonpermitted colours. Retain each path with distinct
ends as a separate group. Assign any remaining balanced
copies together to a loop at one permitted colour, which
exists by the unit test. Give each group height the sum
of the provisional heights of its copies. At a boundary
$w$ keep just one vertex of its colour and height $u(w)$.
At such a $w$ a permitted colour must be its unique quotient
colour, by positivity of the expansion of $p_i$. A coordinate
with $k_y(w)>0$ is residual and retains a copy of the edge
$y$ with both ends permitted, so the same crossing proof
applies. Summing the group heights and charges over each
$w$ recovers $u(w)$ and the $x_i(w)$.
The root has the prescribed number of edges to each
vertex. The port conditions begin with the transitions
between the first and second nonroot levels.

\par\smallskip
\noindent\textit{Passage to the limit.}
Apply the construction successively, exhausting $L^+$ by
the prescribed finite lists. If $q_n$ is the class map
at level $n$ and $A_n$ its next incidence matrix, then
\[
       q_{n+1}A_n=q_n,\qquad A_n\ker q_n=0,\qquad
       h_{n+1}=A_n h_n,\qquad d_{n+1}=A_n d_n .
\]
Thus the induced limit map is injective and preserves the
unit. Every positive class is represented by a positive
vector. Directedness gives surjectivity on groups, so the
limit is order isomorphic to $L$. A positive representative
of a class of $G^+$ uses only residual vertices by heredity.
Conversely residual vertices have classes in $G$, and no
residual parent feeds a boundary vertex. Thus the residual
limit is $G$, with quotient presented by the boundary
blocks. For example, if a vector has class in $G$, represent
that signed class by a residual vector at a common later
stage. The difference is killed one stage further. This
checks the quotient kernel as well as the cones. The boundary
unit is $\pi(u)$ and every within-colour boundary incidence
entry is at least two.

Every old vertex has a successor since its class is nonzero.
Every new vertex after the first level has at least two
boundary inputs, so the minimum height at least doubles at
each step. An isolated path would give a cylinder with a
unique continuation. The corresponding basis vector would
then have a single entry one at every later stage, and the
other entries zero. Its class is a minimal nonzero positive
of $L$, since any decomposition into two positives can be
witnessed coordinatewise. The cylinder cannot end on the
boundary by branching there. If it ends in the residual
sector, its class gives a minimal positive of $G$. A
representing projection in a matrix algebra over $I$ is
minimal, since any nontrivial subprojection would split its
class and a nonscalar AF corner has such a projection.
The ideal generated by a minimal projection is elementary.
Passing from a matrix algebra back to $I$ gives an elementary
ideal as well, by taking the corresponding matrix corner.
This is excluded. Thus the compact metrizable path space
is nonempty, zero-dimensional and perfect.
All the requirements of
Definition~\ref{def:finite-transition-certificate} are now satisfied.
\end{proof}

\subsection{The Vershik homeomorphism and the full invariant}

Proposition~\ref{gr:cofinal} gives a presentation of the
ordered cover with the prescribed transitions. We first
construct the homeomorphism and compute its index. We then
identify the fibres of the map on projection monoids induced
by the inclusion of the point-cut algebra in the crossed product.

\begin{proposition}[Realization of the compatible AF cover]
\label{prop:finite-certified-cover}
A compatible transition presentation gives an aperiodic Cantor
system $(X,T)$ with exactly $k$ minimal components. Its point-cut
AF algebra has scaled dimension group $(L,L^+,u)$, its canonical
residual AF ideal has scaled dimension group
\[
 (G,G^+,G^+\cap[0,u]),
\]
and its component index classes are $x_1,\ldots,x_k$.
More precisely, let $Z=\{z_i^+:1\leq i\leq k\}$ consist of
the maximal boundary path in each minimal component. The point-cut
algebra is
\[
 B_Z=\Cstar\bigl(C(X),u_TC_0(X\setminus Z)\bigr).
\]
\end{proposition}
\begin{proof}
We check continuity directly so that no condition on growth
of residual-to-residual multiplicities is used. Order root edges at each target arbitrarily.
Between successive nonroot levels, choose in each boundary
colour a common parent for all first edges of targets of that
colour, and one for all last edges. They may be the same parent, using distinct edges.
This gives a unique infinite minimal and maximal boundary
path $z_i^-,z_i^+$ per colour. Indeed the first-edge rule
forces each preceding vertex and edge on a minimal path,
and likewise at the other end. All sufficiently long
minimal prefixes of that colour agree on any fixed initial
segment, uniformly in their final vertex. The same holds
for maximal prefixes. Order the residual targets by the
Euler words with the reserved boundary edges first and last.
As no residual parent supplies such an edge, every infinite
extremal path lies entirely on the boundary.

On a nonmaximal path, the successor replaces the first
nonmaximal edge by the next edge with the same range, resets
the prefix before that edge to the least prefix to its new
source, and leaves the tail unchanged. Give a boundary vertex of colour $i$ both labels $i$.
For consecutive edges into a vertex, with parents $v,v'$
in that order at a nonroot level, the word rule is
\begin{equation}\label{match}
                        t(v)=s(v').
\end{equation}
The maximal prefix to a residual vertex $v$ ends with
an edge from boundary colour $t(v)$, and its minimal prefix
uses $s(v)$, from level two onwards. Thus a carry at level
$n+1$ replaces a maximal length-$n$ prefix with a minimal
one whose boundary colour agrees by \eqref{match}. If a
sequence tends to $z_i^+$ and is not eventually extremal,
the carry levels along its nonextremal terms tend to infinity.
The old prefixes force colour $i$ and the new prefixes tend
to $z_i^-$. The same argument applies to the predecessor.
Away from the extremal paths the carry is locally a fixed
prefix replacement. Consequently the successor with
$Tz_i^+=z_i^-$ is a homeomorphism, with the indicated
predecessor as inverse.

For each level $n$, all prefixes to a fixed vertex form a
tower, ordered from bottom to top, with the tail left fixed
during moves inside the tower. An orbit meeting a tower
contains every position in it. Increasing minimum heights
therefore exclude periodic points. Write $Y_i$ for the path space of boundary sector $i$. Within a boundary sector,
every cylinder is reached from every sufficiently late
tower by positivity of the incidence blocks. Its path space
is minimal. Every other path is eventually residual.
Replace successively longer prefixes by the least ones to
the same vertices. These points are in the same orbit and,
along a subsequence, converge to a minimal boundary path
by the boundary first edges. No additional minimal set
can occur.

\par\smallskip
\noindent\textit{The cut algebra and the index.}
Put $B=B_Z$. The prefix
matrix units within the towers form nested finite-dimensional
algebras, with incidence matrices $A_n$. Adjacent steps
inside a tower are $u_T$ times clopen projections avoiding
$Z$, so these algebras lie in $B$. Conversely their
diagonals exhaust $C(X)$ in the limit, and the unions of
the top cylinders decrease to $Z$. A clopen set missing
$Z$ therefore misses every sufficiently late top. On it
$u_T$ acts by the corresponding matrix units. This proves
that the limit is $B$, with scaled group $L$.

As $U=X\setminus\bigcup_i Y_i$ is invariant and misses
$Z$, the algebra $B$ contains $I_T$. The residual blocks
generate precisely this ideal. Their matrix units belong
to $I_T$ and every compact-open subset of $U$ is a union
of sufficiently late residual cylinders. These projections
generate $I_T$ as an ideal of $B$, since they contain an
approximate unit for $I_T$. In particular the scaled ideal
group is $(G,G^+,G^+\cap[0,u])$.

For a colour $i$, choose $F_i$ to be the indicator of paths with first vertex
on boundary colour $i$. On a residual tower at level $n\ge2$
the top has $F_i$-value $\one_{\{t(w)=i\}}$, where $w$ is
its vertex. The predecessor of the bottom has value
$\one_{\{s(w)=i\}}$. Indeed the next edge out of $w$
is never first, so the predecessor uses the immediately
preceding edge at level $n+1$ and the maximal prefix to
its parent. Equation~\eqref{match} gives the asserted
colour, also for a residual parent. The function
$F_i\circ T^{-1}-F_i$ vanishes near the boundary and is
constant on the cylinders of a sufficiently late level.
It vanishes on the boundary towers there, since their
cylinders all have boundary continuations. Summing it down
each residual tower gives exactly $d_{n,i}(w)$ by
telescoping. Formula~\eqref{eq:dynamic-function-index} proves that the marked
index is $x_i$.
\end{proof}

It remains to recover the middle projection monoid. The
calculation applies to any choice of one cut point in each
minimal component.

\Needspace{8\baselineskip}
\begin{lemma}[The supported quotient for an arbitrary point cut]
\label{lem:dyn-orbitcut-monoid}
Let $(X,T)$ be an aperiodic Cantor system with finitely many
minimal components $Y_i$. Choose $z_i\in Y_i$ and put
$Z=\{z_1,\ldots,z_k\}$. Write $Q_T=A_T/I_T$ and
$B_Z=\Cstar(C(X),u_TC_0(X\setminus Z))$.
Inclusion induces a surjection $\rho_Z:\V(B_Z)\to\V(A_T)$
with the interval properties of Theorem~\ref{pi:cover-input}.
For $a\in\V(B_Z)$ with quotient class $y\in\V(Q_T)$,
\begin{equation}\label{eq:dyn-orbitcut-local-congruence}
 \rho_Z^{-1}(\rho_Z(a))
     =a+\partial_T(H_{Q_T}(y))\subseteq\Kzero(B_Z)^+ .
\end{equation}
\end{lemma}
\begin{proof}
Lemma~\ref{lem:dynamic-diagonal-representatives} gives surjectivity
and identifies $\V(B_Z/I_T)$ with $\V(Q_T)$. Since $B_Z/I_T$
is AF, $\Kzero(I_T)$ embeds in $\Kzero(B_Z)$.
For $a,b$ over $y$ we therefore have $b-a=d-c$ with
$c,d\in\Kzero(I_T)^+$. Thus $b+c=a+d$ in the AF monoid.
By ideal cancellation in $\V(A_T)$, $\rho_Z(a)=\rho_Z(b)$
exactly when $\rho_Z(a)+c=\rho_Z(a)+d$, equivalently
$d-c\in\partial_T(H_{Q_T}(y))$ by
Proposition~\ref{pi:local-stabilizer-input}.

We show that the entire translate is positive. First represent
$a$ in $B_Z$ by a diagonal projection of rank $f$. Indeed, for
clopen neighbourhoods $D$ decreasing to $Z$, the algebras
$\Cstar(C(X),u_TC_0(X\setminus D))$ have dense union in $B_Z$.
The translates of $D$ cover $X$ since $D$ meets every minimal
set. A finite subcover bounds the gaps between visits. The
segments from just after one visit through the next form towers
with tops in $D$. As in Proposition~\ref{prop:cantor-af-ideal},
the algebra is a direct sum of matrix algebras over the clopen
bases, with diagonal in $C(X)$. Approximation and spectral
cutting, followed by diagonalization on clopen pieces, give $f$.

Take $n\in H_{Q_T}(y)$ in the component coordinates.
For each $i$ with $n_i\ne0$, $\supp f$ meets $Y_i$.
Choose $|n_i|$ strictly negative and $|n_i|$ strictly positive
times at which the orbit of $z_i$ visits $\supp f$.
Shrink clopen neighbourhoods $D_i$ of $z_i$ so that all selected
translates are pairwise disjoint in $\supp f$, $D_i\cap Z=\{z_i\}$,
and all nonzero translates up to the chosen times in either
direction avoid $Z$. This uses aperiodicity and disjointness
of the components.

In $B_Z$ each chosen negative translate is equivalent to $D_i$
and each positive one to $TD_i$, since none of the intervening
forward steps starts in $Z$. Hence
\[
       \sum_{i:n_i\ne0}|n_i|
          \bigl([\one_{D_i}]+[\one_{TD_i}]\bigr)\le a .
\]
In $\Kzero(B_Z)$ we have
$[\one_{TD_i}]-[\one_{D_i}]=\partial_T(e_i)$.
Indeed, the difference between $\one_{D_i}$ and a clopen
indicator extending the component values of $e_i$ vanishes
on $Z$, so it and its translate have equal classes in $B_Z$.
Apply \eqref{eq:dynamic-function-index} to the extension.
The inequality now gives $a+\partial_T(n)\ge0$. This proves
\eqref{eq:dyn-orbitcut-local-congruence}. The interval assertions
follow as in Theorem~\ref{pi:cover-input}, since
$H_{Q_T}(y+y')=H_{Q_T}(y)+H_{Q_T}(y')$.
\end{proof}

\begin{proof}[Sufficiency in Theorem~\ref{thm:dyn-general-range}]
Propositions~\ref{gr:cofinal} and~\ref{prop:finite-certified-cover}
realize the ordered cover and its prescribed component indices.
Identify the quotient projection monoids via the groups $D_i$
and the odd groups via the component generators. These maps
preserve the support subgroups. Under $\V(B_Z)=L^+$ the maps
$\rho_Z$ and $\rho$ now have identical fibres by
\eqref{eq:dyn-orbitcut-local-congruence} and
\eqref{eq:pi-cover-congruence}. Thus $\rho_Z(a)\mapsto\rho(a)$
is a monoid isomorphism onto $M$ preserving the unit and the
ideal and quotient maps. This also identifies the native scales,
by intersecting the unit interval with the ideal for the
residual scale.

Scaled AF classification \cite{ElliottAF} gives the specified
residual algebra. On each minimal component the scaled $\Kzero$
group is the prescribed $D_i$ and the implementing unitary
generates $\Kone$. The scaled isomorphism and the map on this
generator preserve the graded dimension range because every
nonzero projection in a simple summand is full.
Thus Theorem~\ref{pi:classification-input}, applied to the
extensions with zero ideal, identifies the marked quotient
algebras. See also \cite[Section~7]{ElliottAT}.
\end{proof}

\begin{corollary}[Recognizing Cantor crossed products]\label{cor:dyn-recognition}
Let $0\to I\to E\to Q\to0$ be a unital extension with the endpoint
hypotheses of Theorem~\ref{thm:dyn-general-range}. There is a
unital isomorphism from $E$ to an aperiodic Cantor crossed
product with precisely $k$ minimal components, carrying $I$
onto the residual ideal and the marked generators to the
component implementing-unitary classes, if and only if the marked
data satisfy the conditions of that theorem.

Fix the labels of the quotient summands and generators $e_i$.
If any marking is realizable, the realizable markings are precisely
$(\varepsilon_i e_i)_{i=1}^k$ with
\[
   \varepsilon_i\in\{1,-1\},\qquad
   \sum_i\varepsilon_i\partial_E(e_i)=0 .
\]
There are then $2^{k-\operatorname{rank}(\im\partial_E)}$ such
markings. Thus for recognition without prescribed signs it
suffices to test any one marking satisfying the displayed equation,
provided one exists.
\end{corollary}
\begin{proof}
The actual invariant is admissible by
Proposition~\ref{pi:local-stabilizer-input}. Apply
Theorem~\ref{thm:dyn-general-range} and the classification
input, Theorem~\ref{pi:classification-input}. The converse is
necessity in the range theorem.

The displayed equation is necessary since the global implementing
unitary lifts the sum of the component generators. Given one
realization, use its marking as the reference. By
Proposition~\ref{prop:cantor-index-rank}, the other solutions
are exactly the sign choices constant on each block of the
invariant clopen atoms. On each atom assigned a negative sign
replace $T$ by $T^{-1}$. The crossed product on that atom is
canonically isomorphic to the original one by fixing functions
and sending the implementing unitary to its adjoint. These
isomorphisms and the identities on the remaining atoms preserve
the residual ideal and implement precisely the prescribed sign
changes. The number of atoms is
$k-\operatorname{rank}(\im\partial_E)$, giving the count.
\end{proof}

Here the signs may be reversed on each invariant clopen atom.
In Corollary~\ref{cor:cantor-classification} the isomorphism of
the middle monoids is fixed, and only atoms containing a single
minimal component contribute a free sign
(Remark~\ref{rem:cantor-index-indec}).

\subsection{An order criterion for finite factorization}\label{sec:local}

We now characterize \textup{(F)} without auxiliary factorizations.
For this purpose $G$ may be the ordered group of any separable
AF algebra, and $\delta:\Z^k\to G$ any homomorphism.
For a primitive ideal $P$ write $q_P:G\to G_P=G/P$ and
$\delta_P=q_P\delta$. We continue to put $H=\im\delta$ and
$K_J=\delta^{-1}(J)$. Consider the following conditions.
\begin{enumerate}[leftmargin=2.4em]
\item[\textup{(K)}] For each primitive $P$, $K_P$ consists of all
vectors constant on the blocks of some partition of the colours.
\item[\textup{(P)}] $G/(J+H)$ is torsion free for every order ideal $J$.
\item[\textup{(B)}] For each colour set $C$ and $b\in G^+$,
if $x_C\in I_b$, then $-b\le x_C\le b$.
\end{enumerate}
Here a block can be a singleton. In particular \textup{(A)}
implies \textup{(K)}, with $S(P)$ as one block and singleton
blocks off it. For comparison,
the local infinitesimality condition is
\begin{equation*}\tag{I}
                 x_C\in J\quad\Longrightarrow\quad x_C\in\Inf(J)
              \qquad\text{for every }C,J .
\end{equation*}

\begin{theorem}[Factorization from the order conditions]\label{thm:order-factorization}
Condition \textup{(F)} is equivalent to \textup{(K)}, \textup{(P)}
and \textup{(B)}. In this criterion it suffices to check
\textup{(P)} and \textup{(B)} in the primitive quotients.
Condition \textup{(I)} implies \textup{(B)}, and the converse
holds when $I$ is nowhere scattered.
\end{theorem}

The role of \textup{(B)} is to control how much of a positive
element is needed to absorb a cut. At a primitive quotient with
compact operators it bounds the possible ranks. In the other
primitive quotients it lets us turn inequalities modulo ideals
into strict inequalities on the coordinates of a diagram.

\begin{lemma}[Purity in residual quotients]\label{lem:index-purity}
Condition \textup{(F)} implies \textup{(K)} and \textup{(P)}.
Under \textup{(K)}, every $K_J$ is a partition subgroup, and
\textup{(P)} holds if $G_P/\im\delta_P$ is torsion free for each
primitive $P$.
\end{lemma}
\begin{proof}
The argument for \textup{(F)} in Lemma~\ref{fl:quotient-purity}
uses only $G,\delta$ and gives \textup{(K)}. Under \textup{(K)},
$K_J=\bigcap_{P\supseteq J}K_P$ by
Lemma~\ref{gen:signed-detection}, with $P$ primitive. The partition
is obtained by imposing all these equalities of coordinates.
In particular $\delta(\one)=0$.

Suppose $mg-\delta(n)\in J$, $m\ge1$, and let $r$ be the vector
of least nonnegative residues of the entries of $n$ modulo $m$.
Under \textup{(F)}, write $mg-\delta(n)=j_+-j_-$ with
$j_\pm\in J^+$ and apply the factorization to a subgroup
containing $g,H,j_\pm$, testing $j_\pm$. At every coordinate
whose basis image is outside $J$, both corrections vanish by
heredity. Thus the difference row on $n$ is divisible by $m$
and vanishes on $r$. Applying $\beta$ gives $\delta(r)\in J$.

Alternatively assume purity in the primitive quotients. For
each primitive $P\supseteq J$ there is $v_P\in\Z^k$ with
$g-\delta(v_P)\in P$. Then $n-mv_P\in K_P$, so $r\in K_P$
by \textup{(K)}. Again $\delta(r)\in J$. In both cases
$g-\delta((n-r)/m)\in J$ by torsion freeness of $G/J$.
\end{proof}

\begin{lemma}[Bounds on cuts]\label{rem:cut-bound}
Condition \textup{(F)} implies \textup{(B)}. The bound passes
to order ideal quotients and can be checked on primitive
quotients. Under \textup{(K)} and \textup{(B)}, in every such
quotient the following conclusions hold, with the same notation
for the images.
\begin{enumerate}[label=\textup{(\roman*)}]
\item If $z+x_C\ge0$ and $z+Mp\ge0$ for $p\ge0$ and an integer
$M\ge0$, then $z+p\ge0$.
\item If $\delta(n)\ge0$, each of its superlevel cut summands is
positive. In any irreducible representation the rank of $\delta(n)$
is at most
$\max_i n_i-\min_i n_i$.
\end{enumerate}
\end{lemma}
\begin{proof}
For \textup{(F)} test $b$ and $mb\pm x_C$ for sufficiently large
$m$. The cut coordinate vanishes wherever $\alpha(b)$ vanishes
and elsewhere has magnitude at most one. Apply $\beta$.
For descent, if $x_C+J\in I_{b+J}$ with $b\ge0$, then
$x_C\in I_b+J$. Thus $x_C\in I_{b+j}$ for some $j\in J^+$.
Apply the bound and pass to the quotient. Conversely positivity
is detected in primitive quotients. Indeed, if a signed class
fails to be positive, a fixed simplicial representative has a
negative coordinate at every later level. Each negative coordinate
beyond the initial stage has a negative predecessor. Finite branching gives an infinite
path of such coordinates. Keep all vertices reaching its tail.
No deleted vertex feeds a surviving one, so the path coordinates
stay negative in this primitive quotient, as in the cofinal path
argument of Lemma~\ref{gen:signed-detection}.

We compare \textup{(I)} and \textup{(B)} here as well. If
$x_C\in\Inf(I_b)$ and $b>0$, every state normalized at $b$
takes value one on $b\pm x_C$. Thus these elements are positive.
Indeed, in unital simplicial stages for $(I_b,b)$ a failure of
positivity gives negative coordinates arbitrarily late.
Restricting their normalized evaluations to earlier stages and
taking a diagonal limit gives a state with nonpositive value.
Conversely, for nowhere scattered $I$, Lemma~\ref{fl:small-full}
gives $c$ generating $I_b$ with $Nc\le b$ for any $N\ge1$.
By \textup{(B)}, $-b\le Nx_C\le b$. Every positive
homomorphism on any ideal containing $x_C$ therefore kills it,
by choosing $b$ in that ideal. Under \textup{(K)} the level-set
decomposition also gives
\begin{equation}\label{all}
  \textup{(I)}\quad\Longleftrightarrow\quad
          H\cap J\subseteq\Inf(J)\quad\text{for every }J.
\end{equation}

For \textup{(i)} use the least possible $M$. Put $a=z+x_C$
and $v=z+Mp$. If $M\ge2$, then $x_C=a+Mp-v\in I_{a+p+v}$.
The upper bound gives $(M-1)p\le2v$, so $p\in I_v$. Now
$x_C\in I_{a+v}$, and a second application gives $Mp\le2v$.
Thus $v\ge p$ by unperforation, contradicting minimality.
We have proved
\begin{equation}\label{cap}
        z+x_C\ge0,\quad z+Mp\ge0,\quad p\ge0
                      \quad\Longrightarrow\quad z+p\ge0 .
\end{equation}

For \textup{(ii)} let $d=\max n_i-\min n_i$ and
$C_j=\{i:n_i\ge\min n_i+j\}$, $1\le j\le d$. Write
$h=\delta(n)=\sum_j x_{C_j}\ge0$. Each $x_{C_j}$ lies in
$I_h$ by the partition description of the preimage of that
ideal. Hence $h-x_{C_j}\ge0$ by \textup{(B)}. Deleting any
one occurrence leaves a nested list of length $d-1$, itself
the superlevel list of the sum of its indicators. Induction
on $d$, deleting a different occurrence from the one under
consideration, proves positivity of each summand.
A positive cut $x$ cannot dominate $2t$ for $t>0$. Otherwise
$x\in I_{x-t}$ and $x\le x-t$. Thus every later coordinate
of a positive representative of $x$ is at most one, using AF
stages with nonzero basis classes. Its projection corner is
commutative, being the limit of commutative corners, and has
rank at most one in any irreducible representation. Summation
proves the rank bound.
\end{proof}

\par\smallskip
\noindent\textbf{Localizing a failure.}
Fix $E,\mathcal P$ as in \textup{(F)}. We can require that
$\mathcal P$ generate $E$, by writing each generator as a
difference of positives and enlarging both lists. Any solution
restricts to the original group. Call $r:E\to\Z$ admissible
if $r(\mathcal P)\ge0$ and its charge $r\delta$ is zero or
a coordinate difference. For an order ideal $J$ ask whether
\begin{equation}\label{fixedlist}
 g+J=\sum_\ell r_\ell(g)t_\ell\qquad(g\in E),
              \qquad t_\ell\in(G/J)^+,
\end{equation}
for finitely many admissible rows. The domain is always the
original $E$. Individual rows need not vanish on $E\cap J$.

\begin{lemma}[A path of failing rows]\label{lem:infinite-rank-rows}
If \eqref{fixedlist} fails at zero, there is an ideal $P$
maximal for this failure. It is primitive. In an AF presentation
of $G_P$ we may lift a basis of $q_P(E)$ at one stage and
precompose with $q_P|_E$. There is then a cofinal path on which
every later coordinate on $E$ lies outside the monoid generated
by the admissible rows.
\end{lemma}
\begin{proof}
A solution descends to any larger ideal. A solution modulo a
directed union already holds modulo one of the ideals. Lift
the coefficients positively and take the differences on a basis
of $E$. These finitely many differences lie in one member of
the family. Zorn's lemma now gives $P$.

Take increasing finite-dimensional subalgebras of the AF quotient
and lift the indicated basis, passing far enough to witness the
tests. At each later stage some coordinate on $E$ is outside the
row monoid. Otherwise the basis classes of that stage would solve
\eqref{fixedlist}. Each such coordinate has a predecessor with
the same failure because the incidence matrices are nonnegative.
Choose an infinite path of failing coordinates by finite branching.
Retain all vertices that eventually reach it, as in
Lemma~\ref{gen:signed-detection}. The path coordinates are
unchanged since deleted vertices cannot feed the path. A solution after this deletion would give a decomposition
of every sufficiently late coordinate into admissible rows,
by representing the positive coefficients and witnessing the
equalities on a basis at a common stage. Thus failure persists.
By maximality no nonzero ideal was deleted. The path is cofinal,
so the quotient is primitive.
\end{proof}

\begin{lemma}[Growth along a cofinal path]\label{lem:primitive-lower-bounds}
In a primitive AF algebra fix a faithful irreducible representation.
If $b>0$ has infinite rank, its coordinates along any cofinal
path tend to infinity. In particular, for each $N\ge1$ there is
$t>0$ with $Nt\le b$.
\end{lemma}
\begin{proof}
Take a projection representing $b$ at a matrix-amplified stage.
Its ranks along the path are nondecreasing. If they were bounded
by $M$, the sum of the ranks across all blocks of any single
later level would be at most $M$. Indeed, those blocks all feed
a common later vertex on the path. The corresponding corners
would have dimension at most $M^2$, so their limit would be
finite dimensional. The corner acts irreducibly on the range
of the projection, contradicting infinite rank. Take as $t$ the
basis class of a path vertex where the rank is at least $N$.
\end{proof}

\begin{proof}[Completion of the proof of Theorem~\ref{thm:order-factorization}]
Assume \textup{(K)}, \textup{(P)} and \textup{(B)}.
If \textup{(F)} fails, choose a fixed failing list as above and
a maximal failing ideal $P$ by Lemma~\ref{lem:infinite-rank-rows}.
Fix a faithful irreducible representation of the primitive AF
quotient. It either contains no nonzero compact operators or
contains all compact operators. Indeed, a nonzero compact
gives a finite-rank projection by functional calculus, hence a
rank-one projection by irreducibility of the corner, and then
all compacts by irreducibility.

\par\smallskip
\noindent\emph{The case without compact operators.}
Put $G'=G/P$, $E'=q_P(E)$ and $H'=q_P(H)$.
We have $H'\cap(G')^+=\{0\}$ by Lemma~\ref{rem:cut-bound},
since every nonzero projection has infinite rank. Also $E'\ne0$,
since otherwise the empty sum solves the list.

\par\smallskip
\noindent\emph{The row monoid.}
Let $R$ be the additive monoid generated by the admissible
homomorphisms $r:E\to\Z$ for this fixed list, and put
$\Lambda=\operatorname{Hom}(E',\Z)$, regarded as a subgroup
of $\operatorname{Hom}(E,\Z)$ by pullback.
The individual rows generating $R$ need not descend to $E'$.
We will show that the path coordinates eventually belong to
$R$. The group generated by the rows controls integrality, and
the inequalities defining their cone control positivity.

The monoid $R$ is finitely generated. Record each admissible
row by its nonnegative values on the tests, which determine it.
For each of the finitely many charges $r\delta$, take the
coordinatewise minimal nonzero rows of that charge. There are
only finitely many, since any infinite sequence in $\Z_{\ge0}^d$
has a coordinatewise nondecreasing infinite subsequence by
successive subsequence selection. Subtracting a dominated
minimal row leaves a nonnegative row of zero charge. Induction
on the sum of the coordinates gives the assertion.

We next prove that $R\cap\Lambda$ generates $\Lambda$ as a group.
Indeed, there is $\ell\in\Lambda$ annihilating $H'$ and strictly
positive on every nonzero image of a test. The group $E'/H'$
embeds in $G/(P+H)$ and is finitely generated and free by (P), and no nontrivial nonnegative rational
combination of the nonzero test images belongs to the rational
span of $H'$, by clearing denominators and using
$H'\cap (G')^+=\{0\}$. Separate zero from their convex hull modulo
$H'$ and clear denominators in a rational separating functional.
Here a real relation giving zero would give a rational one by
rational approximation on its positive support.
Adding a sufficiently large multiple of $\ell$ shows that every
functional annihilating $H'$ is a difference of two members of
$R\cap\Lambda$. The group $H'$ is a direct summand of $E'$ by
(P). By \textup{(K)}, the integral dual of $H'$ is generated by
coordinate differences within the blocks defining $K_P$, using
one fixed colour per block as base.
Extend each difference and its negative to $E'$ and add a large
multiple of $\ell$. These too are members of $R\cap\Lambda$,
proving the assertion.

\par\smallskip
\noindent\emph{The cone inequalities.}
Write the rational polyhedral cone generated by $R$ in
$\operatorname{Hom}(E,\R)$ as the intersection of finitely many
half-spaces $r(g)\ge0$ with $g\in E$. We claim that whenever
$q_P(g)\ne0$ for one of these inequalities, $q_P(g)>0$ in $G'$.
First, every $a\in E$ nonnegative on all rows of $R$ has
nonnegative image modulo every nonzero order ideal $J$ of $G'$.
Indeed, by maximality the map $E\to G'/J$ has a solution of
\eqref{fixedlist}, a sum of admissible rows with positive
coefficients in $G'/J$.

Fix $g$ with $q_P(g)\ne0$. Since $R$ contains every integral
row nonnegative on the tests and annihilating $H$, separation
of rational polyhedral cones gives
\[
 m g=b+\delta(n),\qquad m\ge1,\qquad
 b=\sum_{a\in\mathcal P} b_a a,\quad b_a\in\Z_{\ge0}.
\]
Indeed otherwise one could strictly separate $g$ from the cone
of the tests plus the real span of $H$ by a rational functional
and clear denominators. The decomposition can be taken rational
by elimination. If $q_P(b)=0$, then $m q_P(g)\in H'$.
The shifted extensions of both signs constructed above must
be nonnegative on $q_P(g)$. Their shifts vanish on $H'$, so
every within-block difference vanishes on $n$. This forces
$m q_P(g)=\delta_P(n)=0$, a contradiction.

Put $d=\max_i n_i-\min_i n_i$ and let $C_j$ be the nested
sets $\{i:n_i\ge\min_i n_i+j\}$ for $1\le j\le d$. Set
\[
 b_0=b,\qquad b_j=b+\sum_{s=1}^j x_{C_s},\qquad b_d=mg,
\]
where the last equality uses $\delta(\one)=0$. All $b_j$ are
nonnegative on $R$. For an admissible row $r$ the successive
increments $r(x_{C_s})$ are all nonnegative or all nonpositive,
since the sets are nested and $r\delta$ is zero or a single
coordinate difference. Both endpoint values are nonnegative.

Choose $N>d$. The class $q_P(b)>0$ has infinite rank, so there
exists $t>0$ in $G'$ with $Nt\le q_P(b)$ by
Lemma~\ref{lem:primitive-lower-bounds}. We show inductively
that
\begin{equation}\label{budget}
                 q_P(b_j)\ge (N-j)t \qquad(0\le j\le d).
\end{equation}
For $j\ge1$, set
$z=q_P(b_j)-(N-j+1)t$. Then $z-q_P(x_{C_j})\ge0$ by induction.
Also $z+Mt\ge0$ for some $M$ by the positivity of $q_P(b_j)$
modulo $I_t$ proved above. Apply \eqref{cap} in $G'$ with
the complementary cut, whose index is $-q_P(x_{C_j})$.
This gives $z+t\ge0$ as required. Thus $m q_P(g)\ge(N-d)t>0$,
proving the claim by unperforation.

\par\smallskip
\noindent\emph{The conductor and the failing path.}
Let $F$ be the face of the cone of $R$ on which the defining
inequalities with $q_P(g)=0$ are equalities. Then $R_F=R\cap F$
is generated by those of the fixed generators of $R$ lying
in $F$, because each defining functional is nonnegative on them.
They span $F$ as a cone. The group $\Gamma$ generated by $R_F$
contains $\Lambda$, since $R\cap\Lambda\subseteq R_F$.

There is $q\in R_F$ with $q+(F\cap\Gamma)\subseteq R_F$.
Indeed, write a member of $F\cap\Gamma$ as a nonnegative real
combination of the generators of $R_F$. Removing integer parts
leaves a lattice point of $\Gamma$ in a bounded set.
Each of the finitely many possible remainders is a difference
of two members of $R_F$. Take $q$ to be the sum of the
subtracted terms in these differences.

The cofinal path in Lemma~\ref{lem:infinite-rank-rows} has rows
$r_w$ in $\Lambda$ and outside $R$. For each defining
$g$ with $q_P(g)\ne0$, the values $r_w(g)$ tend to infinity
along the path. Indeed $q_P(g)>0$ has infinite rank, so this
follows from the cofinal path argument in
Lemma~\ref{lem:primitive-lower-bounds}, after witnessing positivity
at a common stage. Thus eventually $r_w(g)\ge q(g)$ on all these
inequalities. On the remaining ones both rows vanish. Consequently
$r_w-q\in F\cap\Gamma$, since $r_w\in\Lambda\subseteq\Gamma$.
The defining property of $q$ gives $r_w\in R_F$, a contradiction.

\par\smallskip
\noindent\emph{The case with compact operators.}
Write $G_P^{\rm c}=\Z e$ for the order ideal of the compact
operators, where $e$ is the class of a rank-one projection.
It is essential and simple, hence intrinsic.
By maximality there is a solution of \eqref{fixedlist} modulo
this further ideal. Discard terms with zero basis image
in $G_P/G_P^{\rm c}$ and lift every remaining positive basis image
to $t_\ell\in G_P^+$. The lifts have infinite rank. There
is a homomorphism $z:E\to\Z$ with
\begin{equation}\label{ranklift}
           q_P(g)=\sum_\ell r_\ell(g)t_\ell+z(g)e .
\end{equation}

Draw an edge $i\to j$ for each $r_\ell\delta(n)=n_i-n_j$,
keeping repeated edges. Every edge belongs to a directed cycle. Otherwise choose the set
$C$ of all colours which can reach the source of an edge between
two strongly connected components, including the source itself.
No edge enters $C$ and some edge leaves it. Evaluating
\eqref{ranklift} at $g=x_C=\delta(\one_C)$ gives a nonzero positive cut modulo
$G_P^{\rm c}$. Every lift of this class is positive of infinite
rank, since a positive lift has infinite rank and one can
subtract arbitrarily many rank-one projections from it.
This contradicts Lemma~\ref{rem:cut-bound} in $G_P$.

Let $W$ be the vectors constant on each unoriented connected
component of the graph, including isolated colours. On $W$,
\eqref{ranklift} reads $\delta_P(n)=z\delta(n)e$.
Its kernel is $W\cap K_P$. By \textup{(K)} this imposes only
equalities between the component values. Its codimension in $W$
is at most one, so either there is no further equality or exactly
two components must have the same value. In the first case
$z\delta$ vanishes on $W$. In the second it is an integer
multiple of the difference of these two values. Evaluation on
one component indicator shows that the multiple is $\pm1$,
since the cut or its negative is positive of rank at most one.
Thus a zero or a coordinate difference $\lambda$ agrees with
$z\delta$ on $W$.

The integral functional $\lambda-z\delta$ vanishes on $W$,
so it is an integral linear combination of the $r_\ell\delta$.
This follows by summing endpoint differences along paths
in each component. Choose the coefficients $m_\ell$
arbitrarily large and positive while retaining the identity
\[
             z\delta+\sum_\ell m_\ell r_\ell\delta=\lambda .
\]
Indeed a sum of directed cycles gives a zero combination
strictly positive on every edge. For rows with zero charge the coefficients can be increased
freely. Then $z'=z+\sum_\ell m_\ell r_\ell$ is
nonnegative on the tests. For a test on which all rows
vanish this already follows from \eqref{ranklift}. For
each other test at least one row is strictly positive there.

Finally replace $t_\ell$ by $t_\ell-m_\ell e\ge0$, using
the infinite rank of the lift. For every $g\in E$ we obtain the identity
\[
 \sum_\ell r_\ell(g)(t_\ell-m_\ell e)+z'(g)e=q_P(g).
\]
All rows including $z'$ are admissible. This contradicts
failure at $P$ and proves the assertion, including the case
of an empty list of lifts.
\end{proof}

\begin{corollary}[Dynamical range by order tests]\label{cor:local-range}
For any separable AF algebra $I$ and admissible data as in
Theorem~\ref{thm:dyn-general-range}, the exact conditions for
a marked realization are \textup{(E)}, \textup{(A)}, \textup{(Q)},
\textup{(P)} and \textup{(B)}. Replacing \textup{(B)} by
\textup{(I)} gives sufficient conditions, which are also necessary
if $I$ is nowhere scattered.
\end{corollary}
\begin{proof}
Condition \textup{(A)} supplies \textup{(K)}. Apply
Theorems~\ref{thm:dyn-general-range} and~\ref{thm:order-factorization}.
\end{proof}

The kernel assertion in \textup{(A)} matters here. For instance,
in the simple dimension group $\Z[1/2]\oplus\Z$ ordered strictly
by the first coordinate, let $\delta(n)=(0,n_1+n_2-2n_3)$.
This is a dimension group by density of the first coordinates
and interpolation, with equality of a lower and an upper bound
settling the non-strict case. The image is pure and infinitesimal.
Thus \textup{(P)} and \textup{(B)} hold. No nonempty proper cut
has zero index, yet the kernel is larger than the constants.
This violates \textup{(K)}.

Example~\ref{ex:bns-two-ends} shows why local infinitesimality
can be too strong. Evaluation at any point of $K$ takes value
one on $\partial_h(1,0)$. Example~\ref{ex:finite-rank-index}
below gives a stably finite example with finite ideal lattice.

\subsection{Primitive quotients and the type I case}\label{sec:typei}

Suppose a faithful irreducible representation of the primitive
AF quotient at $P$ contains the compact operators. As above, their
order ideal $G_P^{\rm c}$ is intrinsic. It is the unique minimal
nonzero ideal, since it is simple and essential. Its rank-one
class is denoted by $e$. Consider the following test at each
such $P$,
\begin{equation*}\tag{R}\label{ranktest}
  q_P(x_C)+G_P^{\rm c}\notin
       (G_P/G_P^{\rm c})^+\setminus\{0\}
                 \qquad\text{for every colour set }C .
\end{equation*}
Equivalently, every positive cut in $G_P$ has finite rank.
Indeed, if the image modulo the compacts is positive and nonzero,
a positive lift has infinite rank. Adding or removing finitely
many rank-one classes preserves positivity and infinite rank.

\begin{theorem}[Primitive quotient test]\label{thm:primitive-test}
Assume \textup{(K)} and \textup{(P)}. Then \textup{(F)} is
equivalent to \eqref{ranktest} together with \textup{(B)} on
the primitive quotients containing no nonzero compact operators.
With this last condition retained, testing the finitely many
cuts in \eqref{ranktest} at each primitive is equivalent to
requiring the same exclusion for the entire index image.

In particular for type~I residual ideals the exact range criterion
is \textup{(E)}, \textup{(A)}, \textup{(Q)}, \textup{(P)} and
\eqref{ranktest}. For CCR residual ideals \eqref{ranktest}
is automatic.
\end{theorem}
\begin{proof}
Necessity, including the exclusion for all index images, follows
from Lemma~\ref{rem:cut-bound}. Conversely we prove \textup{(B)}.
By taking the complementary cut we need only check the upper bound.
If $x_C\in I_b$ and $b-x_C\not\ge0$, choose an ideal $P$ maximal
for failure of this inequality modulo $P$. This is possible by
positive lifting and unions of chains. As in the negative path
argument of Lemma~\ref{rem:cut-bound}, a primitive further quotient
would still see the failure, so $P$ is primitive.

By hypothesis the primitive quotient contains the compacts.
Write bars for images there. By maximality $\bar b-\bar x_C$
is positive modulo the compacts. A nonzero positive image would
give positivity already in $G_P$. Thus
$\bar x_C=\bar b+l e$ with $l\ge1$. We have $\bar b\ne0$
since $\bar x_C\in I_{\bar b}$. By \eqref{ranktest} the cut
has finite rank, say $\bar x_C=d e$ with $d\ge2$.
By purity $e=\delta_P(v)$ for some $v$, hence
$\one_C-dv\in K_P$. Since $\bar x_C\ne0$, some block of
\textup{(K)} meets both sides of $C$. Evaluating at two of
its colours on opposite sides gives $1=d(v_i-v_j)$, impossible.
This proves \textup{(B)}, so Theorem~\ref{thm:order-factorization}
applies. In the type~I case every irreducible image contains the
compacts, and in the CCR case every such image equals the compacts.
The range assertions follow from Corollary~\ref{cor:local-range}.
\end{proof}

\begin{lemma}[Localization and a diagram test]\label{lem:localize-factorization}
Condition \textup{(F)} passes to order ideal quotients and can
be checked on primitive quotients. It can also be checked in any
simplicial presentation of $G$. Represent the $x_i$ at a common
stage and denote by $D_n$ the matrix of their column vectors
propagated to each later stage $n$. Write $A_{n,m}$ for the
incidence matrix from stage $n$ to stage $m$. Then \textup{(F)} holds if and only
if for each such $n$ there exists $m>n$ such that every row
of $A_{n,m}$ is a sum of nonnegative integer rows $r$ with
$rD_n$ zero or a coordinate difference.
\end{lemma}
\begin{proof}
The three conditions of Theorem~\ref{thm:order-factorization}
descend since the primitive ideals of a quotient correspond to
the primitive ideals above its kernel. Conversely the primitive
tests suffice by that theorem.

For the diagram test apply \textup{(F)} to the image of stage $n$,
testing its basis images. Compose $\alpha$ with the stage map.
Lift the positive basis images of $\beta$ at a common later stage
and go farther to witness the finitely many equalities on the
old basis. This gives the required row sums. Conversely lift a
basis of $E$ to one stage. Go far enough to witness positivity
of the tests and equality of the resulting representatives of
the $x_i$ with the fixed ones. Apply the row decomposition there.
Compose the lifted basis map with each summand row and send
its new basis vector to the corresponding stage-$m$ class.
This gives \textup{(F)}. Each individual test for fixed $n,m$
is finite, since every nonzero summand is bounded by the row
being decomposed.
\end{proof}

\begin{corollary}[Mixed primitive quotients]\label{cor:mixed-quotients}
Suppose \textup{(E)}, \textup{(A)}, \textup{(P)}, \textup{(Q)}
and \eqref{ranktest} hold. If \textup{(I)} holds within each
primitive quotient containing no nonzero compact operators, the
marked data have a Cantor realization.
\end{corollary}
\begin{proof}
Use the implication from \textup{(I)} to \textup{(B)} in each
of those quotients, then Theorems~\ref{thm:primitive-test}
and~\ref{thm:dyn-general-range}.
\end{proof}

\subsection{Finite residual ideal lattices}\label{sec:dyn-finite-lattice-range}

There is a useful simplification even before imposing finiteness.
Suppose each colour $i$ admits a least ideal $B_i$ reaching it.
Then \textup{(A)} implies \textup{(Q)}. Indeed, each $B_i$ reaches
only $i$, and the $B_i$ generate $L$ by nonempty attachment.
For any cut $C$ put
\[
 D(C)=\sum_{i\in C}B_i,\qquad J_C=D(C)\cap D(C^c).
\]
For a primitive residual ideal $P$ we have $J_C\not\subseteq P$
exactly when $S(P)$ meets both sides, by primality. By \textup{(A)}
this is equivalent to $x_C\notin P$. Thus $J_C$ is the least
residual ideal containing $x_C$ by Lemma~\ref{gen:signed-detection}.
If $x_C\in J$, the images of $D(C),D(C^c)$ in $L/J$ therefore
have zero intersection by distributivity. Their sum is $L/J$,
giving \textup{(Q)} by Riesz decomposition.

If the residual lattice is finite, so is the lattice of $L$.
Indeed an ideal is determined by its intersection with $G$ and
its boundary image. If $B,B'$ have these same data, then
$B=B\cap(B'+G)=(B\cap B')+(B\cap G)\subseteq B'$ and conversely.
Consequently the least $B_i$ exist, since quotient images preserve
finite intersections. The same existence argument works under
the descending chain condition on the residual lattice, by
stabilization of the two ideal data.

For each nonzero join-irreducible residual ideal $R_p$, let $P_p$ be
the largest residual ideal omitting $R_p$. Write
\begin{equation}\label{eq:finite-attachment-sets}
 S_p=\{i:R_p\subseteq B_i\}.
\end{equation}
For a signed class $x\in G$, its \emph{carrier} is the least residual
order ideal containing it. This ideal exists in the finite lattice.

\begin{corollary}[The three tests for a finite residual ideal lattice]
\label{thm:dyn-finite-lattice-range}
Under the hypotheses of Theorem~\ref{thm:dyn-general-range}, if the
residual ideal lattice is finite, the marked data have the asserted
realization if and only if
\begin{enumerate}[label=\textup{(\roman*)}]
\item $S_p\ne\varnothing$ and $K_{P_p}=C(S_p)$ for every $p$.
\item $I$ has no nonzero elementary ideal.
\item The finite factorization condition \textup{(F)} holds.
\end{enumerate}
In \textup{(iii)} one can equivalently require
\[
  G/(P_p+H)\ \text{torsion free for all }p,\qquad
  -b\le x_C\le b
   \quad\text{whenever }b\in G^+,\ I_b=J_C .
\]
If $I$ is nowhere scattered, \textup{(ii)} is automatic and
the inequalities can be replaced by $x_C\in\Inf(J_C)$
for every $C$.
\end{corollary}
\begin{proof}
A nonzero residual join-irreducible $R_p$ remains join-irreducible
in $L$, since ideals summing to it must be residual. It is
join-prime by distributivity. Consequently
\[
 J\subseteq P_p\quad\Longleftrightarrow\quad R_p\not\subseteq J.
\]
The ideals $P_p$ are exactly the proper meet-irreducible residual
ideals. In a finite distributive ideal lattice these are the prime
ideals. They are primitive here. Indeed, $G/P_p$ has the essential
simple ideal $(R_p+P_p)/P_p$, and a faithful irreducible representation
of the associated simple AF ideal extends faithfully and irreducibly
to the quotient algebra. Conversely a primitive ideal is prime.
The least ideal $B_i$ reaches only $i$, and $B_i\cap G\not\subseteq P_p$
holds exactly when $R_p\subseteq B_i$. Thus \textup{(i)} is \textup{(A)}.

Under this condition, $x_C\notin P_p$ exactly when $S_p$ meets both
$C$ and $C^c$. Since $x_C\in P_p$ if and only if $J_C\subseteq P_p$,
we obtain
\begin{equation}\label{fl:cut-carrier-formula}
 J_C=\sum_{p:\,S_p\text{ meets both }C\text{ and }C^c} R_p
    =\Bigl(\sum_{i\in C}B_i\Bigr)\cap
      \Bigl(\sum_{j\notin C}B_j\Bigr).
\end{equation}
Indeed the least ideal containing $x_C$ is the sum of the
join-irreducibles which it contains. We have already proved
\textup{(Q)}, so Theorem~\ref{thm:dyn-general-range} gives the
first assertion. For \textup{(B)} it suffices to test generators
of $J_C$. If $x_C\in I_b$, write $b=b_1+b_2$ with $b_1$ in
$J_C$ and $I_{b_1}=J_C$ as follows. Choose a positive generator
$a$ of $J_C$, which exists by finiteness, and write $a$ as a
sum of finitely many positive classes at most $b$. In a common
simplicial stage take their coordinatewise maximum $b_1$,
witnessing the bounds there. Then $b_1\le b$ and $b_1\le a$,
and $a$ is dominated by a multiple of $b_1$. The zero ideal uses
$b_1=0$. Thus the stated inequalities imply \textup{(B)}.
For \textup{(I)} restrict positive homomorphisms to $J_C$.
Apply Theorem~\ref{thm:order-factorization} and
Lemma~\ref{lem:index-purity}.
\end{proof}

\begin{corollary}[The direct sum and simple essential cases]
\label{thm:dyn-simple-ideal-range}
Suppose $G=\bigoplus_{j=1}^r S_j$ is a direct sum of simple
noncyclic dimension groups. Write $\delta_j$ for the corresponding
coordinates of $\delta$, and $T_j=\{i:S_j\subseteq B_i\}$.
The conditions in Corollary~\ref{thm:dyn-finite-lattice-range}
are equivalent to
\begin{equation}\label{eq:Boolean-range-conditions}
\begin{gathered}
 T_j\ne\varnothing,\qquad \ker\delta_j=C(T_j),\\
 \im\delta_j\subseteq\Inf(S_j),\qquad
 S_j/\im\delta_j\ \text{torsion free}\quad(1\leq j\leq r).
\end{gathered}
\end{equation}
For a simple essential residual ideal, $T_1=\{1,\ldots,k\}$.
\end{corollary}
\begin{proof}
This direct sum is nowhere scattered. Its primitive quotients are exactly the $S_j$. Positive maps on
each carrier in a direct sum are sums of positive maps on its
simple summands, so the carrier infinitesimality condition is
equivalent to infinitesimality in each summand.

By Lemma~\ref{lem:index-purity}, under the kernel conditions
purity on the individual summands gives purity in every residual
quotient. For a simple essential ideal, each $B_i$ meets and hence
contains it by Lemma~\ref{lem:dyn-cover-capacities}.
\end{proof}

\begin{example}[Changing partitions with orthogonal residual summands]
\label{ex:Boolean-changing-partitions}
The index patterns already allow changing quotient partitions when
the residual ideal is a direct sum. Suppose
\(G=S_1\oplus S_2\), with nonzero elements
\(a\in\operatorname{Inf}(S_1)\) and
\(b\in\operatorname{Inf}(S_2)\) generating pure cyclic subgroups.
Take three boundary colours, attachment sets
\(T_1=\{1,2\}\), \(T_2=\{2,3\}\), and the component indices
\[
 x_1=(a,0),\qquad x_2=(-a,b),\qquad x_3=(0,-b).
\]
Thus
\[
 \delta(n_1,n_2,n_3)
   =\bigl((n_1-n_2)a,(n_2-n_3)b\bigr).
\]
Writing \(K_J=\{n\in\mathbb Z^3:\delta(n)\in J\}\), one obtains
\[
 \begin{aligned}
 K_0&=\mathbb Z(1,1,1),&
 K_{S_1}&=\{n:n_2=n_3\},\\
 K_{S_2}&=\{n:n_1=n_2\},&
 K_G&=\mathbb Z^3.
 \end{aligned}
\]
The two attachment edges form a connected path.
Quotienting out one residual summand removes its edge and separates
the corresponding boundary colour. These formulas specify an index
pattern. For any admissible full marked data with this attachment
pattern, Corollary~\ref{thm:dyn-finite-lattice-range} realizes the data with
their prescribed ordered cover and native scales.
\end{example}

\begin{remark}[Correlated local index images]
The local images need not be independent. Add a third summand
\(S_3\), a pure infinitesimal generator \(c\in S_3\), and the
attachment set \(T_3=\{1,3\}\). The index pattern
\[
 \delta(n)=\bigl((n_1-n_2)a,(n_2-n_3)b,(n_1-n_3)c\bigr)
\]
has the required local kernels and pure local images, whereas its
global image is
\[
 \{(pa,qb,(p+q)c):p,q\in\mathbb Z\},
\]
a subgroup of rank two in the direct sum of the three local cyclic
images. Both this pattern and the preceding one have concrete
realizations. Use the edges of the triangle or of the path,
respectively, and two residual vertices $a_{ij},b_{ij}$ on
each edge $\{i,j\}$ with $i<j$, directed from $i$ to $j$
and back. Use one dyadic boundary strand $y_i$ at each colour
and one root edge to every first-level vertex. Order the inputs
at $a_{ij}$ and $b_{ij}$ by the words
\[
 y_i\,a_{ij}\,b_{ij}\,a_{ij}\,y_j,\qquad
 y_j\,b_{ij}\,a_{ij}\,b_{ij}\,y_i .
\]
Each residual block has matrix
$\left(\begin{smallmatrix}2&1\\1&2\end{smallmatrix}\right)$
and no edges to other residual blocks. It presents a simple
noncyclic group. The charge vector $(1,-1)$ is fixed and
infinitesimal, since the order unit $(1,1)$ of this block grows
by a factor of three. Its cyclic subgroup is pure, since summing
the coordinates gives a torsion-free quotient with precisely
this kernel in the limit. A boundary strand feeds exactly the
incident blocks. All words concatenate with the required endpoints,
heights grow and every path has arbitrarily late alternatives.
Proposition~\ref{prop:finite-certified-cover} applies.
\end{remark}

\begin{example}[A finite ideal lattice with a rank index]\label{ex:finite-rank-index}
The failure of \textup{(I)} persists for a residual ideal lattice with
only three elements. Use vertices $y_1,y_2,z,h$ at every
nonroot level, each with one root edge at the first level. In each subsequent step $y_i$
receives two edges from its own predecessor and no others. Designate
$z$ as a transition $1\to2$ and $h$ as a transition $2\to1$.
The table lists the old sources in increasing order
at the two new residual vertices.
\[
 \begin{array}{c|ccccc}
       z& y_1& z& y_2 &&\\
       h& y_2& h& z& h& y_1
 \end{array}
\]
The words have the indicated endpoints. In particular the
old charges for the first colour add up at the new $h$ to
$-1+1-1=-1$. With the usual proper orders at $y_i$
this is a compatible presentation. Every path has arbitrarily
late alternatives, including a path which stays on $z$,
since it can always move to $h$. Heights tend to infinity,
and the continuity, cut and index argument of
Proposition~\ref{prop:finite-certified-cover} applies. The boundary
multiplicities of two suffice for proper orders. For $z,h$
one boundary edge at each of their distinct endpoints suffices.
This gives an aperiodic Cantor system with two minimal
components.

In the residual diagram $h$ generates a simple dyadic ideal
and the quotient on $z$ has one continuing edge at each
level. It is elementary, with unbounded tower heights.
Every nonzero residual ideal contains the $h$ ideal, and
the quotient is simple. The first index has residual
coordinates $(1,-1)$ at all levels. Its image on the
$z$ quotient has rank one. Thus the quotient rank is a
positive homomorphism on $G$ which violates (I).

The crossed product is stably finite by
Proposition~\ref{prop:positive-cut-test} since the primitive space
of the residual ideal is finite. Directly, the residual matrix,
with rows indexed by new vertices, satisfies
\[
  \begin{pmatrix}1&0\\1&2\end{pmatrix}
        (1,-1)^{\mathsf T}=(1,-1)^{\mathsf T}.
\]
Thus every nonzero index multiple has both signs at every later
stage. Positivity in the elementary quotient alone does not give
positivity in $G$.
\end{example}

\section{Local traces and exact clopen partitions}\label{sec:radical}

For the range theorem we kept the exact projection classes
of clopen sets. For orbit equivalence we ask how far these
classes can be identified while still allowing a matching
of clopen sets to be refined. Equality of all local trace
values is a natural first choice. We determine the obstruction
to lifting partitions for this choice and find the coarsest
refinement for which every finite partition lifts. We work
first in the dimension group of an AF algebra.
Section~\ref{sec:af} translates the result into clopen sets
and invariant measures.

\subsection{The obstruction for prescribed pieces}
Let $G$ be a countable dimension group. For $x\in G^+$ put
\[
 I_x=\{g\in G:-nx\le g\le nx\text{ for some }n\in\N\}.
\]
This is a principal order ideal, with order unit $x$ when $x\ne0$.
For such an ideal $J$, define
\[
 \Inf(J)=\bigcap_{\tau\in\Hom^+(J,\R)}\ker\tau,
 \qquad \Inf(0)=0.
\]
Positive homomorphisms here are finite valued. For a nonzero ideal one can
normalize the nonzero maps at any order unit of the ideal. If $J\subseteq L$,
restriction of positive homomorphisms gives
$\Inf(J)\subseteq\Inf(L)$.

We call $I_x$ the \emph{support} of $x$. We will repeatedly use
the fact that
\[
 d\in\Inf(I_x)\quad\Longrightarrow\quad
           x+d\in G^+,\qquad I_{x+d}=I_x .
\]
Indeed, for $x\ne0$ every state of $I_x$ normalized at $x$
takes value one on $x+2d$. Thus $x+2d\ge0$ by the state
argument in Lemma~\ref{rem:cut-bound}. Now $2(x+d)\ge x$,
and $G$ is unperforated. For $x=0$ we have $d=0$.
We also use Riesz decomposition in the form that
$x\in(J_1+\cdots+J_n)^+$ can be written $x=\sum_i x_i$
with $x_i\in J_i^+$. Indeed, dominate $x$ by a sum of
positive elements of the respective ideals and decompose
under that sum.

An \emph{extended trace} on a commutative monoid is an additive
map to $[0,\infty]$ taking zero to zero.

\begin{lemma}[Equality of extended traces]\label{lem:trace-congruence}
For $x,y\in G^+$ the following are equivalent.
\begin{enumerate}[label=\textup{(\roman*)}]
\item $\lambda(x)=\lambda(y)$ for every extended trace on $G^+$.
\item $I_x=I_y=J$ and $x-y\in\Inf(J)$.
\end{enumerate}
Consequently these conditions define an additive congruence,
denoted $x\approx y$.
\end{lemma}
\begin{proof}
For an order ideal $L$, the map that is zero on $L^+$ and infinite
outside $L^+$ is additive since heredity implies that a sum belongs to
$L^+$ exactly when both summands do. Applying these maps with
$L=I_x,I_y$ proves equality of the principal ideals. The restriction to $J^+$ of any positive
homomorphism $J\to\R$ extends to $G^+$ by assigning infinity
outside $J^+$, proving the infinitesimal assertion.

Conversely, $I_x=I_y$ makes $x,y$ mutually order bounded. An
additive extended-valued map is therefore either infinite on both,
or finite throughout $J^+$. In the latter case its restriction
extends to a positive group homomorphism on $J$, which annihilates
$x-y$. Additivity of the equality relation under all $\lambda$ is
immediate.
\end{proof}

A surjective monoid map $q$ \emph{lifts finite partitions} if
every equality $q(u)=\sum_{i=1}^n a_i$ with $n\ge1$
lifts to $u=\sum_i x_i$ with $q(x_i)=a_i$. The specified parent
$u$ remains fixed. Two terms suffice by induction. We use the
same language for a congruence and its quotient map.

\begin{proposition}[Exact obstruction to partition lifting]
\label{prop:defect}
Suppose $u,v_1,\ldots,v_n\in G^+$ and $u\approx\sum_i v_i$.
Put $J=I_u=\sum_i I_{v_i}$. The class
\begin{equation}\label{eq:defect}
 \left[u-\sum_i v_i\right]\ \in\
             \Inf(J)\Big/\sum_i\Inf(I_{v_i})
\end{equation}
depends only on $u$ and the prescribed $\approx$-classes of
the pieces. It vanishes if and only if $u=\sum_i x_i$ for
some $x_i\approx v_i$. For fixed principal ideals $J_i$ with
sum $J$, every obstruction occurs if the parent may vary.
\end{proposition}
\begin{proof}
Changing the representatives changes the difference by a sum
of local infinitesimals. This proves independence and necessity.
If $u-\sum_i v_i=\sum_i d_i$ with $d_i\in\Inf(I_{v_i})$,
take $x_i=v_i+d_i$. These are positive with the required
supports, including when $v_i=0$. Finally, for positive generators
$v_i$ of $J_i$ and any $d\in\Inf(J)$ take $u=\sum_i v_i+d$.
\end{proof}

\subsection{The cover-additive infinitesimal family}
The obstruction in \eqref{eq:defect} suggests retaining just
those infinitesimals that split over every finite cover. The
pieces must themselves admit the same splitting on finer covers.

Write $\mathcal J(G)$ for the principal ideals of $G$. By a
cover of $J$ we mean a finite expression $J=\sum_i J_i$
by principal ideals. Consider families of subgroups
$D(J)\subseteq\Inf(J)$, $J\in\mathcal J(G)$, satisfying
\begin{equation}\label{eq:cover-additive}
 D(J_1+\cdots+J_n)=\sum_i D(J_i).
\end{equation}
We call such families \emph{cover-additive}. This condition
already implies inclusion compatibility, by taking $I+J=J$
when $I\subseteq J$.

\begin{theorem}[Support splitting]\label{thm:radical}
There is a largest cover-additive family $\cN$ of local
infinitesimal subgroups. It is intrinsic under ordered group
isomorphisms. It is also the stable value, attained at a countable
ordinal, of the decreasing recursion
\begin{align*}
 N_0(J)&=\Inf(J),\\
 N_{\alpha+1}(J)&=
 \bigcap_{J=\sum_iJ_i}\ \sum_iN_\alpha(J_i),\\
 N_\lambda(J)&=\bigcap_{\alpha<\lambda}N_\alpha(J)
 \qquad(\lambda\text{ a limit ordinal}).
\end{align*}
\end{theorem}
\begin{proof}
Take the pointwise sum of all cover-additive families.
It satisfies \eqref{eq:cover-additive} by interchanging the
two sums, and is intrinsic. This description does not require
countability.

For the recursion, inclusion compatibility at stage zero follows by restriction of
positive homomorphisms. If $I\subseteq J=\sum_iJ_i$, decompose a
positive generator of $I$ into positive pieces in the $J_i$ by Riesz
decomposition. The principal ideals of those pieces cover $I$ and
are contained in the corresponding $J_i$. This proves inclusion
compatibility at successors, and intersections preserve it at limits.
The one-member cover proves decrease. Each strict successor removes
a pair $(J,g)$ permanently, and there are only countably many pairs.
Hence two consecutive stages agree at some countable ordinal. At that point the successor
formula and inclusion compatibility give \eqref{eq:cover-additive}.
Every cover-additive family of local infinitesimals is contained
in every stage by induction. This identifies the fixed point.
\end{proof}

There is a partition interpretation at every stage. Write
$x\sim_\alpha y$ when $I_x=I_y=J$ and $x-y\in N_\alpha(J)$.
Then $x\sim_{\alpha+1}y$ exactly when every finite decomposition
$x=\sum_i x_i$ admits $y=\sum_i y_i$ with $x_i\sim_\alpha y_i$.
Indeed, apply the successor formula to the supports of the $x_i$
and absorb the corrections as in Proposition~\ref{prop:defect}.
Conversely the one-piece test gives equal supports. Split $x$
subordinate to any given cover of $I_x$ and sum the resulting
differences, using inclusion compatibility at stage $\alpha$.

\begin{corollary}[The finite lattice formula]\label{prop:finite}
Suppose $J$ is a finite sum of nonzero join-irreducible
principal ideals. Then already at the first successor
\begin{equation}\label{eq:finite-radical}
 \cN(J)=N_1(J)=
 \sum_{\substack{0\ne P\subseteq J,\ P\text{ principal}\\
                         P\text{ join-irreducible}}}\Inf(P).
\end{equation}
This applies to every nonzero ideal in a finite ideal lattice.
For a simple group the family is the ordinary infinitesimal
subgroup on the whole group and zero at zero.
\end{corollary}
\begin{proof}
Every finite cover of a join-irreducible $P$ contains $P$
as a member, so $N_\alpha(P)=\Inf(P)$ at every stage.
By inclusion compatibility the displayed sum lies in $\cN(J)$.
The chosen cover gives the reverse inclusion already for $N_1(J)$.
In a finite lattice every ideal is principal, being a directed
union of principal ideals, and every nonzero ideal is a finite
join of join-irreducibles.
\end{proof}

\subsection{Which congruences lift partitions?}
Call a congruence \emph{trace preserving} if every extended
trace is constant on its classes. On $G^+$ this means that it
refines $\approx$. The families considered above describe all
such congruences with exact partition lifting.

\begin{theorem}[Exact finite partition lifting]\label{thm:partitions}
For each cover-additive family $D$ as in \eqref{eq:cover-additive}
put
\[
 x\equiv_D y\quad\Longleftrightarrow\quad
 I_x=I_y=J,\quad x-y\in D(J).
\]
The assignment $D\mapsto{\equiv_D}$ is an order isomorphism,
for inclusion, onto the trace-preserving congruences on $G^+$
that lift finite partitions.

In particular, taking $D=\cN$ gives the coarsest such
congruence. Denote it by $\equiv_*$, put
$M_*(G)=G^+/\!\equiv_*$ and let $\pi_*$ be the quotient map. If $\pi_*(u)=a_1+\cdots+a_n$, there are
$x_i\in G^+$ with $u=\sum_i x_i$ and $\pi_*(x_i)=a_i$. Thus
for the algebraic preorder
\begin{equation}\label{eq:scale-interval}
                   \pi_*([0,u])=[0,\pi_*(u)] .
\end{equation}
\end{theorem}
\begin{proof}
Since $I_{x+y}=I_x+I_y$, inclusion compatibility gives
additivity of $\equiv_D$. Lemma~\ref{lem:trace-congruence}
gives trace preservation. If $u\equiv_D\sum_i v_i$, then
\[
 u-\sum_i v_i\in D(I_u)=\sum_iD(I_{v_i}).
\]
Add the corresponding local corrections to the $v_i$ as in
Proposition~\ref{prop:defect}. This lifts the partition.

Conversely let $\sim$ be a trace-preserving congruence lifting
two-piece partitions. For $u\ge0$ set
\[
 S(u)=\{d\in G:u+d\in G^+,\ u+d\sim u\}.
\]
Then $0\in S(u)\subseteq\Inf(I_u)$, and
\[
                   S(u+v)=S(u)+S(v)
\]
as sets. Indeed, add two equivalences for one inclusion. For
the other, lift the partition $u+v$ to any equivalent element.
In particular $S$ is increasing on $G^+$.

We first prove that $S(u+h)=S(u)$ whenever $h\in\Inf(I_u)$.
Since $u+h,u+2h,u+3h$ are positive, interpolation gives
\[
                         0,-h\ \le p\le\ u,u+2h .
\]
Put $q=u-p$, so $p+h\ge0$ and $q+2h\ge0$.
Write $d\in S(u)$ as $d_p+d_q$ with $d_p\in S(p)$,
$d_q\in S(q)$. Since $d_q\in\Inf(I_q)$,
\[
          2(q+h+d_q)=(q+2h)+(q+2d_q)\ge0 .
\]
Hence $q+h+d_q\ge0$, and we can apply the two equivalences
successively to obtain
\[
 u+h=q+(p+h)\sim (q+d_q)+(p+h)
      =p+(q+h+d_q)\sim u+h+d .
\]
Thus $S(u)\subseteq S(u+h)$. The supports agree, so applying
the same argument to $u+h$ and $-h$ gives equality.

For $d\in S(u)$, transitivity gives $S(u+d)=S(u)-d$.
Thus $S(u)=S(u)-d$ for every $d\in S(u)$, so $S(u)$
contains zero and is closed under differences.
It follows that $S(nu)=S(u)$ for $n\ge1$. By monotonicity
$S(u)$ depends only on $I_u$, since two generators bound each
other up to multiples. Set $D(I_u)=S(u)$. The sum formula
gives \eqref{eq:cover-additive}, and $\sim$ is precisely
$\equiv_D$. Conversely one recovers the original $D(I_u)$
from $\equiv_D$ in this way, since every translate of $u$
by $D(I_u)$ is positive. Both assignments preserve inclusion.
Apply Theorem~\ref{thm:radical} for maximality and lift the
two terms in $\pi_*(u)=a+b$ for \eqref{eq:scale-interval}.
\end{proof}

\begin{remark}\label{rem:support-not-group-quotient}
Each quotient $M_D(G)=G^+/\!\equiv_D$ is a conical refinement
monoid. Indeed, only zero maps to zero. Lift both partitions
of a common label to the same positive representative and
refine in $G^+$. The support of a label is well defined.
Cancellation of a common summand is valid if its support lies
in both remaining supports. In that case the two full sums
have the same supports as their respective remainders, so the
difference is tested in the same subgroup.

In general one cannot replace these local quotients by a single
group quotient. In $\Z\oplus_{\rm lex}\Z$, let $u=(1,0)$,
$d=(0,1)$. The ideals form a chain, so $\cN=\Inf$.
Then $\pi_*(u+d)=\pi_*(u)$ but $\pi_*(d)\ne0$.
For a group with order unit the group completion of $M_D(G)$
is $G/D(G)$. Indeed every defining difference lies in $D(G)$,
and every $d\in D(G)$ is the difference of the equivalent
positives $u+d,u$ for an order unit $u$.
\end{remark}

\subsection{Independence of the ordered cover}
The description by infinitesimals uses a dimension group.
The equivalent description by congruences lets us pass to
the projection monoid of the extension and dispense with
the choice of an ordered cover.

\begin{proposition}[Passage through a quotient]\label{prop:exact-quotient}
Every commutative monoid $M$ has a largest trace-preserving
congruence lifting finite partitions. Denote the corresponding
quotient by $M^{\rm red}$. If $\rho:P\to M$ is surjective,
lifts finite partitions and has trace-preserving fibre
congruence, it induces a canonical isomorphism
$P^{\rm red}\cong M^{\rm red}$. In particular for any ordered
cover $\rho:L^+\to M$ as in Theorem~\ref{pi:cover-input},
\[
                       M_*(L)\ \cong\ M^{\rm red}
\]
with the specified unit. This applies also to every point cut
in Lemma~\ref{lem:dyn-orbitcut-monoid}.
\end{proposition}
\begin{proof}
Take the join of all the indicated congruences. Two related
elements are linked by a finite chain of pairs from the
individual congruences. Addition preserves such chains and
traces are constant along them. Starting with a partition at
one end, lift it step by step along the chain. Each piece
therefore stays in its join class, proving the assertion.

The largest congruence on $P$ contains the fibre congruence.
Its induced relation on $M$ preserves traces by pullback.
For partition lifting, lift a decomposition through $\rho$,
transport it in $P$ and project the resulting pieces.
Conversely, the inverse image of the largest congruence on $M$
preserves traces since every extended trace on $P$ factors
through $\rho$. For lifting, first transport the projected
decomposition in $M$, then lift through $\rho$ at the specified
parent. Maximality in both directions gives the isomorphism.

For the ordered cover, the proof of Theorem~\ref{pi:cover-input}
lifts both pieces of a partition, and likewise for a point cut
by \eqref{eq:dyn-orbitcut-local-congruence} and additivity of
the support subgroups. If $s,t$ are in one fibre, the full
translate formula gives $t+n(s-t)\ge0$ for every $n\in\Z$.
In particular $s\le2t$ and $t\le2s$. Each extended trace is
either infinite on both or finite on the positive cone of their
common principal ideal. In the latter case the induced group
homomorphism must kill $s-t$, since $t+n(s-t)$ is positive
for every integer $n$. Now use Theorem~\ref{thm:partitions}.
\end{proof}

\subsection{The range of the obstruction}
The obstruction in \eqref{eq:defect} can be nonzero even when
the residual AF ideal is simple and nowhere scattered. In fact
there is no restriction on the countable abelian group that
occurs.

\begin{theorem}[Two-piece obstructions]\label{thm:partition-range}
Let $A$ be any countable abelian group. There is an aperiodic
Cantor system with two minimal components and a simple
non-elementary residual AF ideal, with a choice of one cut point
per minimal component, such that the resulting point-cut
dimension group $(L,u)$ has exactly five ideals.
Its two maximal proper ideals
$U,V$ satisfy
\[
 \Inf(L)/\bigl(\Inf(U)+\Inf(V)\bigr)\cong A .
\]
Every class occurs in \eqref{eq:defect} with the same parent
$u=[\one_X]$ and with both prescribed pieces individually
represented by clopen sets. Moreover the group completion of
$M_*(L)$ is isomorphic to $A\oplus\Z[1/2]^2$.
\end{theorem}
\begin{proof}
Choose a countable subgroup $F\subset\R$ and a surjection
$\varphi:F\to A$ with dense kernel $D$. For example, take a
free abelian group on a countably infinite rationally independent set of
reals containing $1,\sqrt2$. Map these two generators to zero
and the others onto a generating set of $A$. Put $B=\Z[1/2]$
and set
\[
 L=\{(s,t,m,a,b)\in F^2\oplus\Z\oplus B^2:
                                \varphi(s)=\varphi(t)\}.
\]
Besides zero the positive elements are given by
\[
       a,b\ge0,\qquad b=0\ \Longrightarrow\ s>0,\qquad
                       a=0\ \Longrightarrow\ t>0 .
\]
Take $u=(2,2,0,1,1)$ and $z=(0,0,1,0,0)$.

\emph{Order and ideals.}
The cone is closed under addition, proper and unperforated,
and $u$ is an order unit. For interpolation a coincident lower
and upper bound settles the assertion. Otherwise choose $a,b$
between the corresponding lower and upper coordinates.
Choose $s$ strictly above the $s$-coordinates of the lower bounds
with the chosen $b$ and strictly below those of the upper bounds
with that $b$. The interval is nonempty since every lower bound
is strictly below every upper bound. Likewise choose $t$
using the bounds with the chosen $a$. We may take both $s,t$
in $D$ by density, and $m=0$. This gives an interpolant, so
$L$ is a dimension group.

Write $J=\{a=b=0\}$, $U=\{b=0\}$ and $V=\{a=0\}$ in $L$.
By domination by multiples a nonzero positive class generates
$J,U,V$ or $L$ according as the set of nonzero boundary
coordinates is empty, the first alone, the second alone or both.
Every ideal is a directed union of principal ones, so these and
zero are all the ideals. In particular $J$ is simple, noncyclic
and essential. Write $e=(1,1,0,0,0)$ and put
\[
 v_0=(1,1,0,1,0),\qquad w=(1,1,0,0,1),\qquad u=v_0+w .
\]

\emph{The local subgroups.}
In the coordinates $(s,t,m)$ of $J$ we have
\[
\begin{aligned}
 \Inf(L)&=J, &\Inf(J)&=\Z z,\\
 \Inf(U)&=\{(0,t,m):t\in D,\ m\in\Z\},&
 \Inf(V)&=\{(s,0,m):s\in D,\ m\in\Z\}.
\end{aligned}
\]
Indeed the positive coordinates $a,b$ detect the quotient by
$J$, while $u$ dominates every integer multiple of every element
of $J$. The coordinates $s,t$ on $J$ detect the quotient by
$\Z z$, and $e$ dominates all multiples of $z$. On $U$ the
coordinates $a,s$ are positive, and $v_0$ dominates every
integer multiple of each element of their common kernel.
The argument on $V$ uses $b,t,w$.

Thus the obstruction is exactly the common value $\varphi(s)=
\varphi(t)$. The join-irreducibles are $J,U,V$, so
Corollary~\ref{prop:finite} gives
$\cN(L)=\Inf(U)+\Inf(V)$. The map
$(s,t,m,a,b)\mapsto(\varphi(s),a,b)$ induces the stated group
completion by Remark~\ref{rem:support-not-group-quotient}.

\emph{Realizing this particular cover.}
Use a stable AF ideal with ordered group $J$ and full scale
\cite{EHS,ElliottAF}, and two dyadic odometer crossed products
as quotient summands. Each has scaled group $(B,1)$ and odd group $\Z$ generated
by the implementing unitary. Prescribe the index by
$\delta(n_1,n_2)=(n_1-n_2)z$.
Map $L$ to $B^2$ by the last two coordinates. This is an
ordered quotient with kernel $J$. Form $M$ from $L^+$ by
leaving classes in $J^+$ unchanged and identifying translates
by $\Z z$ off $J^+$. This is a congruence since a nonzero
boundary coordinate persists under addition, and all such
translates are positive.

We check the hypotheses for the cover construction. The ideal
$J^+$ has full scale under $u$, and the monoid quotient by it
is $B_+^2$, since differences in $J$ are differences of positives
there. Any equality of sums in $M$ lifts to one in $L^+$.
If the common boundary is nonzero, absorb the entire discrepancy
in $\Z z$ into one term with nonzero boundary. If it is zero,
the equality already holds in $J^+$. Refinement in $L^+$ gives
refinement in $M$. The stabilizer is zero on $J^+$ and $\Z z$
elsewhere, exactly as required by
Theorem~\ref{pi:range-input}. The fibres of this cover by construction
have the form \eqref{eq:pi-cover-congruence}, including positivity
of all the translates. The interval and ideal assertions follow
by the same argument as in Theorem~\ref{pi:cover-input}.

Both colours are attached to the simple residual ideal, the
index kernel consists of the constants, and $\Z z$ is pure
in $J$ since $J/\Z z$ embeds in $F^2$. Also $\Inf(J)=\Z z$.
Thus Corollary~\ref{thm:dyn-simple-ideal-range} verifies the
range conditions. Applying Propositions~\ref{gr:cofinal}
and~\ref{prop:finite-certified-cover} to the cover just constructed
gives the prescribed point-cut group $(L,u)$.

\emph{A fixed clopen parent.}
For any $\xi\in A$ choose $0<r<1$ in $F$ with
$\varphi(r)=\xi$, using density of $D$. Put $h=(r,r,0,0,0)$
and $v=v_0-h$. We have $v,w\in[0,u]$ with supports $U,V$,
respectively, since $u-v=w+h$ and $u-w=v_0$ are positive.
Each is a clopen class by taking the specified number of levels
in each tower at a stage witnessing its interval bounds.
Now $u\approx v+w$, and $u-v-w=h$ represents $\xi$.
\end{proof}

In particular, if $\xi$ has order $n>1$, take
$p=(0,0,0,1/2,1/2)$ and $h$ as in the proof. The full-support
classes $p,p+h$ lie in $[0,u]$. Their labels in $M_*(L)$
are distinct but their $n$-fold multiples agree. Thus multiplication by $n$ can fail to be
injective even on the clopen interval. In the next section we
identify these labels intrinsically from the dynamics.

\section{Orbit invariance and the crossed-product formulation}
\label{sec:af}

To prove orbit invariance we apply the construction of
Proposition~\ref{prop:exact-quotient} to clopen functions,
using only the invariant extended traces. These traces record
the invariant open sets and the invariant Radon measures on
each of them. We shall then use the proposition directly to
compare the point cut with the crossed product.

Let $X$ be compact, metrizable and zero-dimensional. Consider
either an AF relation $R$ on $X$ or the orbit relation of a
countable group acting by homeomorphisms. Use as charts
compact-open bisections or clopen restrictions of group elements,
respectively. Let
\[
 P_X=C(X,\Z_{\ge0}),\qquad q_R:P_X\longrightarrow M_R
\]
denote the functions and their quotient by clopen matching of
labelled copies using these charts (Section~\ref{sec:cantor-application}).
Thus $M_R$ is the clopen type semigroup of this presentation.
For an AF relation $M_R=G_R^+$, where $G_R$ is its dimension
group. Indeed, every positive class is represented by level
counts, and equality is witnessed at a common stage, where
copies can be paired tower by tower. For a homeomorphism $T$,
Theorem~\ref{thm:dynamic-local-function-monoid} identifies
$M_T$ with $\V(A_T)$, including the unit.
Write $r_R:P_X\to M_R^{\rm red}$ for $q_R$ followed by
reduction, and call $r_R(\one_C)$ the label of $C$.

\begin{lemma}[Clopen partitions and local traces]\label{lem:localize}
The map $q_R$ lifts finite partitions. The fibre congruence of
$r_R$ is the largest
congruence lifting finite partitions and preserving all
\emph{invariant} extended traces on $P_X$. These are precisely
the maps
\[
 \lambda_{W,\mu}(f)=
 \begin{cases}
 \int_W f\,d\mu & \supp f\subseteq W,\\
 \infty & \text{otherwise},
 \end{cases}
\]
where $W$ is invariant and open and $\mu$ is an invariant Radon
measure on $W$, possibly zero.
\end{lemma}
\begin{proof}
If $q_R(f)=\sum_i q_R(g_i)$, pull the separate groups of copies
of the $g_i$ back through a clopen matching. Counting the copies
of each group at each point gives the required decomposition of $f$.

An extended trace on $P_X$ factors through $q_R$ precisely when
it takes equal values on the source and range indicators of
each chart, by additivity over matching pieces. These are the
invariant traces. By the finite-chain argument of
Proposition~\ref{prop:exact-quotient} there is a largest congruence
preserving these traces and lifting partitions. It contains
the fibre relation of $q_R$, hence descends to $M_R$ with
both properties. Conversely the largest such congruence on
$M_R$ pulls back with both properties since $q_R$ lifts
partitions. The restriction to invariant traces on $P_X$ is
essential, as point evaluations separate functions.

For an invariant trace take $W$ to be the union of clopens
whose indicators have finite value. Restricting charts shows
that $W$ is invariant. Compactness and monotonicity give
finiteness precisely for functions supported in $W$.
On compact-open subsets of $W$ the values are finitely additive
and determine a unique Radon measure. Indeed, on each compact-open
set extend integration of locally constant functions by uniform
density, then use a compact-open exhaustion. Chart invariance
gives measure invariance. The converse follows from the formula.
\end{proof}

\begin{theorem}[Orbit invariance and clopen realization]\label{thm:af-invariance}
The pointed monoid $M_R^{\rm red}$ is an orbit-equivalence
invariant. In particular this holds for $M_*(G_R)$ in the AF
case and for $\V(A_T)^{\rm red}$ for every homeomorphism $T$
of a compact metrizable zero-dimensional space.

A homeomorphism $h:X\to Y$ induces a pointed isomorphism
$\Phi:M_R^{\rm red}\to M_S^{\rm red}$, in the sense that
\[
                 \Phi(r_R(\one_C))=r_S(\one_{h(C)})
                    \qquad(C\in\Clop(X)),
\]
if and only if it transports the invariant open sets and, on
each of them, the invariant Radon measures bijectively.
Every pointed isomorphism is induced by such a homeomorphism.
One may prescribe corresponding finite clopen partitions at
the outset provided the labels match under the isomorphism.
\end{theorem}
\begin{proof}
The families of invariant extended traces correspond exactly
when the stated local data correspond, by
Lemma~\ref{lem:localize}. In particular the zero measure on
each $W$ records $W$ by its finite domain. Transport of the
families takes the largest congruence of that lemma onto its
counterpart. Conversely all invariant extended traces factor
through the reduced labels, and every extended trace on the
reduction pulls back to an invariant one. This proves the
assertion about a given homeomorphism.

An orbit equivalence transports invariant opens. On any such
open, partition the domain of a transported chart into countably
many Borel pieces according to the first target chart agreeing
there, using a countable cover of the target relation by charts.
Such a cover comes from the finite stages in the AF case
and from the group elements in the action case. Invariance
on the pieces gives invariance under the transported chart.
Apply this in both directions. The AF identification
follows from Theorem~\ref{thm:partitions}.

Finally $P_X\to M_R^{\rm red}$ lifts finite partitions as a
composite. A decomposition of $\one_C$ in $P_X$ is a clopen
partition of $C$, and a nonempty piece has nonzero label by
$\lambda_{\varnothing,0}$. Start with the prescribed paired
partitions, or the whole spaces. Split an atom on one side and
lift its image decomposition inside the paired atom. Alternate
sides, exhausting both countable clopen algebras. The resulting
Boolean isomorphism gives a homeomorphism inducing the prescribed
map since clopen labels generate.
\end{proof}

A homeomorphism fixing the labels need not preserve orbits. On the dyadic
odometer $Tx=x+1$ on $\varprojlim_n\Z/2^n\Z$, multiplication
by $3$ permutes residue classes at each level. Since these
are translates, it fixes all clopen labels, yet sends the orbit
$\Z$ of zero onto $3\Z$. Theorems~\ref{oe:unified-cantor}
and~\ref{oe:approximation} below give criteria for realizing
the same labels by orbit equivalences arbitrarily close to
the given homeomorphism.

\subsection{Point cuts and the crossed product}
For finitely many minimal components we can compare the cut
and the crossed product directly. In
Lemma~\ref{lem:marked-minimal} we shall use absorption to
make the comparison when the union of the minimal components
is closed.

Let $T$ be an aperiodic Cantor homeomorphism with finitely many
minimal components $Y_i$. Cut at $P=\{p_i:p_i\in Y_i\}$,
one point per component. Write $R_P,B_P$ for the cut AF relation
and algebra, $L=\Kzero(B_P)$ and $A=A_T$. For $L$ see
\cite[Proposition~4.1 and Theorem~4.4]{BNS}.

\Needspace{7\baselineskip}
\begin{lemma}\label{lem:same-local-data}
The relations $R_P$ and $R_T$ have the same invariant opens,
clopen saturations and invariant Radon measures on each
invariant open.
\end{lemma}
\begin{proof}
The towers of Lemma~\ref{lem:dyn-orbitcut-monoid} eventually
contain every step except $p_i\mapsto Tp_i$. Each affected
orbit splits into two halves dense in $Y_i$. A closed invariant
set for the cut containing one half contains both. Thus invariant
opens agree, hence also the saturations of clopens.

An invariant open meeting $Y_i$ contains it. A Radon measure
invariant for the cut is finite on this compact component and
is constant on the singletons of each infinite half-orbit.
Each such singleton has mass zero, so restoring the missing
steps preserves invariance. The reverse implication is immediate.
\end{proof}

\begin{proposition}[Transfer]\label{prop:transfer}
The inclusion $B_P\subseteq A$ induces a canonical pointed
isomorphism
\[
                M_*(L)\ \cong\ \V(A)^{\rm red}
\]
taking every clopen label to the label of the same clopen.
Thus $\mathfrak O(X,T)$ is independent of $P$ and is recovered
from $(\V(A),[1_A])$. Every finite partition of a reduced clopen label lifts to a
clopen partition of the given set, allowing empty pieces.
\end{proposition}
\begin{proof}
Apply Proposition~\ref{prop:exact-quotient} to the surjection
of Lemma~\ref{lem:dyn-orbitcut-monoid}. The map fixes diagonal
projections. Partition lifting follows from the composite
$P_X\to\V(A)\to\V(A)^{\rm red}$ as above.
\end{proof}

\subsection{Computing the local groups}
We now give a local $\Kzero$ test for equality in the quotient, allowing for
noninjective maps on $\Kzero$ between ideals.

For an AF relation $R$ and invariant open $W$ write
$q_W:C_c(W,\Z)\to I_W=\Kzero(R|_W)$ for the class map.
The principal opens $W=\sat_R(C)$, $C$ clopen, correspond to
the principal order ideals of $G_R$. Indeed, finitely many chart
images of parts of $C$ cover any compact subset of $W$, and
every positive class is a finite sum of clopen classes. For any finite
invariant-open cover $W=\bigcup_i W_i$ one has
$\ker q_W=\sum_i\ker q_{W_i}$, extending by zero.
Indeed equal positive classes are matched by charts within $W$.
Partition their compact-open sources subordinate to the cover.
Invariance keeps the ranges in the same members. Thus for
$B_\alpha(W)=q_W^{-1}(N_\alpha(I_W))$ on principal opens,
\begin{equation}\label{eq:dynamic-recursion}
 B_{\alpha+1}(W)=
 \bigcap_{W=\bigcup_i W_i}\sum_i B_\alpha(W_i)
\end{equation}
over principal covers. Lift the local summands and split the
kernel error as above. At limits take intersections.
Here $B_0(W)$ is the annihilator of the invariant Radon measures
on $W$, by the same correspondence as in Lemma~\ref{lem:localize}.

For $R=R_P$ the corresponding ideal in $A$ is
$J=A_W=C_0(W)\rtimes_T\Z$. These are precisely the ideals
generated by the entries of a single matrix projection, by
Theorem~\ref{thm:dynamic-local-function-monoid} and
Lemma~\ref{lem:same-local-data}. Start with
$N^A_0(J)=\Inf(\Kzero(J))$ and put
\begin{equation}\label{eq:a-initial}
 N^A_{\alpha+1}(J)=
 \bigcap_{J=\sum_iJ_i}\sum_i
 \operatorname{im}\bigl(N^A_\alpha(J_i)\longrightarrow\Kzero(J)\bigr)
\end{equation}
over finite covers by such ideals, with intersections at limits.
The inclusion induces a surjection $\sigma_W:I_W\to\Kzero(J)$ satisfying
\[
             \sigma_W^{-1}N^A_\alpha(J)=N_\alpha(I_W)
                         \quad\text{at every stage}.
\]

Indeed, the fibre congruence of $L^+\to\V(A)$ is
$\equiv_D$ for a cover-additive family $D\subseteq\cN$ by
Theorem~\ref{thm:partitions} and the proof of
Proposition~\ref{prop:exact-quotient}. Explicitly, for any
$a\in L^+$ with $I_a=I_W$ and quotient class $y$ in
$\V(Q_T)$, \eqref{eq:dyn-orbitcut-local-congruence} gives
$D(I_W)=\partial_T(H_{Q_T}(y))$ by comparing the full fibres.
Diagonal representatives on $W$ give $\sigma_W(I_W^+)=\Kzero(J)^+$
and $I_W^+\twoheadrightarrow\V(J)$.
Since $J$ has an approximate unit of compact-open projections,
$\Kzero(J)$ is the group completion of $\V(J)$ with its image
cone. Remark~\ref{rem:support-not-group-quotient} applied to
$I_W$ identifies $\sigma_W$ with the quotient by $D(I_W)$.
All positive real homomorphisms on $I_W$ kill this kernel
and descend positively, proving the assertion at zero. For a fixed cover the preimage of the
sum in \eqref{eq:a-initial} is, by induction and naturality,
\[
          D(I_W)+\sum_i N_\alpha(I_{W_i})
                    =\sum_i N_\alpha(I_{W_i}),
\]
since $D(I_W)=\sum_iD(I_{W_i})$. Preimages commute with
intersections, proving the assertion.

Thus \eqref{eq:a-initial} stabilizes at
$\cN_A(J)=\sigma_W(\cN(I_W))$ and
$\ker\sigma_W\subseteq\cN(I_W)$. For a projection $p$
over $A$ let $J_p$ be the ideal it generates. Write $p\equiv_A q$
if $p$ and $q$ have the same class in $\V(A)^{\rm red}$.
Lifting to $L^+$ in Proposition~\ref{prop:transfer} gives
\[
 p\equiv_A q\quad\Longleftrightarrow\quad J_p=J_q=J,\qquad
 [p]_0-[q]_0\in\cN_A(J)\subseteq\Kzero(J).
\]
This test uses only $\V(A)$. Indeed $\V(J_p)$ is the principal
order ideal generated by $[p]$, since each projection over $J_p$
is subequivalent to a finite sum of copies of $p$. Thus we recover
the covers by finite joins, and the groups and maps in
\eqref{eq:a-initial} by group completion of the monoid inclusions.

\section{Marked orbit equivalence}
\label{sec:unified-oe}

Theorem~\ref{thm:af-invariance} gives a homeomorphism realizing
a prescribed isomorphism of the reduced monoids. We now seek
one that carries orbits onto orbits. We first match individual
clopen sets along orbits and then use absorption to realize
the marking on the whole space. The local criterion in
Theorem~\ref{oe:unified-compact} allows us to treat the residual
open set while keeping a prescribed map on the boundary.
Finally we return to the original homeomorphism and ask when
it can be approximated by orbit equivalences.

A compact AF relation here means one with compact zero-dimensional
metrizable unit space. We specify its compact-open stages separately.

\subsection{Orbital matching and common AF subrelations}
\label{subsec:merged-oe-common-core}

Let $G$ be an AF dimension group. For each principal order ideal
$J$ choose a subgroup $\cN(J)\subseteq\Inf(J)$. Assume that these
subgroups are compatible under inclusion and that
\[
 \cN(J_1+\cdots+J_r)=\sum_{j=1}^r\cN(J_j)
\]
for every finite family of principal ideals. Denote by
$M_{\cN}(G)$ the quotient of $G^+$ by equality of principal
supports $I_x=I_y=J$ and difference in $\cN(J)$, and by
$\pi_{\cN}$ the quotient map. The maximal such family gives
$M_*(G)$. By Theorem~\ref{thm:partitions} each such cover-additive
family gives exact finite partition lifting. We refer to the
choice of family and its quotient map as the marking.
Thus $M_{\cN}(G)$ is the \emph{marked monoid}. We reserve
\emph{reduced monoid} for $M_*(G)$. A marked homeomorphism realizes the
given isomorphism of marked monoids on compact-open sets.
In an AF relation the positive summands of a clopen class are
realized by a clopen partition. Write $[A]=[1_A]$ for the
exact class of a compact-open set and $I_A$ for its principal
ideal, corresponding to $\sat(A)$. For a closed invariant set
$Z$, the trace of a set on $Z$ means its intersection with $Z$.
For a chart or relation the trace means its restriction to $Z$.

We call a Borel subset $K$ \emph{locally thin} for an AF relation $R$ if
for every invariant open $U$, every $R|_U$-invariant Radon measure
$\mu$, and every compact-open $E\subset U$, one has $\mu(K\cap E)=0$.
The recurrence hypothesis below is that every orbit meeting a
nonempty compact-open $C$ meets $C$ infinitely often. Equivalently,
no orbit is locally closed in the unit space. Indeed a finite
nonempty return set to a clopen gives an isolated point in the orbit
closure. Local bisections then isolate every point of that orbit
in its closure. Conversely a locally closed countable orbit is a
locally compact Baire space and has an isolated point. Compactness and the
openness of the finite-stage return witnesses give the following
uniform form. Given a compact set in $\sat(C)$ and an integer $N$,
every sufficiently late finite-stage class meeting that set has at
least $N$ points in $C$. The recurrence hypothesis holds if the AF
algebra has no nonzero elementary ideal subquotient. A locally
closed orbit is an open invariant discrete orbit in its closed
invariant orbit closure and its pair relation gives an elementary
ideal in that quotient.

For an order ideal $L$ write $M(L)$ for its labels and put
\[
 \cN_{\mathrm{loc}}(L)
   =\bigcup_{\substack{P\subseteq L\\ P\ \mathrm{principal}}}\cN(P).
\]
The union is directed by inclusion compatibility. The group completion of
$M(L)$ is naturally $L/\cN_{\mathrm{loc}}(L)$. For a principal
$P$, each $d\in\cN(P)$ is the difference of two equal-labelled
positive order units $nu+d$ and $nu$ for large $n$, where $u$ is
an order unit for $P$. These are exactly the relations needed in
the completion. The general formula follows by directed limits.

For a nonempty compact-open $C$, let $J_2(C)\subseteq I_C$ be the
ideal corresponding, in the reduction to $C$, to
\[
 V_2(C)=\{x\in C:|R[x]\cap C|\geq 2\}.
\]
We use the full-corner identification with $I_C$. Given a closed
invariant set $Z$, write $I(X\setminus Z)$ for the ideal of its
open complement and put
\[
 L_Z(C)=\bigl(I(X\setminus Z)\cap I_C\bigr)+J_2(C).
\]
In the reduction to $C$ this is the ideal of $(C\setminus Z)\cup V_2(C)$.
We say that the marking satisfies the \emph{two-return condition}
if $G(M(J_2(C)))\to G(M(I_C))$ is
injective for every nonempty clopen $C$. Its relative form at
$Z$ is injectivity for $L_Z(C)$ in place of $J_2(C)$.

\begin{lemma}[Orbital matching]
\label{oe:orbital-matcher}
Let $R$ be a compact AF relation with a family $\cN$ as above.
If compact-open sets $A,B$ have equal labels in $M_{\cN}(G_R)$,
there is a homeomorphism $a:A\to B$ with graph in $R$ satisfying
\[
 \pi_{\cN}([a(E)])=\pi_{\cN}([E])
 \qquad(E\in\Clop(A)).
\]
It agrees locally with compact-open bisections off a compact set
$K\subseteq A$. Let $Z$ be closed invariant. If
$\cN(I_C)=\cN_{\mathrm{loc}}(L_Z(C))$ for every nonempty clopen $C$,
then $K\cap Z$ and $a(K)\cap Z$ can be chosen locally thin for
$R|_Z$.
\end{lemma}
\begin{proof}
If the exact classes agree, use a compact-open bisection. Otherwise
work in the compact reduction to $A\cup B$. Both $A$ and $B$ are
full there. A finite stage meets both in every class. Choosing one
level of each kind in every tower gives full clopen sets
$C\subset A$ and $D\subset B$ with a
compact-open bisection $\theta:C\to D$. We keep all subsequent
marker bisections as restrictions of this one.

At any step suppose the retained sets are $A',B'$, with defect
$d=[A']-[B']\in\cN(I_{A'})$ and full paired markers
$C'\subset A'$, $D'\subset B'$ joined by $\theta$. Partition $C'$
into small clopen cells $C_j$ whose paired images $D_j$ are also
small. Their ideals cover $I_{A'}$. Split $d=\sum_jd_j$ with
$d_j\in\cN(I_{C_j})$. In the full reduction to $C_j$, choose a
finite stage witnessing $[C_j]\pm 2d_j\geq 0$. In a tower of
height $h$ with $d_j$-coordinate $m$ this gives $h\geq 2|m|$.
Keep $1+\max(m,0)$ levels on the $C_j$ side and
$1+\max(-m,0)$ paired levels on the $D_j$ side, including one
common level. Both counts fit, including when $h=1$ and $m=0$.

Under the hypothesis for $Z$ use the following selection instead.
Choose a principal $P\subseteq L_Z(C_j)$ with $d_j\in\cN(P)$.
Exhaust $C_j\setminus Z$ by increasing clopens. At each finite
stage select all towers of height at least two and the singleton
levels in the corresponding clopen of the exhaustion, refining
tower bases to resolve that clopen. The selected units increase to $(C_j\setminus Z)\cup V_2(C_j)$, so
at a late stage their principal support contains $P$ by compactness of a generator. Require the
stage also to witness $[C_j]\pm4d_j\geq0$, which is possible by
strict order-unit comparison with an infinitesimal. To ensure
zero defect outside the selection, fix the first such selection
whose support contains $P$. Its class dominates $\pm d_j$
up to an integer multiple. Pass to a stage witnessing both
bounds, resolving also the earlier selection. Any tower still
unselected misses that earlier set and hence has $m=0$.
Keep no levels from unselected towers. In each selected
tower keep the common marker and the extra levels just described,
including a marker at every selected zero coordinate. In every
tower meeting $Z$ the retained count is at most $h/2$. This is
immediate for an unselected tower and follows in the others from
$h\geq2$ and $4|m|\leq h$.

In either construction the kept sets have difference $d_j$ and
the same support, generated by the common markers. Take the
new marker in each retained tower to be the common level and
its $\theta$-image. Discard pairs with both sides empty. In the relative
construction this support contains $P$, so the difference belongs
to its local subgroup. The complements in $A',B'$ have equal exact
classes and are matched by a compact-open bisection. Repeat inside
all retained pairs, with both meshes tending to zero.

The union of the exact matches extends on the intersection $K$ of
the retained domain sets by $\theta$. In fact the marker sets and
the retained sets interleave, so their limiting intersections
agree, and $\theta$ identifies the two marker intersections. The
paired meshes show continuity and inverse continuity there. The
result is orbital everywhere and genuine locally on the complement
of $K$.

For the marking, fix a clopen $E\subseteq A$ and pass to a depth
at which every retained domain piece lies inside or outside $E$.
The map takes every retained piece onto its paired piece, whose
label agrees by the choice of the local defect. The rest
of $E$ is matched by finitely many restrictions of the earlier
compact-open bisections and so preserves exact classes. Add these
equalities to get the required equality in $M_{\cN}(G_R)$.

Under the hypothesis for $Z$, fix a compact-open measure test
$E$ in an invariant open of $R|_Z$. Lift $E$ to an ambient clopen.
Once the paired mesh resolves that clopen, the next retained
trace in $E$ has at most half the mass of the current one for
every invariant Radon measure on the given open. Indeed, the
levels of each contributing tower lie over a cell contained in the
lift, and their intersections with $Z$ are carried onto one
another by bisections of the restriction in the given open. At each subsequent step only cells contained in the
ambient clopen contribute to the test. This gives local thinness
of $K\cap Z$ and, by the range calculation, of $a(K)\cap Z$.
\end{proof}

\begin{proposition}[Two returns and thin matchers]
\label{prop:two-return}
\label{prop:relative-two-return}
The relative two-return condition at $Z$ is determined by the
pointed marked monoid and the complementary ideal. It is equivalent
to $\cN(I_C)=\cN_{\mathrm{loc}}(L_Z(C))$ for every nonempty clopen
$C$, and to the existence of the matchers with locally thin
trace exceptions in Lemma~\ref{oe:orbital-matcher} for all pairs
of equal-labelled clopens. For $Z=X$ this is the two-return
condition. Cancellativity of the marked monoid suffices for the
two-return condition. Recurrence of $R|_Z$ suffices for the
relative condition at $Z$.
\end{proposition}
\begin{proof}
Put $u=\pi_{\cN}([C])$. The monoid ideal generated by $u$ is
$M(I_C)$. The monoid ideal generated by the $z$ with $2z\leq u$
in the algebraic preorder is $M(J_2(C))$. In fact exact
partition lifting realizes $2z+w=u$ by disjoint clopens in
$C$ of label $z$. Since they have the same support, each orbit
of that support visits both. Conversely two distinct equivalent
points in $C$ admit disjoint clopen neighbourhoods in $C$ joined
by a compact-open bisection. Their common label is such a $z$,
and these supports cover $V_2(C)$. The possible $u$ are exactly
the nonzero labels dominated by the distinguished unit, by
exact partition lifting. The identification of support ideals in
Lemma~\ref{oe:quotient-marking} below uses only support equality
and the algebraic preorder. Thus the marking determines their
joins and meets, and hence also $M(L_Z(C))$.

On the complement of $V_2(C)$ in $C$ the reduction is the
identity relation. Evaluation at its points gives states on
$I_C$ which detect every nonzero element of the quotient by
$J_2(C)$. Thus $\cN(I_C)\subseteq J_2(C)$. By the
group-completion formula the kernel of the map for $L_Z(C)$ is
$\cN(I_C)/\cN_{\mathrm{loc}}(L_Z(C))$. This gives the claimed
localization criterion, which implies the matcher statement by
Lemma~\ref{oe:orbital-matcher}.

Conversely let $d\in\cN(I_C)$ and choose a finite stage witnessing
$[C]\pm4d\geq0$. In each tower of height $h$ with defect
coordinate $m$, keep $1+\max(m,0)$ levels for $A$ and
$1+\max(-m,0)$ for $B$. The counts fit, both clopens are full
in $C$, and $[A]-[B]=d$. Apply a matcher $a$ of the stipulated
kind. If an orbit in $Z$ meets $C$ only at $x\in A$, counting
measure on that orbit is invariant and Radon on the saturation
of $C\cap Z$ in $R|_Z$. Indeed, chart neighbourhoods there can
be transported into $C\cap Z$, where the orbit has only one
point. Hence $x$ is outside the compact domain exception $K$.
Take a clopen collar $E$ of $K$ inside
$A\cap((C\setminus Z)\cup V_2(C))$. On $A\setminus E$ the
matcher is a finite union of restrictions of genuine charts.
It follows that $d=[E]-[a(E)]$, and the marking puts this element
in $\cN(I_E)\subseteq\cN_{\mathrm{loc}}(L_Z(C))$.

For a cancellative monoid the group completion of any submonoid
injects into the group completion of the monoid. If $R|_Z$ is
recurrent then $C\cap Z\subseteq V_2(C)$, so $L_Z(C)=I_C$.
\end{proof}

\begin{lemma}[Marked common AF relation with locally thin omissions]
\label{lem:general-oe-common-core}
Let $R_i$ be compact AF relations on $X_i$, for $i=1,2$.
Equip $G_i=\Kzero(R_i)$ with families $\cN_i$ as above and let
$\pi_i=\pi_{\cN_i}$. Let $\alpha:M_{\cN_1}(G_1)\to M_{\cN_2}(G_2)$
be a monoid isomorphism taking the unit label to the unit label.
Let $Z_i\subseteq X_i$ be closed invariant sets with corresponding
complementary ideals. Suppose on each side that equal-labelled
clopens admit the matchers of Lemma~\ref{oe:orbital-matcher} with
exceptions locally thin on $Z_i$. There are open AF subrelations
$F_i\subseteq R_i$ and a homeomorphism $h:X_1\to X_2$ inducing an
isomorphism $F_1\to F_2$, carrying $Z_1$ to $Z_2$, and satisfying
\[
 \pi_2([h(A)])=\alpha(\pi_1([A]))\qquad(A\in\Clop(X_1)).
\]
For every $x\in Z_i$ the $F_i|_{Z_i}$-orbit and the $R_i|_{Z_i}$-orbit
have the same closure. For every compact-open finite stage $T\subseteq
R_i$, the source and range of $(T\setminus F_i)|_{Z_i}$ are compact
locally thin sets for $F_i|_{Z_i}$. On each common invariant open of
the trace the two restrictions have the same invariant Radon measures.
\end{lemma}
\begin{proof}
A finite tower system consists of a compact-open finite
subrelation, a clopen tower partition of its unit space, and
genuine bisections from each base to the levels of its tower. We
keep paired systems on the two sides. The pairing identifies
their tower shapes and the labels of corresponding levels.
In a refinement, a fragment of an old tower consists of all of
its levels over the same clopen subset of its base.
It is compatible with refinement and with all earlier charts.
At every step the paired partitions refine the preceding ones,
and every previously installed chart is the union of its
restrictions to the new levels. We may also use the support
correspondence in Lemma~\ref{oe:quotient-marking}, whose proof
uses only the marking and the algebraic preorder. We require the partitions to
resolve an increasing enumeration of both clopen algebras and to
have mesh tending to zero on both sides.
Start with the trivial towers. We describe a refinement on the
requested side, say side 1.

Choose a genuine finite stage $T$ in $R_1$ containing the current
finite system and the desired stage of $R_1$. Refine its tower
partition by any finite list of clopen tests. Refine its bases
further so that, in each raw $T$ tower, the old subrelation is a
fixed disjoint union of whole old tower fragments. Such refinement
is possible since the old charts are compact open in $T$. The
cuts of the old towers on side 1 lift to matching clopen cuts on
side 2 by exact partition lifting for $\cN_2$, first on each old
base and then by its old genuine charts. Thus the individual old
fragments in each raw tower are already paired.

Fix one raw tower and index its old fragments by $j=0,\ldots,r$.
Let $A_j$ be the base levels of those fragments on the requested
side, and $B_j$ the corresponding base levels on the other side.
The raw tower identifies the $A_j$ by genuine maps
$t_j:A_0\to A_j$, with $t_0$ the identity. In particular the $B_j$
have equal labels. Choose marked orbital matches
$f_j:B_0\to B_j$ as in the hypothesis, with $f_0$ the identity.
Let $K\subseteq B_0$ be the compact union of their exceptional
domain sets and put $H=K\cap Z_2$. The set $H$ is locally thin for
$R_2|_{Z_2}$ and for $R_2$, since an invariant Radon measure on an
ambient invariant open restricts to one on its closed trace.

Suppose first that $H\ne\varnothing$. Each orbit of $R_2|_{B_0}$
through $H$ meets $B_0\setminus K$. Otherwise its closure would be
a nonempty compact invariant subset of $H$ in that reduction.
Normalized counting measures on successive finite-stage classes
have a weak$^*$ cluster point supported on that closure, invariant
because every fixed finite-stage bisection eventually preserves
the counting measures. This would
contradict local thinness, since measures on the compact reduction
extend to its saturation by return charts. By compactness, finitely
many charts give a clopen $D\subseteq B_0\setminus K$ whose
saturation contains $H$.

Fix a positive integer $L$. Take a compact-open collar $W$ of $H$
in $(B_0\cap\sat(D))\setminus D$. For the normalized states of
$I_D$ at $[D]$ the values of $[W]$ can be made uniformly small.
Indeed, decreasing clopen collars of $H$ have state values tending
to zero by local thinness, and the state space is compact.
The classes $[f_j(W)]$ have the same state values as $[W]$ by the
marking and inclusion of $\cN_2(I_W)$ in $\Inf(I_D)$. Thus $W$
can be taken so that
\[
 [D]-L\sum_{j=0}^r[f_j(W)]
\]
is a positive order unit of $I_D$ by strict order-unit comparison.
Realize this positive partition inside $D$. It gives disjoint
clopens $C_{j,\ell}\subseteq D$, for $0\leq j\leq r$ and
$1\leq\ell\leq L$, with $[C_{j,\ell}]=[f_j(W)]$, and a
remainder $D'$ full in $I_D$. Take a clopen collar $Q$ of
$K\setminus W$ disjoint from $Z_2\cup D\cup W$.

Transfer the cuts $W$, $C_{j,\ell}$, $D'$, $Q$, and the remaining
clopen piece of $B_0$ to $A_0$ by partition lifting for the given marking.
Denote the transferred bad cut by $W'$. Each transferred reserve
has the same label as $W'$. Replace their exact classes
by $[W']$ and add the sum of the old reserve classes minus the
new ones to the exact class of the transferred $D'$. Each
difference belongs to $\cN_1(I_{W'})$. Since $W\subseteq\sat(D)$
and $D'$ is full in $I_D$, the support of the transferred $D'$
contains $I_{W'}$. Its corrected class stays a positive order
unit with the same label. Realize this corrected partition in
the union of the transferred reserves and transferred $D'$,
leaving the other pieces in place. The cut $Q$ and its mate miss
the respective traces, since missing the trace means that the
label lies in the complementary ideal.

Propagate the cuts through $t_j$ on side 1 and $f_j$ on side 2,
then through the old genuine charts within each fragment. The
propagated cuts are paired with the same labels. Over $Q$ and its
mate keep the old fragments. Over each cut outside $W\cup Q$
install the full raw tower on both sides using the genuine
restrictions of the displayed maps. For each bad
fragment $j$ join its base to the bases of its own $L$ reserve
towers. On side 2 the bases are $f_j(W)$ and $C_{j,\ell}$, which
have equal exact classes. On side 1 the bases are $t_j(W')$ and
the corrected reserve cuts, also of equal exact class. Hence all
these new links are genuine. The joins are finite towers. Each
reserve tower is used for only one bad fragment, so the old
systems are retained exactly and all the new charts have the
same finite pattern on the two sides.
If $H=\varnothing$, take a clopen collar $Q$ of $K$ missing $Z_2$.
Keep the fragments over $Q$ and its mate and install the full raw
tower on every other cut.

There are two properties of this refinement on the requested trace.
First, each point
in a bad fragment can reach a level in every atom of its original
raw tower through one of its attached full reserve towers. Every
point in a good fragment already has this property, and every
arrow of the raw tower whose source is in a good fragment is
installed. Second, let $E$ be a compact-open test on the requested
trace and include a clopen lift in the raw tower partition.
Let $B_E$ be the union of the bad pieces intersected with $E$.
For each $1\leq\ell\leq L$, send every level of a bad fragment
to its corresponding raw-level position in that fragment's own
$\ell$th full reserve tower. These maps are finite unions of
genuine charts of the new finite system. Their ranges, for all
fragments and all $\ell$, are pairwise disjoint. Every reserve
tower is used once, and distinct levels of a fragment use distinct
positions in it. The charts restrict to the trace by invariance.
All trace ranges lie in $E$, because the raw level partition resolves
its clopen lift. Thus every invariant Radon measure on the trace
for an extension of the new finite system, on an invariant open
containing $E$, satisfies
\[
 L\mu(B_E)\leq\mu(E).
\]
The estimate persists under all further base subdivisions and
uses no prior equality of the eventual invariant measure cones.

Alternate the requested side. Retain all earlier clopen tests and
request each finite stage on each side with arbitrarily small
error bounds. More precisely, enumerate the triples consisting
of a side, a stage of a fixed cofinal sequence, and a clopen test, and request
each triple with tolerances tending to zero. Choose $L$ with
$1/L$ below the requested tolerance before choosing the collars
and reserve cuts. The increasing paired finite systems give $F_i$,
and the exhausting paired partitions give $h$. Their genuine
charts give an isomorphism of the open AF subrelations, and
the paired labels give the displayed marking on all clopens.

The paired labels also imply $h(Z_1)=Z_2$, since they identify
the clopens in the complementary invariant opens. For closure
equality on the trace, let an $R_i|_{Z_i}$-orbit from $x$ meet a
clopen $A$ there. Request a stage containing a witnessing arrow
and include a clopen lift of $A$ among the tests. The reachability
property gives a point of the resulting $F_i|_{Z_i}$-orbit of $x$
in $A$. Hence the closures and the invariant opens of the two
relations on the trace agree.

For local thinness fix a finite stage $T_0$ in $R_i$, an invariant
open $U$ in the trace, a compact-open test $E\subseteq U$, and an
$F_i|_{Z_i}$-invariant Radon measure on $U$. Request $T_0$ with
the test $E$ and error tending to zero. At each such refinement
the sources of omitted arrows in $E$ belong to bad pieces of raw
levels. Their total measure is bounded by $\mu(E)/L$, which tends
to zero. Apply the same reasoning to $T_0^{-1}$ for the range.
The omitted trace arrows form a closed subset of the compact
stage $T_0$ because $Z_i$ is closed and $F_i$ is open.
Finally an invariant Radon measure for $F_i|_{Z_i}$ is invariant
under each compact-open bisection of $R_i|_{Z_i}$. The part in
$F_i|_{Z_i}$ is a countable union of Borel restrictions of
genuine charts, and the remaining endpoints are locally null.
The reverse implication is immediate.
\end{proof}

\subsection{Marked absorption for compact AF relations}
\label{subsec:general-marked-absorption}

The absorption theorems in \cite{Matui,Melleray} assume minimality
of the ambient relation. We prove below the local,
support-preserving version needed here. The finite constructions
use invariant Radon measures on principal invariant opens and keep
the exact AF classes of clopen sets. We follow their strategy of constructing copies of a thin
relation and shifting them by one place. The relative homogeneity and
replica lemmas below give the local assertion, including the case
where the ambient relation has locally closed orbits.

For an AF relation $F$ on a compact zero-dimensional metrizable
space $Z$, local thinness can equivalently be tested with invariant
probabilities on clopen reductions. Indeed, partition $\sat_F(C)$
into $C$ and countably many compact-open pieces, each admitting a
compact-open chart into $C$. Transport an invariant probability
on $C$ back to each piece and take the sum. This measure is Radon,
since a compact subset meets only finitely many pieces. On the
intersection of one piece with the inverse image of another,
conjugating an $F$-chart by the chosen return charts gives a
chart of $F|_C$. Thus the sum is invariant. Conversely the
restriction of a local invariant Radon measure to a compact clopen
test in its domain is finite and can be normalized if nonzero.

A map between subsets of $Z$ preserves
pointwise supports if $z$ and its image belong to exactly the same
$F$-invariant open sets. It suffices to test the saturations of
clopens in a countable basis. The notation $[A]_F$ means
$[1_A]\in\Kzero(F)$ for a clopen $A$.

\begin{lemma}[Relative exact homogeneity]
\label{lem:general-oe-relative-homogeneity}
Let $F$ be a compact AF relation and let $K,L$ be locally thin closed
sets for which the induced restrictions are \'etale. Suppose that
$b:K\to L$ is a homeomorphism that preserves pointwise supports and
induces an isomorphism of the restricted \'etale relations. Then
$b$ extends to an \'etale automorphism $b_0$ of $F$ such that
$[b_0(A)]_F=[A]_F$ for every clopen $A$.
\end{lemma}

\begin{proof}
We first give the two finite operations used in the relative
back-and-forth. If $P$ and $P'$ have the same exact class, let
$P=\bigsqcup_i C_i$ be a clopen partition and suppose that
$P'\cap L=\bigsqcup_i L_i$ is a partition by relatively clopen sets
with $L_i\subseteq\sat_F(C_i)$. Choose pairwise disjoint clopen
collars $V_i^0\subseteq P'\cap\sat_F(C_i)$ whose traces on $L$
are $L_i$. Empty traces may use empty collars. In the compact
reduction on $C_i\cup V_i^0$, the clopen $C_i$ is full. Invariant
probabilities on this reduction therefore give $C_i$ a uniformly
positive measure. Indeed, a finite AF stage in the reduction meets
$C_i$ in every class by compactness. Local thinness and compactness
of the invariant probability space give smaller collars $V_i$ of
$L_i$ with uniformly smaller measures than $C_i$. To see the
uniform convergence, take decreasing clopen collars with intersection
$L_i$ and apply Dini's theorem to their evaluations on probabilities.
It follows that $[V_i]_F\leq [C_i]_F$. Equivalently, this comparison
can be checked on late finite classes in the compact reduction. If
negative count differences occurred arbitrarily late, the uniform
probabilities on such classes would have an invariant weak$^*$
limit with a nonpositive difference, contrary to strict comparison
on invariant probabilities. The positive classes
$[C_i]_F-[V_i]_F$ sum to the class of $P'\setminus\bigcup_iV_i$.
At a common finite stage these are nonnegative vectors whose sum is
the level count of that complement. Splitting its levels accordingly
and adjoining the collars gives a partition of $P'$ with exact
classes $[C_i]_F$ and prescribed traces $L_i$.

The second operation extends an exact chart with prescribed trace.
Suppose $D,E$ have equal exact classes, and a compact-open bisection
of $F|_L$ maps $D\cap L$ onto $E\cap L$. Lift it to finitely many
ambient compact-open bisections and restrict their domains to
pairwise disjoint clopen neighbourhoods of a clopen partition of
$D\cap L$. The ranges can be made disjoint by first taking disjoint
collars of the corresponding range traces and restricting the source
neighbourhoods further. This gives a single compact-open bisection
between collars in $D$ and $E$ extending the given trace map. Their
complements have equal exact classes by subtraction. At a finite
stage their counts agree, and matching levels completes the chart.
If a trace condition is absent, equal counts give the entire chart.

Here a finite tower system consists of a finite compact-open
subrelation and finitely many clopen towers with chart maps whose
restrictions give the matrix units of that subrelation. We use
systems compatible with the marked set, meaning that a chart between
two levels with nonempty trace maps one trace onto the other.
There are cofinal compatible systems for an \'etale closed
restriction. In a finite tower, pull the marked traces of its
levels back to the base, obtaining closed sets $K_i$. The set
$K_i\cap K_j$ is relatively open in $K_i$ by \'etaleness. The
membership profile in all the $K_i$ is consequently locally
constant on $\bigcup_iK_i$. Its finite relatively clopen partition
extends to a clopen partition of the base. This gives compatibility
and can be combined with arbitrary finite clopen refinements.
When a new stage contains an earlier compact-open subrelation, one
may refine bases also so that every earlier level and chart is
represented in the new tower coordinates. These requirements are
clopen conditions on the finitely many level positions. Record
the old charts before separating the marked profiles. Each
resulting tower is then a union of whole old fragments, and
the old charts on a fragment agree with the new tower maps.

Start with the trivial finite systems on the two copies of $Z$.
At a given step, the paired levels have equal exact classes and the
paired charts agree with $b$ on their traces when both traces are
nonempty. Enlarge the source system to a compatible finite system.
In one representative level $P$ of each old source tower, apply
the first operation with $L_i=b(C_i\cap K)$ in the corresponding
level $P'$. The support condition on $b$ gives
$L_i\subseteq\sat_F(C_i)$. Propagate the resulting refinement
through the old paired charts. Choose $P$ with nonempty trace if
there is one in its tower. Compatibility of the old charts gives
the prescribed traces after propagation to any level with nonempty
trace, and levels with empty trace remain disjoint from the marked
set. The paired refined levels still have equal exact classes.

In each new source tower, the old charts partition the refined
levels into blocks. Select a representative level in each block,
using one with nonempty trace if possible. Select a reference block
with nonempty trace if any block has one. Join the paired target
reference level to each other paired representative level by the
second operation. When both traces are nonempty the prescribed
transport is the restriction of the source chart conjugated by
$b$. It is a compact-open bisection of $F|_L$ by the hypothesis on
$b$. The old charts within blocks and the new reference charts
determine the matrix units of the enlarged target tower. This
extends the old charts and their trace correspondences. Alternating
sides produces compatible Boolean bijections whose clopen domains
and ranges exhaust both clopen algebras and whose charts exhaust
both AF relations. The resulting homeomorphism extends $b$,
conjugates the \'etale relations, and preserves the exact class of
every clopen set.
\end{proof}

Call an orbit recurrent if it has infinitely many visits to every
clopen it meets. If an orbit $O$ has a finite nonempty set of visits
to a clopen, isolate one visit from the others and use local
bisections to see that each point of $O$ is isolated in its closure.
Thus $O$ is closed and discrete in the invariant open set
$Z\setminus(\overline O\setminus O)$. Its counting measure is
invariant and Radon there. It follows that every point of a
locally thin subset of $Z$ has a recurrent orbit.

\Needspace{8\baselineskip}
\begin{lemma}[A replica with unchanged supports]
\label{lem:general-oe-replica}
Let $F$ be a compact AF relation on $Z$. Let $\Delta\subseteq
\Sigma$ be AF relations on a compact zero-dimensional metrizable
space $Y$, with $\Delta$ open in $\Sigma$. Suppose $a:Y\to Z$ is
continuous, every orbit through $a(Y)$ is recurrent, and $a(y)$ and
$a(y')$ have the same pointwise supports whenever
$y\mathrel{\Sigma}y'$. There are a closed embedding $e:Y\to Z$
and an open AF subrelation $F'\subseteq F$ with the following
properties.
\begin{enumerate}
\item $F'$ and $F$ have the same invariant open sets, and $e(y)$
has the pointwise supports of $a(y)$.
\item The replica $e(Y)$ is locally thin for $F$ and $F'$. Its
induced \'etale restrictions are $e\Sigma e^{-1}$ and
$e\Delta e^{-1}$, respectively.
\item $F=F'\vee e\Sigma e^{-1}$ as equivalence relations.
\end{enumerate}
\end{lemma}

\begin{proof}
The assertion for empty $Y$ holds with $F'=F$. Use increasing
finite tower stages for $F$ and $\Sigma$, with level partitions
generating the clopen algebras. Choose compact-open exhaustions of
$\Delta$ and $\Sigma$ and pass to stages of the latter containing
the corresponding stages of the former. This is possible because
$\Delta\hookrightarrow\Sigma$ is an open embedding and compact
subsets of an AF relation lie in some finite stage. Thus we have
nested pairs of finite stages $\Delta_n\subseteq\Sigma_n$ exhausting
the two relations. Refine the clopen tower bases so that the
$\Delta_n$-block pattern is constant. All subsequent packet cuts
are cuts of an entire finite template tower over its base and
preserve its charts. Before each new step, refine the template
bases to record the previous level partition and all previous
charts, including the packet cuts already made. These are
finitely many clopen conditions. Impose the analogous requirement
on the raw towers of $F$. At step $n$ require the new raw stage
to contain the $n$th stage of a fixed exhaustion of $F$.

Write $W_1,W_2,\ldots$ for the saturations of a countable clopen
basis of $Z$. For every $\ell$ fix decreasing clopen collars of
$Z\setminus W_\ell$ with that intersection, and choose increasing
clopen subsets of $a^{-1}(W_\ell)$ exhausting this preimage. At
stage $n$ we require the image marker of each template point in
the $n$th positive subset for $\ell\leq n$ to lie in $W_\ell$.
For a template point in $a^{-1}(Z\setminus W_\ell)$ we require
its marker to lie in the $n$th collar of $Z\setminus W_\ell$,
again for $\ell\le n$.

Here and below a fragment of an old raw tower in a new raw tower
is a full copy of the old tower's levels, with its chart maps, in
the coordinates of the new tower. At every stage each template
level is represented by one selected raw level, called its marker.
Distinct template towers use distinct raw towers. The markers of
one template tower form part of a single raw tower, with its
charts. The saturation of each marker contains the images under
$a$ of the corresponding template level. Markers refine the
previous ones and the partitions have mesh tending to zero. We
arrange that a fragment selected at the next stage has all its
old marker positions selected, and that on those positions the
old template charts are the old raw chart maps. We start with
trivial towers and one marker.

Here is the finite construction. Fix a tower at the next template
stage and a point $y$ in its base. Its finitely many level points
have anchor images under $a$ with identical supports. Each
old template suborbit in this tower is a full copy of a single
old template tower, since the next stages refine the old charts.
Assign one raw old fragment to it. The corresponding old raw
marker levels are in one old raw tower. Pull back all the new
marker requirements for this suborbit to its raw old base using
the old chart maps. The resulting open subset of the base is
visited by the $F$-orbit of $a(y)$. In fact that orbit meets the
old marker by the saturation hypothesis. For positive tests the
entire orbit is in the required invariant open, and for a negative
test imposed at $y$ the entire orbit is in the closed invariant
complement and hence in its collar. The orbit of $a(y)$ is
recurrent, so it visits this open subset infinitely often.

Choose distinct such visits for the old template suborbits.
Different visits to a given old base are in different old
classes, so they provide disjoint fragments. For each used
old raw tower $v$, write $s_v$ for its number of
old marker levels, and choose, in addition, at least $L_n s_v$
other visits to its base for each selected fragment of type $v$,
where $L_n$ is any fixed sequence of positive integers tending to
infinity. All choices can be made in the single $F$-orbit of
$a(y)$. A sufficiently late finite raw stage contains $a(y)$,
all these visits, and their old tower fragments in one class. Cut its tower base
near that class so all the selected level positions satisfy the
required open constraints. The construction now works on a clopen
packet about $y$ in the template base. To obtain that packet,
require the anchors of its level points to belong to the saturation
of the chosen raw base. For each positive or negative test not
imposed at $y$ also keep the corresponding level points outside
its closed set of test points. These are open conditions holding
at $y$. Tests imposed at $y$ remain valid on the packet since their
chosen raw levels are already in the required open sets. Compactness
of the template base and clopen refinement produce finitely many
packets, each with one provisional raw assignment.

Pass to a common late raw stage containing all the provisional
stages. Refine its bases so that each provisional assignment appears
as a whole fragment wherever it occurs, preserving its level
constraints and reserve counts. For each packet the saturations of
these finitely many raw base pieces cover the saturation of its
provisional raw base. The inverse images of the saturations under
the anchor on the packet base therefore give an open cover. Split
the packet into finitely many clopen pieces subordinate to this
cover. All other points of a packet tower have the same supports
as its base points, so the marker saturation condition holds for
all its levels. If a raw base $D$ is used by $p$ packets, let $H$
be the compact union of the anchor images of their packet bases.
Then $H\subseteq\sat_F(D)$, and every orbit through $H$ visits $D$
at least $p$ times. The finite-stage witnesses to these visits are
open conditions on $H$, so one late finite stage has $p$ visits to
$D$ in each class meeting $H$. Refine its tower bases to resolve
$D$. In each tower with at least $p$ positions in $D$, assign
distinct positions to disjoint clopens $D_1,\ldots,D_p\subseteq D$.
The saturation of each $D_i$ contains $H$. Give the $i$th packet the
piece $D_i$ and pull the split through the assigned raw tower.
The auxiliary late stage is used only to cut $D$. The tower
whose base is being cut remains at the chosen common raw stage.
Leave the leftover part of $D$ unmarked. Each resulting marker
still has all its required anchor images in its saturation, and
its tower keeps its level positions and reserve counts. Refine
for the raw mesh before choosing the provisional
assignments, so their carried-forward levels also have the desired
mesh. This completes the finite replica construction.

The nested markers give the embedding $e$. The positive and
negative tests imply $e(y)\in W_\ell$ if and only if
$a(y)\in W_\ell$. For the negative implication the collars shrink
to the closed complement, and for a positive test the image lies
in a clopen marker already contained in $W_\ell$. Every template
point has exactly one nested sequence of markers, and different
points are separated by a finite template level. The construction
also matches the restriction of each raw finite stage on $e(Y)$
with its template stage. Indeed the image is the intersection
of the successive unions of marker levels. A point in all the
unions determines nested template levels, which have a unique
common point by compactness and the mesh condition. The only
markers in a raw tower belong
to a single template tower packet. Their chart maps on the replica
are precisely the template chart maps, since at each later stage
an old template suborbit is assigned one whole raw fragment with
all its marked positions. This establishes the $\Sigma$ assertion,
including the topology by the compact-open exhaustions.

We now split the raw towers to obtain $F'$, keeping the original
raw chart maps. At stage $n$, partition each marked raw tower
into smaller towers meeting its markers so that on the marker
levels the pattern is $\Delta_n$. Leave unmarked towers intact.
Inductively, in a marked new raw tower $w$, each selected fragment
of an old raw tower $v$ consists of its entire old smaller towers,
each of which contains a marker. Assign these smaller fragments to
the new $\Delta_n$ classes determined by their markers. This is
well defined by $\Delta_{n-1}\subseteq\Delta_n$ and the prescribed
old template charts. More explicitly, two marker positions
in one old smaller fragment represent points in one
$\Delta_{n-1}$-class. Thus no such fragment is split by the new
assignment. If $D(v,w)$ is the number of selected
fragments of type $v$ and $E(v,w)$ is the total number, the choice
of reserves gives
\[
  (1+L_n s_v)D(v,w)\leq E(v,w).
\]
Attach $L_n$ unused full raw fragments of type $v$ to the
smaller tower of each marker position coming from a selected
$v$-fragment, using disjoint reserves. Distribute all other unused
full fragments among the smaller towers arbitrarily. Leave any
unmarked new raw tower intact. The charts of the smaller towers
are the restrictions of the raw prefix chart maps. Every old
smaller fragment remains intact, and on unselected raw fragments
the entire old raw tower remains intact. Consequently the smaller
relations increase as compact-open subrelations of $F$. Their
union is $F'$. Their restriction to the replica agrees with the
$\Delta_n$ charts by construction and the same nested-marker
argument as for $\Sigma$.

Each smaller new tower contains a full fragment of every old raw
type of which it contains a partial fragment. If $z$ has an
$F$-orbit visit to a clopen $U$, pass to an old raw stage whose
class of $z$ meets $U$ and whose level partition resolves $U$.
The smaller tower of $z$ at the next stage has a full fragment of
that old raw type, so it meets $U$. Thus $F$ and $F'$ have the
same clopen saturations and the same invariant open sets.

To prove local thinness, let $C$ be a clopen reduction and take
$C$ to be a union of old raw levels at all sufficiently late
stages. In every smaller new tower, each new marker in $C$ has
$L_n$ disjoint full reserve fragments of its old raw type in the
same tower. Each such reserve contains the copy of the old level in $C$.
These positions are distinct for all markers since the reserves
are disjoint and are never selected fragments. The number
of marker levels in $C$ is therefore at most $1/L_n$ times the
number of levels in $C$. The same bound holds in each raw new
tower by summing over the smaller towers. Since the finite tower
charts restrict to bisections on the levels in $C$, an invariant
probability on either clopen reduction gives the union of the
stage-$n$ markers in $C$ measure at most $1/L_n$. The replica
lies in every such union.

Finally, let two points be related at an old raw stage. If a
later common tail fragment is unselected, its entire raw old
fragment lies in one smaller tower and the points are $F'$-related.
If all later fragments are selected, the old raw tower is marked.
Replace each point's old prefix by a marker prefix in its own
smaller tower, keeping the common raw tail. Each selected fragment
continues all the old marker positions, so both new points are
in the replica. They are $F'$-related to the corresponding original
points, and they are related to each other in the raw relation
restricted to the replica. This proves the factorization.
\end{proof}

\begin{theorem}[Marked compact absorption]
\label{thm:general-oe-marked-absorption}
Let $F$ be a compact AF relation and let $K$ be locally thin and
closed, with $F|_K$ \'etale, and let $Q$ be an AF \'etale
equivalence relation on $K$ containing $F|_K$ as an open subrelation. Assume that every $Q$
arrow preserves pointwise $F$-supports. There is a homeomorphism
$h$ of the unit space such that
\[
 (h\times h)(F\vee Q)=F,
 \qquad [h(A)]_F=[A]_F\quad(A\text{ clopen}).
\]
\end{theorem}

\begin{proof}
The assertion for empty $K$ holds with $h=\id$.
The replication and shift follow the absorption strategy of
\cite{Matui,Melleray}. Let
$Y=K\times(\mathbb N\cup\{\infty\})$, with the one-point
compactification topology on the second factor and $0\in\mathbb N$.
Put $\Delta=F|_K$ on each finite layer and the diagonal on the
limit layer. Put $\Sigma=Q$ on layers $n\geq1$, $\Sigma=\Delta$
on layer $0$, and the diagonal on the limit layer. There are no
arrows between layers. Give each relation the increasing-union
topology of the compact-open stages using finite stages on finitely many isolated layers and
the diagonal elsewhere. In particular, a neighbourhood of a
unit on the limit layer can be taken entirely in the diagonal.
The inclusion is open. Set $a(k,n)=k$.
Every orbit through $K$ is recurrent by local thinness, and the
support condition in Lemma~\ref{lem:general-oe-replica} follows
from the one on $Q$.
Write $e$ and $F'$ for its embedding and subrelation and put
$K_0=e(K\times\{0\})$. On $K_0$ the restriction of $F$ is the
copy of $F|_K$, and $k\mapsto e(k,0)$ preserves supports. Since
$K$ and $K_0$ are locally thin, Lemma~\ref{lem:general-oe-relative-homogeneity}
extends this map to an exact-label-preserving automorphism of $F$.
It takes $F\vee Q$ to $F\vee Q_0$, where $Q_0$ is the transported
copy of $Q$ on $K_0$.

Let $Y'=Y\setminus(K\times\{0\})$ and let $\Sigma^+$ replace the
layer-$0$ relation of $\Sigma$ by $Q$. The shift $(k,n)\mapsto
(k,n+1)$, fixing $(k,\infty)$, is a homeomorphism $Y\to Y'$.
It carries $\Delta$ isomorphically onto $\Delta|_{Y'}$ and
$\Sigma^+$ isomorphically onto $\Sigma|_{Y'}$. In the replica it
preserves pointwise supports for $F'$ because $F'$ has the same
invariant opens as $F$. Both closed replicas are locally thin for
$F'$. Apply Lemma~\ref{lem:general-oe-relative-homogeneity} to
extend the shift to an exact-label-preserving automorphism of
$F'$. As $F'\subseteq F$ is open, this automorphism also preserves
the exact $F$-labels of clopens, by the inclusion map on dimension
groups. The factorization in Lemma~\ref{lem:general-oe-replica}
gives
\[
 F\vee Q_0=F'\vee e\Sigma^+e^{-1},\qquad
 F=F'\vee e(\Sigma|_{Y'})e^{-1}.
\]
The second identity uses that the omitted layer contributes only
arrows already in $F'$. The extended shift carries the first
relation to the second. Composing it with the relocation of $K$
proves the theorem.
\end{proof}

Suppose $F\subseteq R$ is an open AF subrelation on a compact unit
space and that the two relations have the same orbit closures.
Let $K_n$ be the union of the source and range sets of
$R_n\setminus F$ for a compact-open exhaustion $(R_n)$ of $R$.
When every $K_n$ is locally $F$-thin, the local invariant measure
cones agree. Indeed, the invariant opens agree. On each such open,
partition the part of an $R$-bisection lying in $F$ into countably
many Borel restrictions of $F$-bisections. The remaining arrows
have endpoints in $\bigcup_n K_n$, so are null for every invariant
Radon measure of $F$ on that open. This proves invariance for $R$.
Invariance for $R$ implies invariance for $F$ by inclusion.

We also use an enlargement of a locally thin compact set. If a compact set $B$ is
locally $R$-thin, enumerate the clopen measure tests $E_j$ and choose a
clopen collar $W_n$ of $B$ such that for each $j\leq n$ the set
$R_n[W_n]\cap E_j$ has measure less than $2^{-n}$ for all invariant
probabilities of the reduction to $E_j$. To obtain $W_n$, take
shrinking clopen collars. Their $R_n$-saturations are clopen and
decrease to $R_n[B]$ by compactness of the finite stage. This limit is
locally $R$-thin by finite bisection transport. Compactness of the
invariant probability spaces gives the simultaneous uniform bound.
Put $P=\bigcap_n R_n[W_n]$. It is compact, contains $B$, and is
locally $R$-thin. For an $R_n$-chart with both endpoints in $P$,
shrink the chart so that its domain and range lie in the finitely
many earlier clopen constraints. Each later saturation constraint is
invariant for that chart. Restricting the chart to $P$ then gives a
relative open bisection, so $R|_P$ is \'etale in the induced topology
and its compact-open finite stages are $R_n|_P$. For an open AF
subrelation $F$, the restriction $F|_P$ is open in $R|_P$ and is AF
with its own restricted finite stages. If the local measure cones
agree, $P$ is also locally $F$-thin.

\begin{lemma}[A compact set collecting the omitted arrows]
\label{oe-gen:collector}
Let $F\subseteq R$ be an open AF subrelation on a compact metrizable
zero-dimensional space. Assume that $F$ and $R$ have the same orbit
closures and the endpoint sets $K_n$ of $R_n\setminus F$ are locally
$F$-thin along a compact-open exhaustion $(R_n)$ of $R$.
Suppose a compact locally $F$-thin set $B$ meets the $F$-orbit
of each point of $\bigcup_nK_n$. There is a compact $R$-\'etale
set $P$ locally thin for both relations with $R=F\vee(R|_P)$.
Such a $B$ always exists if every orbit of $R$ is recurrent.
\end{lemma}

\begin{proof}
The local measure cones agree, so the preceding collar construction
enlarges $B$ to such a $P$. Indeed, move the two endpoints of
each omitted arrow by $F$ to representatives in $B$. The resulting
pair belongs to $R|_P$, proving generation.

Now suppose all $R$-orbits are recurrent.
Take decreasing clopen selectors $A_n$ for the finite stages of
$F$, with one point per class. Each class of a later stage meets the
previous selector, so finite tower partitions give these selectors
inductively. Put $A=\bigcap_n A_n$. Every orbit closure meets $A$.
The $F$-orbits are recurrent by equality of closures, since the
closures of recurrent orbits have no isolated points. On a compact
clopen test $E$, the finite-stage return counts to $E$ tend uniformly
to infinity for classes meeting $E$. The selector uses at most one
point of each class, so $A$ is locally $F$-thin.

For each $n$, $A_n$ is full. Partition the unit space into the
levels of the $n$th finite stage of $F$, with towers refined to
resolve $A_n$. On each level use the chart to the unique selector
level of its tower. Let $K'_n\subseteq A_n$ be the union of the
images of the pieces of $K_n$ under these charts. It is compact
and locally $F$-thin. The images may overlap, since we need only
one representative of each endpoint in its $F$-orbit.

Now $B=A\cup\bigcup_n K'_n$ is compact, as the $A_n$ decrease
to $A$. It is locally $F$-thin by countable subadditivity and
meets every required $F$-orbit by construction.
\end{proof}

\begin{proposition}[Absorption with arbitrary orbit types]
\label{oe-gen:mixed-absorption}
Let $F\subseteq R$ be an open AF subrelation on a compact metrizable
zero-dimensional space $X$. Suppose they have the same orbit closures
pointwise, and the endpoint sets $K_n$ of $R_n\setminus F$ are locally
$F$-thin along some compact-open exhaustion $(R_n)$ of $R$.
There is an orbit equivalence from $R$ to $F$ preserving every exact
$F$-class of a clopen set.
\end{proposition}

\begin{proof}
Put $Y=\prod_{j\geq1}\mathbb Z/2$ and
$\Gamma=\bigoplus_{j\geq1}\mathbb Z/2\subset Y$. Let $\Gamma_n$ be
the first $n$ coordinate subgroup. Attach $Y$ to the disjoint
copies $X\times\{\gamma\}$ for $\gamma\in\Gamma$ as follows.
Choose an embedding $i:X\to[1,2]$, enumerate $\Gamma$ as
$(\gamma_j)_{j\geq1}$, and take the compact space
\[
 \widetilde X=(Y\times\{0\})\ \cup      \bigcup_{j\geq1}\{\gamma_j\}\times 2^{-j}i(X).
\]
Each copy of $X$ is clopen. Near the boundary the sets obtained by
taking the inverse image of a clopen of $Y$ and removing finitely
many copies form a clopen basis. Translation on the copy indices,
acting identically on $X$, extends by translation on $Y$, since a
fixed translation takes indices escaping finite sets to indices
with the same property.

On $X\times\Gamma_n$ put the product of $R_n$ with the full pair
relation on $\Gamma_n$. On the clopen complement put the finite
translation relation of $\Gamma_n$. These are compact \'etale
stages. The inclusion in the next stage is open. On the copies
entering the finite product, the old translations use only the
open unit space of $R_{n+1}$ in the first coordinate. On the
remaining complement each old translation graph is still open.
Give the union the resulting increasing-union topology. The union $\widetilde R$
restricts on $X\times\Gamma$ to the product of $R$ with the full
pair relation on $\Gamma$, and on $Y$ to translation by $\Gamma$.
Use an exhaustion of $F$ in the same construction to obtain
$\widetilde F$. Its inclusion is open on every pair of copies.
The graphs of the global translations are open bisections for
both relations, so the inclusion is also open at the boundary.
For an orbit from a point $(x,\gamma)$, its closure in each copy
is the copy of $\overline{R[x]}=\overline{F[x]}$, and its closure
contains all of $Y$ because the indices are dense and the copies
shrink. Each orbit through $Y$ has closure $Y$ in both relations.
Thus their orbit closures agree.

In stage $n$ of $\widetilde R$, the endpoints of arrows omitted
from $\widetilde F$ lie in $K_n\times\Gamma_n$, which is locally
$\widetilde F$-thin by restriction to the finitely many copies.
For every pair $(n,\gamma)$ with $\gamma\in\Gamma_n$, use a global
translation to move $K_n\times\{\gamma\}$ to a separate copy
$X\times\{\eta_{n,\gamma}\}$. Choose the distinct indices
$\eta_{n,\gamma}$ to converge to $0_Y$ along this countable family,
for example by using successive coordinate unit vectors. The union
of the relocated compact sets and $\{0_Y\}$ is compact. It is
locally $\widetilde F$-thin. The relocated pieces are thin by
bisection transport, and any invariant open containing $0_Y$
contains all of the compact boundary $Y$, since every boundary orbit
is dense in $Y$. An invariant Radon measure is finite on $Y$ and
assigns equal mass to all points in the infinite orbit of $0_Y$,
so the singleton has mass zero.

Apply Lemma~\ref{oe-gen:collector} to the compact set just
constructed. It gives a compact $\widetilde R$-\'etale set $P$,
locally thin for both relations, with
\[
   \widetilde R=\widetilde F\vee(\widetilde R|_P).
\]
The relation $\widetilde F|_P$ is open in $\widetilde R|_P$, and
the equality of orbit closures gives the support condition in
Theorem~\ref{thm:general-oe-marked-absorption}. That theorem gives a
homeomorphism $a$ carrying $\widetilde R$ onto $\widetilde F$ and
preserving every exact $\widetilde F$-class.

Let $C=X\times\{0_\Gamma\}$. The clopens $a(C)$ and $C$ have
equal exact $\widetilde F$-classes, so a genuine compact-open
$\widetilde F$-bisection carries $a(C)$ onto $C$. Its composition
with $a|_C$ gives an orbit equivalence of the reductions, which
are $R$ and $F$. For a clopen $A\subseteq C$ its image still has
the same exact $\widetilde F$-class. A bisection witnessing this
equality has both ends in $C$ and hence belongs to the reduction
$F$. The descended map therefore preserves the exact $F$-class.
\end{proof}

\begin{theorem}[Marked orbit equivalence under the two-return condition]
\label{oe:two-return}
Let $R_i$ be compact AF relations on $X_i$, with dimension groups
$G_i=\Kzero(R_i)$, cover-additive families $\cN_i$, and quotient
maps $\pi_i=\pi_{\cN_i}$. If the two-return condition of
Proposition~\ref{prop:two-return} holds on one side, every unital
monoid isomorphism
\[
 \alpha:M_{\cN_1}(G_1)\longrightarrow M_{\cN_2}(G_2)
\]
is realized by an orbit equivalence $h:X_1\to X_2$ satisfying
\[
 \pi_2([h(A)]_{R_2})=\alpha(\pi_1([A]_{R_1}))
 \qquad(A\in\Clop(X_1)).
\]
In particular, cancellativity of one marked monoid suffices.
\end{theorem}

\begin{proof}
The intrinsic formulation in Proposition~\ref{prop:two-return}
transfers the condition across $\alpha$. The thin matchers
from that proposition give, by Lemma~\ref{lem:general-oe-common-core},
open AF subrelations $F_i\subseteq R_i$ with the same orbit closures as
$R_i$, locally thin omission endpoint sets, and a marked conjugacy
$g$ of $F_1$ and $F_2$. Proposition~\ref{oe-gen:mixed-absorption}
gives an orbit equivalence $a_i:R_i\to F_i$ preserving every
exact clopen class in $\Kzero(F_i)$. The inclusion of $F_i$ into
$R_i$ sends these classes to the corresponding $R_i$-classes.
Thus $a_i$ and its inverse preserve all $\pi_i$-labels, and
$a_2^{-1}ga_1$ realizes $\alpha$.

The final assertion follows from Proposition~\ref{prop:two-return}.
\end{proof}

\begin{corollary}[Marked orbit equivalence for compact recurrent AF relations]
\label{oe:recurrent}
Let $R_1$ and $R_2$ be compact AF relations with cover-additive
markings. If $R_1$ is recurrent in every nonempty clopen reduction,
every unital isomorphism of their marked monoids is realized by a
marked orbit equivalence.
\end{corollary}

\begin{proof}
On the recurrent side every orbit meeting a nonempty clopen $C$ has
at least two visits to $C$, so the two-return ideal of the corner is
the whole corner. Apply Theorem~\ref{oe:two-return}.
\end{proof}

\subsection{Point cuts, minimal components and return charts}

We now apply absorption to the steps removed by a point cut.
This gives the comparison of Section~\ref{sec:af} for a closed
union of minimal components, even when there are infinitely
many of them.

\begin{lemma}[Point cuts and marked minimal realization]\label{lem:marked-minimal}
Let $T$ be an aperiodic Cantor homeomorphism and suppose that the
union $Y$ of its minimal components is closed. There is a compact
set $P\subseteq Y$ meeting each component in exactly one point.
For any such $P$ let $R_P$ be the relation generated by the steps
$x\mapsto Tx$ with $x\notin P$. It is AF. There is an orbit
equivalence $a:R_T\to R_P$ preserving the exact $R_P$-class of
every clopen. It may be chosen to fix the atoms of any given
finite clopen partition setwise. In particular, writing
$L=\Kzero(R_P)$, there is a pointed isomorphism
\[
                     \V(A_T)^{\rm red}\ \cong\ M_*(L)
\]
on identical clopen labels.

For compact minimal AF relations with noncyclic simple dimension
groups $(H_j,H_j^+,u_j)$ and subgroups $L_j\subseteq\Inf(H_j)$,
every ordered unital isomorphism $H_1/L_1\to H_2/L_2$ is realized
on the quotient clopen classes by an orbit equivalence. The same
holds for minimal Cantor homeomorphisms with their point-cut groups.
\end{lemma}
\begin{proof}
For a nonempty clopen $C$ in $Y$, every point of $C$ returns
to $C$ at a positive time by minimality on its component. The sets
$C\cap T^{-j}C$, $j\ge1$, give a finite subcover, so first
returns are bounded by some $N$. Every orbit
in $Y$ meeting $C$ visits it in both directions, so its saturation
in $Y$ is $\bigcup_{0\le j<N}T^j C$, which is clopen. Choose
successive finite clopen partitions of $Y$ refining one another,
with mesh tending to zero, ordering the children of each atom.
On each minimal component choose the first atom it meets and
then the first child it meets at each refinement. The choices
are locally constant on $Y$ by the clopen saturation property, since an orbit meets each
relatively open set meeting its component.
The nested atoms give a continuous map constant on components
and selecting a point in each, since each component is compact.
Its image is the required compact $P$.

For any such $P$ take decreasing clopen neighbourhoods with
intersection $P$. The translates of each neighbourhood cover
$X$, since a nonempty closed invariant complement would contain
a minimal component. A finite subcover bounds the return gaps.
As in Lemma~\ref{lem:dyn-orbitcut-monoid}, break each orbit at
all steps starting in the neighbourhood. The resulting finite
return towers give compact-open subrelations which increase as
the neighbourhoods shrink, with union $R_P$. Their algebras have
dense union in
$B_P=\Cstar(C(X),u_TC_0(X\setminus P))$ since each uncut step
on a compact-open domain is present at a finite stage.
The two half-orbits at each cut are dense in the same minimal
component, so the paired endpoints have the same pointwise
supports. In particular $R_P$ and $R_T$ have the same orbit closures
pointwise. The compact set $K=P\cup TP$ meets each $R_P$-orbit
at most once. It is locally thin. Indeed, on a clopen reduction
to $E$, each orbit through $K\cap E$ meets $E$ infinitely often.
For any integer $m\ge1$ there is a common finite stage of the
reduction with at least $m$ points in each class meeting $K\cap E$,
by compactness. In the towers of this stage $K\cap E$ occupies
at most one level position over each base point. Every invariant
probability of the reduction therefore assigns $K\cap E$ mass at
most $1/m$.

Now $R_P|_K$ is the diagonal and adjoining the compact \'etale
pair relation $p\leftrightarrow Tp$ on $K$ generates $R_T$.
Theorem~\ref{thm:general-oe-marked-absorption} gives an equivalence
$a_0$ preserving all exact $R_P$-classes of clopens. For each
atom $C$ of the prescribed partition, a compact-open $R_P$-bisection sends $a_0(C)$
onto $C$. Their disjoint union, composed with $a_0$, gives $a$.
Thus $a$ and $a^{-1}$ may both be chosen uniformly close to the identity.

Since $[a(D)]_{R_P}=[D]_{R_P}$ for all clopens $D$,
Theorem~\ref{thm:af-invariance} identifies
$\V(A_T)^{\rm red}$ with the reduced monoid of the cut, canonically
on clopens. The map from the cut to the full system is induced by
inclusion followed by reduction, since diagonal classes generate $L^+$. In particular this identification is independent of
$P$. On $U=X\setminus Y$ the cut omits no steps and the topology is the
transformation relation topology, since every finite orbit
segment in $U$ lies in a tower for a sufficiently small clopen
neighbourhood of $P$. Hence the residual algebra is AF and the
marking on it is the restriction of the cut marking, as justified
in Lemma~\ref{oe:quotient-marking} below.

For the last assertion the only nonzero principal ideal of $H_j$
is $H_j$ itself. Assign it the subgroup $L_j$. The resulting marked
monoid is the image of $H_j^+$ in $H_j/L_j$, since every nonzero
positive class is an order unit and cannot lie in $L_j$.
The orbits are infinite by noncyclicity, hence recurrent by
minimality. Corollary~\ref{oe:recurrent} realizes the given
isomorphism on these monoids. For minimal Cantor homeomorphisms
use this conclusion on the cuts and compose with the above
equivalences and their inverses.
\end{proof}

\begin{lemma}[Null return charts]\label{lem:null-return}
Let $R$ be AF on a compact metrizable zero-dimensional space $X$,
let $U$ be invariant open, and let $C\subset U$ be compact open and full for $R|_U$.
For every compatible metric there is a finite or countable
partition
\[
 U\setminus C=\bigsqcup_n E_n
\]
by compact-open subsets of $X$, with compact-open $R$-bisections
$\theta_n:E_n\to F_n\subseteq C$, such that
$\operatorname{diam}E_n\to0$ in the infinite case.
The pieces may simultaneously be null for a second compatible
metric.
\end{lemma}
\begin{proof}
Fullness covers $U$ by compact-open bisection domains with ranges
in $C$. Choose an increasing compact-open exhaustion $W_m$ of
$U$ containing $C$. Partition each compact annulus of
$U\setminus C$ into finitely many compact-open pieces subordinate
to that cover, of diameter less than $2^{-m}$ on the $m$th annulus.
Use the sum of the two metrics when both are prescribed. Restrict
the bisections and enumerate the pieces annulus by annulus.
\end{proof}

\subsection{Boundary markings and extension from compact reductions}
\label{sec:merged-oe-gluing}

Throughout this subsection $R$ is an AF relation, $[A]=[1_A]$ is
the exact class of a compact-open set, and $I_A$ is its principal
order ideal. On paired compact-open reductions we restrict
the given isomorphism to the corresponding monoid ideals,
using the classes of the two compact-open sets as order units.

\begin{lemma}[Restriction and quotient of the marking]
\label{oe:quotient-marking}
The largest cover-additive infinitesimal family on an order ideal
is the restriction of the largest ambient family. More generally,
for any cover-additive family $\cN$, the marked monoid
$M_{\cN}(G)$ determines the order-ideal lattice of $G$. For an order
ideal $I$, write $q:G\to H=G/I$. There is a well-defined
cover-additive family on the principal ideals of $H$ given by
\[
 \cN^q(J')=q\cN(J)\qquad(q(J)=J',\ J\text{ principal}).
\]
The marked monoid for $(H,\cN^q)$ is the quotient of $M_{\cN}(G)$ by
the monoid ideal corresponding to $I$. Here quotient by an ideal
$M_I$ means identifying $a,b$ if $a+i=b+j$ for some $i,j\in M_I$.
The family $\cN^q$ is induced by the ambient marking. Subsequent
boundary quotients retain this family without identifying it with
the intrinsic maximal family of $H$.
\end{lemma}
\begin{proof}
For the restriction assertion, a cover-additive family $N_I$ on
$I$ extends to $G$ by assigning to a principal $J$ the sum of
$N_I(P)$ over principal $P\subseteq J\cap I$. This lies in
$\Inf(J)$. To check cover additivity, intersect a finite
principal cover of $J$ with $P$. Distributivity and compactness of
the principal ideal $P$ give a finite principal cover of $P$
subordinate to these intersections. Cover additivity on $I$
splits its summand over that cover. Maximality of the ambient
family proves the assertion. In particular a full compact-open
reduction of an invariant open set identifies the marking with
the marking of the corresponding order ideal.

Write $\pi=\pi_{\cN}$. The principal monoid ideal generated by $\pi(x)$ consists of the
labels supported in $I_x$. Indeed $y\in I_x^+$ implies $y\leq nx$
for some $n$. Conversely an equality $\pi(y)+a=n\pi(x)$ implies
$I_y\subseteq I_x$ by support equality. Taking unions of
principal ideals recovers the full ideal lattice. In particular
a homeomorphism that is marked on clopens takes each invariant
open onto the corresponding one, since it matches all clopens
whose supports lie in that open. It consequently matches the
orbit closures pointwise.

The map on ideal lattices induced by $q$ preserves joins and finite
meets by distributivity. If $q(J)\subseteq q(K)$, then
$J=(J\cap K)+(J\cap I)$. For principal $J$, compactness gives a
finite principal cover of $J$ subordinate to these two ideals.
Cover additivity, followed by $q$, gives
$q\cN(J)\subseteq q\cN(K)$ when $K$ is principal. This proves
independence of the principal lift. Every principal ideal in $H$
has such a lift, by lifting a positive generator. A finite
principal cover in $H$ lifts to the join of its principal lifts,
which proves cover additivity of $\cN^q$. Its values are
infinitesimal by pulling back positive homomorphisms.

The induced monoid map from $M_{\cN}(G)$ is onto and kills $M_I$.
For the reverse assertion about its kernel, suppose $x,y\in G^+$
have images of equal support in $H$ with
$q(x-y)\in\cN^q(I_{q(x)})$. Equality of the quotient supports and
compactness of $I_x,I_y$ give $e\in I^+$ with
$I_{x+e}=I_{y+e}=J$. Choose $d\in\cN(J)$ lifting $q(x-y)$ and
write $x-y-d=i_+-i_-$ with $i_\pm\in I^+$. Enlarge $e$ by
$i_++i_-$. The two positive classes $x+e+i_-$ and $y+e+i_+$
have the same principal support and difference $d$, which is
still in its local subgroup. Thus their labels agree.
This is the stated quotient relation. Conversely such an equality
of labels descends to the marked quotient by applying $q$.
\end{proof}

\begin{proposition}[Relative Boolean realization]
\label{oe:relative-boolean}
Let $R_j$ be compact AF relations on $X_j$ with cover-additive
markings. Let $\varphi$ be a unital isomorphism of their marked
monoids and let $Z_j$ be corresponding closed invariant sets.
If the induced boundary marking is cancellative, every
homeomorphism $b:Z_1\to Z_2$ realizing the induced marking
extends to a marked homeomorphism $h_0:X_1\to X_2$.

In particular, this applies when each $Z_j$ is a finite disjoint
union of closed minimal components. In that case, write
\[
 q_j:G_j=\Kzero(R_j)\longrightarrow
 \Kzero(R_j|_{Z_j})=\bigoplus_i H_{j,i}.
\]
After permuting components, $\varphi$ induces ordered unital
isomorphisms $\beta_i:H_{1,i}/L_{1,i}\to H_{2,i}/L_{2,i}$,
where $L_{j,i}=\cN_j^{q_j}(H_{j,i})$. It suffices that the
component maps of $b$ realize these isomorphisms.
\end{proposition}
\begin{proof}
By Lemma~\ref{oe:quotient-marking}, the marking on the boundary
is the quotient marking. For the finite disjoint union in the
second assertion, cover additivity splits it over the simple
summands. On each such summand the marked monoid is precisely
the image of $H_{j,i}^+$ in $H_{j,i}/L_{j,i}$, since every nonzero
positive element is an order unit and hence is not infinitesimal.
The monoid is therefore cancellative. Passing to group completions
gives the asserted ordered isomorphisms with their component
units, without any purity assumption on $L_{j,i}$.

For the general assertion we give the binary refinement step.
Suppose that $A\leftrightarrow B$ are matched clopens with
$b(A\cap Z_1)=B\cap Z_2$. For $A=A_0\sqcup A_1$, lift the
prescribed target labels to positive $v_0,v_1$ with
$v_0+v_1=[B]$ by exact finite partition lifting. Write $q$ for
restriction to $Z_2$ and $\cN$ for the target family. The defects
$[b(A_i\cap Z_1)]-q(v_i)$ sum to zero, so they are $d,-d$, with
\[
 d\in\cN^q(q(I_{v_0}))\cap\cN^q(q(I_{v_1})).
\]
Since $q$ preserves finite meets of order ideals, choose a lift
of $d$ in $I_{v_0}\cap I_{v_1}$. This intersection is directed,
so it contains a principal ideal $L$ containing that lift.
Put $L'=q(L)$. By cancellation, the group completions of
boundary monoid ideals inject under inclusion. The formula for
these completions at the start of
Section~\ref{subsec:merged-oe-common-core} gives
\[
 L'\cap\cN^q(P')=\cN^q(L')\qquad
   (P'\text{ principal},\ L'\subseteq P').
\]
Taking $P'=q(I_{v_0})$ yields $d\in\cN^q(L')$.
By Lemma~\ref{oe:quotient-marking} we can therefore choose a
lift $e\in\cN(L)$ of $d$.

The corrected children $v_0+e,v_1-e$ retain their labels and
supports, are positive, sum to $[B]$ and have the required
exact boundary classes. Realize them by a clopen partition of
$B$. In the reduction to $B\cap Z_2$ the two pieces can be sent
onto the prescribed trace pieces by a finite-stage permutation.
Indeed the dimension group of this reduction embeds as the
principal order ideal of $[B\cap Z_2]$ in the boundary group,
so the required equalities hold in the reduction itself.

This permutation extends to an ambient AF permutation supported
in $B$. A sufficiently late finite stage of $R_2|_B$ contains
all the prescribed arrows on restriction. In each tower the
trace permutation is locally constant on a closed subset of
its base with values in a finite symmetric group, by invariance
of $Z_2$. Separate the finitely many closed fibres by disjoint
clopens and extend by the identity elsewhere. This preserves
the exact ambient classes. Alternating the refinement in both
directions and exhausting the clopen algebras proves the result.
\end{proof}

\begin{proposition}[Orbit equivalence on a closed invariant trace]
\label{oe:closed-trace}
Let $R_i$ be compact AF relations on $X_i$ with dimension groups
$G_i$ and cover-additive markings $\cN_i$. Fix a unital
isomorphism $\varphi:M_{\cN_1}(G_1)\to M_{\cN_2}(G_2)$ and
let $F_i\subseteq X_i$ be corresponding closed invariant sets.
If the relation on $F_1$ has only locally closed orbits, if the
ambient relative two-return condition of
Proposition~\ref{prop:relative-two-return} holds on one side, or
if the induced marking on $F_1$ is cancellative, there is an ambient
homeomorphism realizing $\varphi$ that restricts to an orbit
equivalence on the traces. In the cancellative case it can extend any prescribed orbit
equivalence of the traces realizing the isomorphism induced by
$\varphi$.
\end{proposition}
\begin{proof}
A marked reference homeomorphism exists by the Boolean partition
argument in Proposition~\ref{oe:relative-boolean} with no prescribed
boundary. The marking identifies the invariant open sets, so the
reference map carries orbit closures onto orbit closures, including
on each closed invariant trace.

Suppose the orbits in $F_1$ are locally closed. An orbit $O$
that is open in its closure is locally compact and countable.
Baire category gives an isolated point of $O$. Since $O$ is
open in its closure, that point is isolated in the closure.
Bisections carry this isolation to every point of $O$, and every
isolated point of the closure belongs to $O$ by density. In the
target, any orbit with the corresponding closure contains its
isolated points. Isolation of one of them and transport by
bisections show that this orbit consists exactly of those
isolated points. Thus the reference map preserves the orbit
relations in both directions on the traces.

Suppose next that the relative two-return test holds. It
transfers to the other side by Proposition~\ref{prop:relative-two-return}.
By Lemma~\ref{lem:general-oe-common-core}, obtain an ambient marked
homeomorphism $g$ and common AF subrelations of the two trace
relations with the same orbit closures and locally thin omissions.
Absorb the omissions by Proposition~\ref{oe-gen:mixed-absorption}.
The resulting maps $a_i:F_i\to F_i$ take the trace relations to
the common subrelations. They preserve the exact classes of
the common subrelations, and hence also the classes in the
trace relations by inclusion. Apply
Proposition~\ref{oe:relative-boolean} with the zero family on
both copies of the ambient space and the identity marking.
Its trace monoid is the exact positive cone, hence cancellative.
It extends $a_i$ to an ambient exact-class-preserving
homeomorphism $\bar a_i$. Then $\bar a_2^{-1}g\bar a_1$
realizes the trace orbit equivalence.

Finally, suppose the induced trace marking on $F_1$ is cancellative.
Theorem~\ref{oe:two-return} gives an orbit equivalence realizing
the prescribed trace marking. Proposition~\ref{oe:relative-boolean}
extends any such equivalence.
\end{proof}

\begin{remark}[Hausdorff primitive spectrum]
\label{oe:hausdorff-cancellation}
On a residual quotient ideal with Hausdorff primitive spectrum, any
inherited family has cancellative marked monoid. In fact the
principal supports are compact open. For principal $L\subseteq P$,
the support of $P$ splits into the disjoint compact-open supports of
$L$ and a complementary principal ideal $L_0$. By cover additivity,
$\cN(P)=\cN(L)\oplus\cN(L_0)$, so
$L\cap\cN(P)=\cN(L)$. If two positive labels become equal after
addition of the same label, both representatives lie in a common
principal ideal $P$ and their difference belongs to $\cN(P)$.
The same direct-sum decomposition applied to their two supports
inside $P$ shows that the supports agree. On a nonempty part
of one support disjoint from the other, the corresponding
positive generator would be an infinitesimal order unit. The difference
then belongs to the common local subgroup, giving cancellation.

If a quotient $B$ of the residual ideal contains a nonzero
type~I ideal $J$, the first nonzero term of a continuous-trace
composition series of $J$ has Hausdorff primitive spectrum
\cite[Corollary~IV.1.4.29 and Proposition~IV.1.4.16]{Blackadar}.
It is an ideal of $B$, so its induced marking is cancellative
by the preceding argument. In particular, a type~I residual
ideal satisfies condition~\textup{(i)} of
Theorem~\ref{oe:unified-cantor} below, since its quotients
are type~I. An ideal with finite ideal lattice also satisfies
that condition. Every nonzero quotient then contains a minimal
nonzero ideal, whose primitive spectrum is a singleton.
Nowhere scatteredness passes to quotients, so a nowhere
scattered residual ideal satisfies the same condition.
\end{remark}

\begin{lemma}[Marked return and exhaustion gluing]
\label{oe:marked-gluing}
Let $h_0:X_1\to X_2$ be a marked homeomorphism of compact AF unit
spaces and let $h_0(U_1)=U_2$ for corresponding invariant open
sets. If $C\subset U_1$ is compact open and full in $U_1$, any
marked orbit equivalence of the reductions to $C$ and $h_0(C)$
extends to a marked homeomorphism of the full spaces which is an
orbit equivalence on $U_1$ and agrees with $h_0$ off $U_1$.
The same conclusion without a prescribed map on $C$ holds if,
for a compact-open exhaustion $C_n$ of $U_1$, the paired
reductions to $C_n$ and $h_0(C_n)$ admit marked orbit equivalences.
\end{lemma}
\begin{proof}
First let $c:C\to h_0(C)$ be the prescribed equivalence. Its
target is full in $U_2$ by the support marking. Take null return
charts $\theta_n:E_n\to F_n\subset C$ from
Lemma~\ref{lem:null-return}, choosing the pieces null in the
source metric and in the metric pulled back by $h_0$. The return
bisection and the markings of $c,h_0$ give equal labels
for $c(F_n)$ and $h_0(E_n)$. Choose an orbital homeomorphism
$\psi_n:c(F_n)\to h_0(E_n)$ by Lemma~\ref{oe:orbital-matcher}.
Use $c$ on $C$, $\psi_nc\theta_n$ on $E_n$, and $h_0$ off $U_1$.
These maps give a bijection of the specified pieces and the
single orbit correspondence determined by $c$ on the full corners.
Both nullness conditions give continuity at the boundary and
inverse continuity. Indeed, if $x_m\in E_{n_m}$ converges to a
point outside $U_1$, then $n_m\to\infty$, since each finite union
of chart domains is compact in $U_1$, and
\[
 d_2(h(x_m),h_0(x_m))
 \leq\operatorname{diam}_{d_2}h_0(E_{n_m})\longrightarrow0.
\]
Apply the same argument to the inverse. On each piece the map is
marked. A global clopen $A$ splits only finitely many $E_n$, since
$A$ and its complement have positive distance. Let $P$ be the
finite clopen union of $C$ and those split pieces. On $A\cap P$
use the finite local marking equalities. On the clopen remainder
$A\setminus P$ the image set is exactly its image under $h_0$.
Finite additivity proves the global marking.

For the exhaustion assertion write $D_n=h_0(C_n)$. We make the
given equivalences coherent by induction. On $C_n$ choose one
of the marked equivalences $g_n:C_n\to D_n$. In $D_n$, match
$g_n(C_{n-1})$ orbitally onto $D_{n-1}$. Also match
$g_n(C_n\setminus C_{n-1})$ orbitally onto
$D_n\setminus D_{n-1}$. The required labels agree separately for
both pairs by the markings. Thus no cancellation in the marked
monoid is used. These matchers assemble to a marked orbital
automorphism of $D_n$. After composing $g_n$ with it, $g_n$
sends the old corner onto its mate. With $g_{n-1}$ the previously chosen map, the correction
$g_{n-1}(g_n|_{C_{n-1}})^{-1}$ is an orbit equivalence
of $D_{n-1}$ with itself fixing all the labels. Extend this automorphism to $D_n$
by the full-corner argument just proved, applied to the
saturation of $D_{n-1}$ in $R_2|_{D_n}$ with the identity as
the reference map. Composition yields the required coherent
extension.

Their union $c:U_1\to U_2$ is a marked orbit equivalence, since
any finite collection of points and compact-open sets in the
exhaustion is contained in one compact reduction. To glue it to
$h_0$ at the boundary, partition the exhaustion annuli into
compact-open pieces $E_n$ null in both metrics. Match $c(E_n)$
orbitally to $h_0(E_n)$ using their common labels, and compose
on $E_n$ with that matcher. This does not change the orbit
correspondence. The same nullness and finite-clopen-splitting
argument as in the first part proves continuity and marking of
the resulting map, extended by $h_0$ off $U_1$.
\end{proof}

\begin{theorem}[A local criterion for marked orbit equivalence]
\label{oe:unified-compact}
Let $R_j$ be compact AF relations with cover-additive markings,
let $h_0:X_1\to X_2$ realize a unital isomorphism of the marked
monoids, and let $U_j$ be corresponding invariant open sets.
There is a marked homeomorphism agreeing with $h_0$ off $U_1$
and inducing an orbit equivalence on $U_1$ if and only if the
following condition holds.

For every nonempty relatively closed invariant $B\subseteq U_1$
there is a compact-open $C\subseteq U_1$ meeting $B$ and a marked
homeomorphism $C\to h_0(C)$ inducing an orbit equivalence from
$C\cap B$ onto $h_0(C\cap B)$ for the restricted relations.

In particular, for $U_j=X_j$ every unital isomorphism of marked
monoids is realized by an orbit equivalence if on one side the
relation is recurrent in every nonempty clopen reduction or the
order-ideal lattice is finite.
\end{theorem}
\begin{proof}
By Lemma~\ref{oe:quotient-marking}, all marked maps for the
given isomorphism induce the same correspondence of invariant
open sets. This also
holds on paired compact-open reductions with their restricted
markings. We may replace the range of a marked orbit equivalence
between compact-open reductions by any compact-open set of the
same label. Indeed, compose with the orbital matcher of
Lemma~\ref{oe:orbital-matcher}. It preserves every sublabel
and every invariant set. Restricting a solution to $C$ and
aligning its image with $h_0(C)$ in this way proves necessity.

Call a compact-open $C\subseteq U_1$ realizable if there is a
marked orbit equivalence of $C$ onto $h_0(C)$. Let $W$ be the
union of the saturations of all realizable sets. Every
compact-open $D\subseteq W$ is realizable. Indeed, cover $D$ by
finitely many such saturations. Starting with $h_0$, treat the
saturations one at a time. Align the target of the given corner
equivalence with the current image of the corner, then apply
the full-corner assertion of Lemma~\ref{oe:marked-gluing}.
The result gives orbit equivalence on the new saturation and
is unchanged elsewhere. The part of the old union outside the
new saturation and the new saturation itself have disjoint
invariant images, so the map gives orbit equivalence on the
enlarged union. Restrict to $D$ and align its image with $h_0(D)$.

If $B=U_1\setminus W$ is nonempty, take $C$ and the marked
homeomorphism $b$ in the local condition. The complement of
$F=C\cap B$ in $C$ is $C\cap W$. Each compact-open member of
an exhaustion of this complement admits a marked orbit
equivalence onto its image under $b$, by realizability and
alignment. Apply Lemma~\ref{oe:marked-gluing} in the reductions
to $C$ and $h_0(C)$, with reference map $b$. This retains $b$
on $F$ and gives orbit equivalence on the complement. The two
parts are invariant in these reductions, so $C$ is realizable,
contrary to $C\cap B\ne\varnothing$. Thus $W=U_1$.
One more application of the exhaustion assertion of
Lemma~\ref{oe:marked-gluing} proves sufficiency.

For the last assertion take $h_0$ from
Proposition~\ref{oe:relative-boolean} with empty boundary.
In the recurrent case apply Corollary~\ref{oe:recurrent}.
For a finite lattice every nonempty closed invariant $B$
contains a minimal nonempty relatively open invariant set $V$,
since the lattice on $B$ is finite. Every orbit in $V$ is dense
there. Choose $C$ with $\varnothing\ne C\cap B\subseteq V$.
The compact reduction to $C\cap B$ is minimal and its induced
marking is cancellative by Proposition~\ref{oe:relative-boolean}.
Proposition~\ref{oe:closed-trace} now gives the local condition.
\end{proof}

\begin{theorem}[Marked orbit equivalence of Cantor systems]
\label{oe:unified-cantor}
Let $(X_j,T_j)$, $j=1,2$, be aperiodic Cantor systems and let
$Y_j$ be the union of the minimal components of $(X_j,T_j)$.
Suppose that for one $j$ the set $Y_j$ is closed and the residual ideal
$I_{T_j}=C_0(X_j\setminus Y_j)\rtimes_{T_j}\Z$ satisfies one
of the following conditions.
\begin{enumerate}[label=\textup{(\roman*)}]
\item Every nonzero quotient contains a nonzero ideal which
is nowhere scattered or has cancellative induced marking.
\item The marking on the residual ideal satisfies the two-return
condition on every nonempty compact-open corner.
\end{enumerate}
Then the systems are orbit equivalent if and only if the pointed
monoids in \eqref{eq:orbit-invariant-intro} are isomorphic.
Given any such isomorphism $\varphi$, both $Y_j$ are closed
and there is an orbit equivalence $g:X_1\to X_2$ satisfying
\[
       r_{T_2}(g(C))=\varphi(r_{T_1}(C))\qquad(C\in\Clop(X_1)).
\]
One may prescribe any orbit equivalence $Y_1\to Y_2$ realizing
the induced boundary marking. For finitely many components one
may thus prescribe the individual marked component equivalences.
\end{theorem}
\begin{proof}
Necessity follows from Theorem~\ref{thm:af-invariance} on the
full systems. An orbit equivalence need not respect any cuts.

Conversely, apply Theorem~\ref{thm:af-invariance} to $\varphi$
before choosing cuts. The resulting homeomorphism carries the
invariant open sets bijectively onto one another. Complements
of maximal proper invariant opens are exactly the minimal
components, so it carries $Y_1$ onto $Y_2$. Thus both are closed,
and the residual opens $U_j=X_j\setminus Y_j$ correspond.
The isomorphism therefore identifies the ideals generated by
the clopen labels in $U_j$ and gives the required quotient
marking on the boundary.

Choose the cuts of Lemma~\ref{lem:marked-minimal}, with AF
relations $R_j$ on $X_j$. That lemma identifies the reduced
cut monoids on identical clopens with the monoids in
\eqref{eq:orbit-invariant-intro}, so $\varphi$ gives the
prescribed marking for the cuts, including the boundary
quotients of Lemma~\ref{oe:quotient-marking}.

The induced marking on $Y_j$ is cancellative. Indeed the
saturation of each relatively clopen set in $Y_j$ is clopen by
the return argument in Lemma~\ref{lem:marked-minimal}, since
the cut orbits are still dense in their components. Thus the
direct-sum proof of Remark~\ref{oe:hausdorff-cancellation} applies.
In detail, if $x+z$ and $y+z$ have equal marked classes,
the supports of $x,y$ partition their union into at most three disjoint clopen
invariant parts. The induced family splits over these parts
and the complement in the support of the full sum. On any
nonempty part belonging to just one of the two supports, an
order unit would have to be infinitesimal. The supports thus
coincide, and restricting the difference to that common support
gives cancellation.

The cut reductions on $Y_j$ are recurrent. By
Corollary~\ref{oe:recurrent} there is an orbit equivalence of
these reductions inducing the specified quotient marking. To
pass to the full systems on $Y_j$, use the equivalences $a_j$
of Lemma~\ref{lem:marked-minimal}. They fix invariant opens
setwise by preservation of clopen supports and equality of
orbit closures. Hence they preserve $Y_j$ and on it preserve
exact cut classes by restricting ambient clopen lifts.
Composing with $a_1|_{Y_1}$ and $(a_2|_{Y_2})^{-1}$ gives the
required boundary equivalence for the full systems.

Use this boundary map, or the prescribed one, in
Proposition~\ref{oe:relative-boolean} to obtain an ambient marked
homeomorphism $h_0$. On $U_j$ the cut and full relations agree,
so it remains to check the local condition of
Theorem~\ref{oe:unified-compact} there. We may take the residual
hypothesis on the first side, passing to inverse maps if necessary.

Under \textup{(ii)}, every compact-open $C\subseteq U_1$ has a
marked orbit equivalence onto $h_0(C)$ by
Theorem~\ref{oe:two-return}. Indeed, the monoid ideal generated
by its label is the marked monoid of the reduction, and every
clopen subcorner has the same two-return test in this ideal as
in the residual monoid. Thus the local condition holds.

Under \textup{(i)}, let $B\subseteq U_1$ be nonempty, relatively
closed and invariant. Its AF algebra is a nonzero quotient of the
residual ideal. Choose a nonzero ideal $J$ as in \textup{(i)}
and let $V\subseteq B$ be its relatively open invariant set.
Choose a compact-open $C\subseteq U_1$ with
$\varnothing\ne F=C\cap B\subseteq V$. The induced marking on
$F$ is the restriction of the marking on $J$. Indeed, take a
principal lift in $I_C$ of any principal ideal of the trace.
Its image under the residual quotient gives the same subgroup
as in the quotient of $I_C$, by Lemma~\ref{oe:quotient-marking}.
If $J$ is nowhere scattered, every orbit in $V$ meeting a
nonempty compact-open subset meets it infinitely often, as
observed in Section~\ref{subsec:merged-oe-common-core}. Thus
$R_1|_F$ is recurrent, giving the relative two-return condition
in $C$ by Proposition~\ref{prop:relative-two-return}. If the
marking on $J$ is cancellative, the marked monoid on $F$ inherits
cancellation as a monoid ideal. In both cases
Proposition~\ref{oe:closed-trace} gives the required marked map
on $C$ inducing orbit equivalence on $F$.

In either case Theorem~\ref{oe:unified-compact} gives a marked
homeomorphism agreeing with $h_0$ on $Y_1$ and carrying the
orbits in $U_1$ onto those in $U_2$. On the residual open
sets the cuts omit no steps. On $Y_1$ the chosen boundary
map already carries full orbits onto full orbits. The resulting
homeomorphism is therefore the required orbit equivalence.
\end{proof}

\begin{remark}[The local test and the boundary]
For each nonempty closed invariant remainder in the residual
open it suffices to find one compact-open corner meeting that
remainder to which Proposition~\ref{oe:closed-trace} applies, by
Theorem~\ref{oe:unified-compact}. One can use different tests
on different remainders. In the relative
two-return test of Proposition~\ref{oe:closed-trace} the marking
is that of the ambient corner. In the cancellation test the
marking is the induced one on the closed trace. No assertion
that the induced family is maximal is needed.

For instance, the product of the identity on a Cantor set
with an odometer has a Cantor set of minimal components. Their
union is the entire space, so the residual hypothesis is vacuous.
Theorem~\ref{oe:unified-cantor} applies to such systems.
\end{remark}

\subsection{Substitutions and the two-return condition}

We first apply Theorem~\ref{oe:unified-cantor}\textup{(i)} to
substitution shifts. We then examine the two-return condition
in examples where the residual marking fails to be cancellative.

\begin{corollary}[Finite-alphabet substitution shifts]
\label{cor:substitution-oe}
Let $(X_\sigma,T)$ be the two-sided subshift generated by a
substitution $\sigma$ on a finite alphabet. Suppose that $X_\sigma$
is a Cantor set and $T$ has no periodic points. Then $X_\sigma$
has finitely many minimal components and its residual AF ideal
$I_T$ has finitely many ideals. For any two such systems, every
unital isomorphism of their pointed reduced invariants $\mathfrak O$
is realized by a marked orbit equivalence.
\end{corollary}
\begin{proof}
By \cite[Proposition~10.8]{BPR}, $X_\sigma$ has only finitely many
subshifts, that is, closed $T$-invariant subsets. In particular,
the union $Y$ of its minimal components is closed. Put
$U=X_\sigma\setminus Y$. By the ideal correspondence for free
$\Z$-actions \cite[Theorem~1.20]{Sierakowski} (here $\Z$ is
amenable and exact, and freeness implies essential freeness), the ideals of
$I_T=C_0(U)\rtimes_T\Z$ are precisely $C_0(V)\rtimes_T\Z$ for
invariant open $V\subseteq U$. Since $U$ is open in $X_\sigma$,
the map $V\mapsto X_\sigma\setminus V$ identifies this lattice,
in reverse order, with the subshifts containing $Y$. The lattice
is therefore finite. Each nonzero quotient contains a minimal
nonzero ideal, whose primitive spectrum is a singleton. Apply
Remark~\ref{oe:hausdorff-cancellation} and
Theorem~\ref{oe:unified-cantor}.
\end{proof}

\begin{example}[A substitution with an elementary residual subquotient]
\label{ex:substitution-elementary}
On $\{0,1,c,d\}$ consider the constant-length substitution
\[
\begin{aligned}
 0&\longmapsto 01101001, &\qquad 1&\longmapsto 10010110,\\
 c&\longmapsto 011c1001, & d&\longmapsto d11d1c01.
\end{aligned}
\]
Coding $c$ and $d$ by $0$ intertwines $\sigma$ with the third
power of the Thue--Morse substitution $0\mapsto 01$, $1\mapsto 10$.
The Thue--Morse shift is aperiodic, so $X_\sigma$ has no periodic
points. For $e=c,d$, the fourth letter of $\sigma(e)$ is $e$.
Nesting the words $\sigma^n(e)$ at that occurrence gives a
two-sided point $x_e$. Every legal word occurs in some $\sigma^n(a)$.
Since $\sigma(d)$ contains every letter and contains $d$ twice,
$\sigma^{n+2}(d)$ contains two disjoint copies of $\sigma^n(a)$.
Thus every nonempty cylinder contains two distinct translates of
$x_d$, by aperiodicity. In particular $X_\sigma$ is Cantor.

The point $x_c$ has a single occurrence of $c$, at the origin.
In its orbit closure the cylinder $\{x:x(0)=c\}$ therefore isolates
$x_c$. Its orbit $O$ is infinite, discrete and open in its closure,
so it lies outside all minimal components. With $U$ as above,
$F=\overline O\cap U$ is closed in $U$ and $O$ is open in $F$.
The quotient $C_0(F)\rtimes_T\Z$ of $I_T$ therefore contains
$C_0(O)\rtimes_T\Z\cong\mathcal K(\ell^2(\Z))$ as an ideal.
This elementary subquotient rules out nowhere scatteredness,
while Corollary~\ref{cor:substitution-oe} gives a finite ideal lattice.
\end{example}

\begin{example}[A stationary noncancellative marking]
\label{ex:stationary-two-return}
Take the stationary Bratteli diagram with vertices $t,m,b$, one root
edge to each vertex, and incidence matrix
\[
 B=\begin{pmatrix}3&0&0\\1&1&0\\0&1&2\end{pmatrix},
\]
with columns indexed by sources. Write $R$ for its tail relation,
$X$ for the path space, and $G=\Kzero(\Cstar(R))$. The ideal lattice
is a chain. Indeed the bottom tail classes are dense in $X$, the
middle tail class is dense in the closed subdiagram omitting $b$,
and the top restriction is minimal. In particular the family
$\Inf$ is cover-additive on this diagram, so $\cN(J)=\Inf(J)$.

If a clopen $C$ meets the top subdiagram, it contains a cylinder
ending at $t$. Every tail class visits this cylinder infinitely
often. A path can follow the specified prefix, remain at $t$ with
arbitrarily many choices of the parallel edges, and still descend
in time to meet its prescribed tail. Thus $J_2(C)=I_{[1_C]}$.
If $C$ misses the top, its ideal lies in the lower two-vertex ideal,
whose connecting maps send $(x,y)$ to $(x,x+2y)$. The positive
functionals given at level $n$ by $x$ and $2^{-n}(x+y)$ descend to
the limit and jointly separate its classes. Their restrictions give
$\cN(I_{[1_C]})=0$. These two cases prove the two-return condition.

On the other hand, the coordinates of the full order unit grow like
$3^n$ at every vertex, whereas the coordinates of a fixed positive
bottom class $d\ne0$ grow at most like $2^n$. Thus $kd\le[1_X]$ for
every positive integer $k$, and $d\in\Inf(G)$. It follows that
$\pi_*([1_X])+\pi_*(d)=\pi_*([1_X])$ and $\pi_*(d)\ne0$, the latter
because the marking preserves support. The same arguments apply with
any positive root heights and any finite initial segment removed.
\end{example}

\begin{example}[A dense chain of elementary subquotients]
\label{ex:lex-two-return}
Put $D=\Q\cap(0,1]$ and give $G=\bigoplus_{t\in D}\Z e_t$ the
lexicographic order in which the coefficient at the largest occupied
index determines the sign. Here is a Bratteli presentation with order
unit $e_1$. Choose an increasing exhaustion of $D$ by finite sets
$D_n=\{t_1<\cdots<t_k=1\}$, beginning with $D_1=\{1\}$, and
integers $q_n\ge2$ with $q_{n+1}\ge q_n+2$. At level $n$ use the
simplicial basis
\[
 f_1=e_{t_1},\qquad f_j=e_{t_j}-q_ne_{t_{j-1}}\quad(2\le j\le k).
\]
For consecutive old labels occupying positions $a<b$ at the next
level, the coordinates of the old basis vector at position $b$
are, with $q=q_{n+1}$,
\[
 \begin{cases}
 q^{a-\ell}(q^{b-a}-q_n),&\ell\le a,\\
 q^{b-\ell},&a<\ell\le b,\\
 0,&\ell>b.
 \end{cases}
\]
For the least old label the coordinates are just the powers of $q$
in the expansion of its $e$-vector. This gives one edge to the same
label and at least two to every strictly smaller label present at
the next level. All basis vectors are lexicographically positive.
Conversely, in the basis at level $n$ the leading term of a fixed
lexicographically positive vector dominates the finitely many lower
terms once $q_n$ exceeds the sum of the absolute values of their
coefficients. Hence the limit cone is precisely the given cone.
Every path prefix has distinct extensions because smaller labels
eventually occur below its terminal label, so the space is Cantor.

The nonzero principal ideals are
$J_t=\bigoplus_{s\le t}\Z e_s$. Write $J_{<t}=\bigcup_{s<t}J_s$.
The coefficient at $t$ is a positive functional on $J_t$, and all
positive functionals on $J_t$ annihilate $J_{<t}$, since the
multiples of each element there lie between $-e_t$ and $e_t$.
The ideals form a chain and thus $\cN(J_t)=J_{<t}$.

Let $u=[1_C]$ have largest occupied index $t$ and coefficient $k$.
Every positive label at a smaller index is absorbed by $\pi_*(u)$,
so twice that label is below $\pi_*(u)$ in the algebraic preorder.
Twice a label at $t$ is below $\pi_*(u)$ exactly when twice its
positive coefficient is at most $k$. By the algebraic
characterization of $J_2(C)$,
these observations give $J_2(C)=J_t$ for $k\ge2$ and
$J_2(C)=J_{<t}$ for $k=1$. In the second case each $d\in\cN(J_t)$
belongs to $\cN(J_r)$ for some $r<t$, since every index below $t$
has another index strictly between it and $t$. This proves
two-return.

Let $P$ be any nonzero ideal. Its order ideal contains some $J_t$,
so $P$ has an elementary subquotient corresponding to $J_t/J_{<t}$,
with ordered $\Kzero$ group $(\Z,\Z^+)$. The marking on $P$ is
noncancellative since $\pi_*(e_t+e_s)=\pi_*(e_t)$ and
$\pi_*(e_s)\ne0$ for $s<t$. Thus no nonzero ideal satisfies either
alternative in Theorem~\ref{oe:unified-cantor}\textup{(i)}.
In particular none is type~I, by the remark following that theorem.
\end{example}

Both diagrams can occur on the residual open of an aperiodic Cantor
system with one minimal component. Add an odometer vertex $o$ at
each level, with two edges from the root to $o$, two edges from $o$
to the next $o$, and two edges from $o$ to each next residual
vertex. There are no edges from a residual vertex to $o$. Give the
incoming edges at each residual vertex after level one an order
in which the two new edges are first and last. Order the other
incoming edge sets arbitrarily. The two infinite extremal paths lie
on $o$. Any finite extremal prefix stays on $o$ until at most its
last edge, so the successor extends continuously from the maximal
path to the minimal path, with continuous inverse. The paths
eventually leaving $o$ have tail equivalence on this enlarged
residual open as their orbit relation. Two paths with a common tail can be joined
by moving between the ordered prefixes to a common vertex, and the
extremal wrap occurs entirely on $o$.

Every residual orbit accumulates on every path through $o$ by
following an arbitrarily long prescribed $o$-prefix before
attaching a residual tail. The $o$-paths form a dyadic odometer and
are the unique minimal component. There are no periodic orbits,
since the odometer is aperiodic and each residual orbit accumulates
on it. The compact-open cuts of paths entering the residual
vertices by level $n$ exhaust the residual open. Each is full in
that open. Indeed every later residual vertex has a predecessor
at the preceding residual level, so each residual tail can be
prefixed from the cut. The cut has the diagram from level $n$ onward with positive
initial heights. For the second diagram, deleting
the initial levels preserves the ordered limit group, and the
two-return calculation works for every nonzero positive class
regardless of the initial heights. Thus both examples satisfy
two-return on every compact-open residual corner. A full cut
preserves the ordered $\Kzero$ group, ideal lattice and local
infinitesimal families. Hence Example~\ref{ex:lex-two-return}
gives a residual ideal satisfying Theorem~\ref{oe:unified-cantor}\textup{(ii)} but
failing~\textup{(i)}.

\subsection{Approximation with a prescribed marking}
\label{subsec:oe-approx}

We return to the homeomorphisms of
Theorem~\ref{thm:af-invariance}. Once one orbit equivalence
realizes the given marking, the matching lemma allows us to
prescribe the images of the atoms of a finite clopen partition.

We work with aperiodic Cantor homeomorphisms. When the union
of minimal components is closed, choose a compact cut $P$ as
in Lemma~\ref{lem:marked-minimal}.
Write $r_T(C)$ for the reduced label of a clopen $C$.
The full group $[R]$ consists of the homeomorphisms with graph
in $R$. We write $[T]=[R_T]$. All closures are taken among
homeomorphisms, for uniform convergence of maps and inverses.
A neighbourhood basis at $h$ is obtained by prescribing the
images $h(C)$ of the atoms of a finite clopen partition. Indeed
each fixed clopen image is eventually constant under convergence,
by compactness and separation from the complementary image.
Conversely the source and image meshes control the errors for
the inverses and the maps respectively.

In the minimal case the full group closure is determined by
the invariant probability measures, and the topological full
group closure by exact classes. See Glasner and Weiss
\cite{GWFull} and Giordano, Putnam and Skau
\cite[Lemma~1.10 and Propositions~1.12 and~2.11]{GPSFull}.
Here the measures on invariant open sets and the distinction
between the cut and the crossed product enter separately.

\Needspace{24\baselineskip}
\begin{theorem}[Approximation with the marking fixed]\label{oe:approximation}
For two aperiodic Cantor systems $(X_j,T_j)$, $j=1,2$, let
$Y_j$ be the union of the minimal components of $(X_j,T_j)$.
Suppose first that both $Y_j$ are closed and fix a compact
cut $P_2\subseteq Y_2$ as in Lemma~\ref{lem:marked-minimal}.
Let $h:X_1\to X_2$ realize a pointed isomorphism $\varphi$ of
the reduced invariants on all clopens. Suppose some orbit
equivalence $g_0$ realizes $\varphi$. For every finite clopen
partition $\mathcal P$ of $X_1$ there is an orbit equivalence $g$
realizing $\varphi$ such that
\[
       g(C)=h(C)\quad(C\in\mathcal P),\qquad
       g\in [R_{P_2}]g_0 .
\]
Thus $h$ is a limit of orbit equivalences inducing both the same
marking and the orbit correspondence of $g_0$.

Alternatively, if $Z\subseteq X_1$ is closed invariant and
$h|_Z$ is an orbit equivalence onto $h(Z)$, one may require
$g|_Z=h|_Z$, retaining the partition images, the marking and the
orbit correspondence of $g_0$ off $Z$.

For $Z=Y_1$, let $b:Y_1\to Y_2$ be an orbit equivalence
realizing the induced boundary marking. One can prescribe
$g|_{Y_1}=b$ while retaining the marking on all clopens, the
partition images and the orbit correspondence of $g_0$ off
$Y_1$ if and only if
\[
              b(C\cap Y_1)=h(C)\cap Y_2\qquad(C\in\mathcal P).
\]

Separately, assume only the one-sided hypotheses of
Theorem~\ref{oe:unified-cantor}. The closure of all orbit equivalences consists exactly of the
homeomorphisms carrying invariant open sets and their invariant
Radon measures bijectively from one system to the other.
\end{theorem}
\begin{proof}
By Lemma~\ref{lem:marked-minimal}, the clopens $g_0(C)$ and
$h(C)$ have equal labels in the target cut. The matchers of
Lemma~\ref{oe:orbital-matcher} from the former to the latter
assemble to $u\in[R_{P_2}]$. Splitting any clopen over their
domains shows that $u$ preserves all reduced labels. Take
$g=ug_0$. Each target orbit is preserved setwise by $u$.

For the relative assertion $g_0(Z)=h(Z)$ by the common marking
and Lemma~\ref{oe:quotient-marking}. Partition $X_1\setminus Z$
by compact-open sets $E_n$ subordinate to $\mathcal P$, with
diameters tending to zero in the source metric and the metric
pulled back by $h$, using compact-open exhaustion annuli.
On each $E_n$ compose $g_0$ with a matcher from $g_0(E_n)$
onto $h(E_n)$ as above. Use $h$ on $Z$. This bijection carries orbits onto orbits on each of the
two invariant parts, whose images are disjoint and invariant.
Continuity in both directions follows from the two diameter
bounds as in Lemma~\ref{oe:marked-gluing}. Every clopen splits
only finitely many $E_n$. Outside those pieces its image agrees
as a set with its image under $h$, so finite additivity proves
the marking.

For the boundary assertion, the compatibility is necessary
by restricting the required partition images. Conversely,
the induced boundary marking is cancellative by the argument
in the proof of Theorem~\ref{oe:unified-cantor}, which uses
only closedness of the minimal unions for that step. On the
cuts apply Proposition~\ref{oe:relative-boolean} starting with
the paired atoms $C\leftrightarrow h(C)$. Indeed their labels
correspond, and the displayed condition is precisely the
boundary requirement for each initial pair in the binary
refinement argument. We obtain a homeomorphism $\widetilde h$
realizing $\varphi$, agreeing with $b$ on $Y_1$ and having
$\widetilde h(C)=h(C)$ on the given partition. Apply the
relative assertion just proved to $\widetilde h$ and $g_0$
with $Z=Y_1$.

Finally, Theorem~\ref{thm:af-invariance} gives the isomorphism
associated to a homeomorphism transporting the stated data.
Theorem~\ref{oe:unified-cantor} gives closedness on both sides
and supplies $g_0$ with this isomorphism. Conversely, any
relation among finitely many clopen labels passes to a limit of
orbit equivalences by eventual agreement of clopen images. The
same holds for the inverses. Since clopen labels generate, the
limit induces a pointed isomorphism, and
Theorem~\ref{thm:af-invariance} applies again.
\end{proof}

\begin{proposition}[The three closure tests]\label{oe:three-closures}
Suppose the union of minimal components is closed.
Let $[[R_P]]$ denote the group of homeomorphisms given by
compact-open cut bisections, and $[[T]]$ the group of
homeomorphisms given on a finite clopen partition by powers of
$T$. Put $L=\Kzero(R_P)$ and $A=A_T$. The inclusions
\[
 \overline{[[R_P]]}\ \subseteq\ \overline{[[T]]}\
     \subseteq\ \overline{[R_P]}=\overline{[T]}
\]
correspond, in order, to the surjections
\[
        L^+\ \xrightarrow{\ \rho\ }\ \V(A)\
                  \xrightarrow{\ \pi\ }\ \V(A)^{\rm red}.
\]
Membership in each of the three closed groups is equivalent to
preserving the class of every clopen in the corresponding monoid.
Each inclusion is equality exactly when the corresponding
surjection is injective. For finitely many minimal components
the first inclusion is equality precisely when $\partial_T=0$.

The last group consists precisely of the homeomorphisms fixing
every invariant open set setwise and every invariant Radon
measure on each such open individually. No residual hypothesis
is needed here.
\end{proposition}
\begin{proof}
The map $\rho$ is induced by the inclusion of the cut algebra,
and is onto by diagonal representatives. A compact-open cut
bisection is piecewise a power of $T$. The first two tests
follow by matching the atoms of each partition onto their
images by cut bisections or by piecewise powers, respectively.
For the second use Theorem~\ref{thm:dynamic-local-function-monoid}
on indicators. The cut bisections may be taken in one
finite stage, giving a permutation of uniformly bounded finite
classes and hence a correction of finite order. Necessity
follows from eventual agreement on each clopen.

Every element of $[T]$ fixes all local data individually by
the countable Borel partition argument of
Theorem~\ref{thm:af-invariance}. Conversely, if $u$ fixes these
data, all $T$-invariant extended traces on $P_X$ are $u$-invariant.
The clopen matching congruence for the action generated by $u$
therefore preserves these traces and lifts finite partitions.
By maximality in Lemma~\ref{lem:localize} for $T$ it identifies
only functions with equal reduced $T$-labels. In particular
$r_T(u(C))=r_T(C)$ for every clopen $C$. Conversely, fixing the
labels fixes the local data since all invariant extended traces
factor through them. This label condition is closed. Apply the
first assertion of Theorem~\ref{oe:approximation} with
$g_0=\id$ to obtain approximation by $[R_P]$. This proves the
last test and the asserted equality of full group closures.

It remains to see that a failure of injectivity is visible on
clopens. Take witnesses $x,y\in L^+$, lifting witnesses from
$\V(A)$ in the second case. Their reduced labels agree, so
$I_x=I_y=I$ and $d=x-y\in\cN(I)$ by
Lemma~\ref{lem:marked-minimal} and Theorem~\ref{thm:partitions}.
On pairs with this support, equality in $\V(A)$ is tested by
vanishing of the image of the difference under
\[
                   I\longrightarrow\Kzero(A_W),
\]
where $W$ is the open corresponding to $I$. Indeed cut and
full clopen saturations agree by equality of orbit closures,
and Theorem~\ref{thm:dynamic-local-function-monoid} applies
to diagonal representatives. Thus preserving the support and
the difference preserves all three equality tests.

Take a common cut stage witnessing $x\pm d\ge0$ and
$[X]\pm4d\ge0$, using the order-unit comparison of Section~\ref{sec:radical}.
All tower heights can be taken at least four since all cut orbits
are infinite. In a tower of height $k$ with $d$-coordinate $m$
choose disjoint sets of
$1+\max(m,0)$ and $1+\max(-m,0)$ levels if the $x$-coordinate
is positive. The counts fit since $4|m|\le k$. Otherwise $m=0$
and we take no levels. The resulting clopens have difference $d$ and support $I$.
Each count vector is nonzero precisely at the vertices occupied
by $x$, so each dominates and is dominated by $x$ up to finite
multiples. Match them by piecewise powers for a
failure of injectivity of $\rho$, or by
Lemma~\ref{oe:orbital-matcher} for a failure of injectivity of
$\pi$. This matcher and its inverse, extended by the identity
elsewhere, give an involution in the larger group excluded by
the preceding test. The converse is immediate from the tests.
In the finite-component case \eqref{eq:dyn-orbitcut-local-congruence}
gives the criterion for $\rho$, since the unit has full quotient
support and $\Kzero(I_T)$ embeds in $L$.
\end{proof}

In particular, if $g_0$ realizes $\varphi$ as in
Theorem~\ref{oe:approximation}, the entire set of homeomorphisms
realizing $\varphi$ on clopens is
\[
     \overline{[R_{P_2}]g_0}
       =\overline{[T_2]}g_0=g_0\overline{[T_1]}.
\]
Indeed $hg_0^{-1}$ fixes the target labels exactly when
$g_0^{-1}h$ fixes the source labels, and this is precisely the
condition that $h$ induce $\varphi$.

For two aperiodic Cantor systems, a homeomorphism transports
the local data bijectively if and only if it conjugates the
full group closures, provided at least one union of minimal
components is closed. Indeed, for any $T$ the invariant opens
and their invariant Radon measures can be recovered from
$\overline{[T]}$. Every element of $[T]$ fixes the local data
individually by the Borel partition argument above, hence fixes
all invariant extended traces on clopens. This passes to the
closure by eventual agreement of clopen images. The finite
domains and the measures are recovered by Lemma~\ref{lem:localize},
and $T$ itself belongs to the closure. Thus conjugacy of the
closures transports the data. Conversely, transport identifies
the minimal components, giving closedness on both sides, and
conjugates the pointwise stabilizers of the data. Apply
Proposition~\ref{oe:three-closures}.

Under the hypotheses of Theorem~\ref{oe:unified-cantor}, these
conjugacies are therefore precisely the limits of orbit
equivalences, with the marking fixed in the approximation.
In particular, for a single system satisfying those hypotheses,
with normalizers taken in $\operatorname{Homeo}(X)$, we have
\[
              \overline{N([T])}=N(\overline{[T]}).
\]
Indeed the orbit equivalences of the system with itself are
exactly the normalizer of $[T]$. They conjugate $[T]$ onto
itself, and conversely the orbits of $[T]$ are exactly the
$T$-orbits.

\begin{example}[Strict inclusions]\label{oe:strict-closures}
Example~\ref{ex:finite-rank-index} has nonzero index and hence
the first inclusion is strict. For the second take a simple
stationary Bratteli diagram with one root edge to each of two
vertices and incidence matrix
$\left(\begin{smallmatrix}2&1\\1&2\end{smallmatrix}\right)$.
At each vertex after level one put an incoming edge from vertex
one first and an edge from vertex two last. There are unique
infinite minimal and maximal paths. The resulting minimal Cantor
homeomorphism has this tail relation as its cut at the maximal
path, by the ordered diagram construction of \cite{HPS}.
The first-level cylinders have distinct exact classes since
their difference $(1,-1)$ persists, but every state kills this
difference since the unit at level $n+1$ is $3^n(1,1)$.
In this simple group the full infinitesimal subgroup gives
the maximal marking. The index is zero since the implementing
unitary lifts. Hence the cylinders have equal reduced labels
and different classes in $\V(A)$. Their orbital swap belongs
to $[R_P]$ and lies outside $\overline{[[T]]}$. Taking the
disjoint union of the two systems makes both inclusions strict,
since the clopen tests restrict to either summand.
\end{example}

\end{document}